\documentclass[11pt]{article}
\usepackage[T1]{fontenc}
\usepackage{lmodern}
\usepackage[margin=1in]{geometry}
\usepackage{microtype}
\usepackage{amsmath,amssymb,amsthm,mathtools,mathrsfs}
\usepackage{booktabs,array,longtable}
\usepackage{algorithm}
\usepackage{algpseudocode}
\usepackage{needspace}
\usepackage{tikz}
\usetikzlibrary{arrows.meta,calc,positioning}
\usepackage[font=small,labelfont=bf]{caption}
\newcommand{\algcontinue}{\textbf{continue}}
\newcommand{\algyield}{\textbf{yield}}
\algrenewcommand\algorithmicrequire{\textbf{Input:}}
\algrenewcommand\algorithmicensure{\textbf{Output:}}
\tikzset{vertex/.style={circle,fill=black,inner sep=1.8pt},
         openvertex/.style={circle,draw,fill=white,inner sep=1.7pt},
         graph edge/.style={line width=.55pt}}
\usepackage[numbers,sort&compress]{natbib}
\usepackage{xurl}
\usepackage[hidelinks]{hyperref}
\usepackage{enumitem}
\setlist{nosep}
\newenvironment{breakablealgorithm}{%
  \par\addvspace{\medskipamount}%
  \Needspace{6\baselineskip}%
  \begingroup\small
  \captionsetup{
    hypcap=false,
    format=plain,
    justification=raggedright,
    singlelinecheck=false,
    labelsep=space,
    skip=0pt
  }%
  \hrule height .8pt\kern 2pt
}{%
  \par\nobreak\kern 2pt\hrule
  \endgroup
  \par\addvspace{\medskipamount}%
}

\newcommand{\algcaption}[2]{%
  \captionof{algorithm}{#1}\label{#2}%
  \par\nobreak\kern 2pt\hrule
  \nobreak\kern 2pt
}

\newtheorem{theorem}{Theorem}[section]
\newtheorem{lemma}[theorem]{Lemma}
\newtheorem{proposition}[theorem]{Proposition}
\newtheorem{corollary}[theorem]{Corollary}
\theoremstyle{definition}

\newtheorem{example}[theorem]{Example}
\theoremstyle{remark}

\DeclareMathOperator{\Aut}{Aut}
\DeclareMathOperator{\ord}{ord}
\DeclareMathOperator{\lcm}{lcm}

\newcommand{\Nzero}{\mathbb N_0}
\newcommand{\Z}{\mathbb Z}
\newcommand{\one}{\mathbf 1}
\newcommand{\jdm}{\mathbf J}
\newcommand{\hist}{\mathbf H}
\newcommand{\popvec}{\mathbf n}
\newcommand{\profile}{\mathbf x}
\newcommand{\supplied}{\mathbf u}
\newcommand{\zerovec}{\mathbf 0}
\newcommand{\budget}{\mathbf B}
\newcommand{\statvec}{\mathbf D}
\newcommand{\ctype}{\mathbf m}
\newcommand{\Vtypes}{\mathcal A}
\newcommand{\Ecolors}{\mathcal C}
\newcommand{\model}{\mathcal M}
\newcommand{\profiles}{\mathcal P}
\newcommand{\completion}{\mathcal E}

\title{Quasipolynomial-Time Counting of Connected Unlabeled Graphs: Joint-Degree Matrices and Beyond}
\author{Jianshen Zhu}
\date{Department of Information Science and Technology, Tokyo University of Science, Noda, Chiba 278-8510, Japan \\ \ \\ \today}

\begin{document}
\maketitle
\begin{abstract}
A joint-degree matrix specifies the number of edges
between vertices of each pair of degrees.
In this paper, we develop an exact algorithm for counting connected
simple graphs with a prescribed joint-degree matrix
up to isomorphism.
For every fixed maximum degree bound $\Delta\geq 3$,
the proposed algorithm requires time and space
$\exp(O_\Delta((1+\log n)^{\pi(\Delta-1)+1}))$,
where $n$ is the number of vertices and $\pi(x)$
is the number of primes not exceeding $x$.
Our approach combines Burnside's lemma with
restrictions on automorphism cycle lengths and
a counting recurrence that incorporates
connectedness directly.
By analyzing automorphism cycle types of bounded-degree
trees, we also show that the worst-case running-time
bound for our algorithm is tight up to constant
factors in the exponent.
We then obtain quasipolynomial-time counting algorithms
for connected bounded-degree graphs without prescribed
joint-degree matrices and, more generally, for connected
graphs with vertex types, edge colors, and fixed local
incidence constraints.
In particular, we obtain a polynomial-time algorithm
for counting connected properly edge-colored simple
graphs with a fixed set of colors up to
color-preserving isomorphism.
We present exact enumeration results for several
families of graphs, including connected cubic and
quartic graphs on up to 82 and 51 vertices,
respectively.
\end{abstract}

\section{Introduction}
\label{sec:introduction}

A fundamental problem in enumerative graph theory
is to determine the number of nonisomorphic graphs
satisfying prescribed structural conditions.
Among such conditions, those based on vertex
degrees are particularly natural.
A degree sequence specifies the number of vertices
of each degree, but does not explicitly specify
how edges are distributed among pairs of degree
classes.
A joint-degree matrix (JDM) records this additional
information: its $(d,e)$ entry gives the number of
edges joining vertices of degrees $d$ and $e$,
with edges within the same degree class counted once.
The importance of degree correlations in network
structure has been studied by Newman~\cite{Newman2003}.
In the $dK$-series introduced by
Mahadevan et al.~\cite{MahadevanEtAl2006},
the $2K$-distribution extends the degree distribution
by incorporating degree correlations and, for fixed
numbers of vertices and edges, is equivalent to
the JDM up to normalization.
Such degree-based constraints have been used
to investigate the relationship between local
structural properties and the global organization
of networks~\cite{OrsiniEtAl2015}.

Joint-degree information also arises naturally
in chemical graph theory.
The $M$-polynomial introduced by Deutsch and
Klav\v{z}ar~\cite{DeutschKlavzar2015} is defined by
\[
  M(G;x,y)
  =
  \sum_{1\leq d\leq e}
  J_{de}(G)x^dy^e,
\]
where $J_{de}(G)$ denotes the corresponding entry
of the JDM of $G$.
Thus, the JDM and the $M$-polynomial are equivalent
representations of the same structural information.
In particular, graphs with the same JDM have
identical values of many degree-based topological
indices, including the Zagreb and Randi\'c indices.
However, such structural information does not,
in general, determine a graph uniquely up to
isomorphism.
The question of how many distinct structures
share the same descriptor values has also been
studied in the context of molecular structure
descriptors~\cite{FaulonBrownMartin2005}.
For a fixed number of vertices, the number of
nonisomorphic realizations of a given JDM
thus provides a quantitative measure of its
structural ambiguity.

The existence and construction of graphs with
prescribed JDMs have been studied from several
perspectives.
For trees, Vuki\v{c}evi\'c~\cite{Vukicevic2009}
established necessary and sufficient conditions
for the realizability of a prescribed edge-degree
matrix.
Stanton and P\i nar~\cite{StantonPinar2012}
developed construction and sampling methods for
graphs with prescribed joint-degree distributions.
Czabarka et al.~\cite{CzabarkaEtAl2015}
gave necessary and sufficient conditions for
a JDM to be realizable and proved that the space
of all realizations with fixed labeled degree
classes is connected under restricted swap
operations.
A realizable JDM, however, need not admit a
connected realization.
Amanatidis, Green, and
Mihail~\cite{AmanatidisGreenMihail2018}
characterized the existence of connected
realizations and gave a polynomial-time
construction algorithm.

Several studies have also addressed the problem
of sampling realizations of prescribed JDMs.
Erd\H{o}s, Mikl\'os, and
Toroczkai~\cite{ErdosMiklosToroczkai2015}
proved rapid mixing of a switch Markov chain
on the space of balanced realizations of
any realizable JDM.
Amanatidis and Kleer~\cite{AmanatidisKleer2022}
established rapid mixing on the space of all
realizations of a JDM with two degree classes.
Bassler et al.~\cite{BasslerEtAl2015}
developed a direct construction method that
produces independent samples with computable
weights for importance sampling.
However, these methods concern labeled realizations
rather than isomorphism classes.
Even a uniform distribution over labeled
realizations does not generally induce a uniform
distribution over isomorphism classes, since
the number of labeled representatives of a graph
depends on the size of its automorphism group.

Goyal and De Gruttola~\cite{GoyalDeGruttola2023}
developed a recursive framework for counting
labeled graphs with prescribed structural
statistics, including degree mixing matrices.
However, their method for degree mixing
provides estimates rather than exact counts
and does not impose connectedness.

The enumeration of graphs with prescribed
degree sequences, particularly regular graphs,
has also been extensively studied.
For labeled graphs, Gessel~\cite{Gessel1990}
proved that the counting sequence of $d$-regular
graphs is P-recursive for every fixed $d$,
and Chyzak and Mishna~\cite{ChyzakMishna2026}
obtained differential equations for the generating
functions of $5$-, $6$-, and $7$-regular graphs.
Caizergues and de Panafieu~\cite{CaizerguesDePanafieu2023}
developed generating-function methods for the
exact enumeration of graphs with degree constraints.
McKay and Wormald~\cite{McKayWormald1991}
obtained asymptotic enumeration results for graphs
with prescribed degree sequences, including
unlabeled graphs under additional assumptions.

Unlabeled enumeration under degree restrictions
has a long history, including Read's work on
locally restricted graphs~\cite{Read1959,Read1960}
and the general theory of graphical enumeration
developed by Harary and Palmer~\cite{HararyPalmer1973}.
Exact enumeration of cubic graphs was studied
by Robinson~\cite{Robinson1977} and Robinson
and Wormald~\cite{RobinsonWormald1983}.
Isomorph-free graph generation
algorithms~\cite{McKay1998,Meringer1999,BrinkmannGoedgebeurMcKay2011}
provide another approach to exact enumeration,
but explicitly generating a representative of
each isomorphism class is unnecessary when
only the number of classes is required.

Pak~\cite[Conjecture~1.5]{Pak2018}
conjectured that, for every fixed degree $d$,
the number of unlabeled $d$-regular graphs on
$n$ vertices can be computed in polynomial time.
More recently, Cheng and Xu~\cite{ChengXu2026}
developed an exact counting method for unlabeled
regular graphs based on Burnside's lemma and
permutation-cycle aggregation.
For a given permutation, their method constructs
graphs fixed by the permutation one cycle at
a time and represents the remaining cycles
by a histogram that records the number of cycles
of each length and residual degree, where the
residual degree is the number of additional edges
required at each vertex of a cycle.
They showed that this histogram determines the
number of ways to complete the graph.
For every fixed degree $d$, their algorithm counts
unlabeled $d$-regular graphs without a connectedness
requirement in time and space $\exp(O_d(\sqrt{n}))$,
where $n$ is the number of vertices.
The connected counts are subsequently obtained
by the inverse Euler transform.
In this approach, a cycle type may contribute
to the intermediate counts even if no connected
$d$-regular graph admits an automorphism of
that type.
Cheng and Xu also noted that imposing additional
structural constraints such as connectedness may
require information beyond this histogram.

Building on the approach of Cheng and Xu, we
develop an exact counting algorithm for connected
simple graphs with a prescribed JDM up to
isomorphism.
Our main result (Theorem~\ref{thm:jdm-counting})
is that, for each fixed upper bound $\Delta\geq3$
on the maximum degree, this counting problem can
be solved in quasipolynomial time and space, with
both bounds given by
\[
  \exp\!\left(
  O_\Delta((1+\log n)^{\pi(\Delta-1)+1})
  \right),
\]
where $n$ is the number of vertices and $\pi(x)$
denotes the number of primes at most $x$.
In particular, for connected $d$-regular graphs
with fixed $d\geq3$, our result improves upon
the time and space upper bounds established by
Cheng and Xu~\cite{ChengXu2026}.

Our counting algorithm is based on Burnside's
lemma (Section~\ref{sec:preliminaries}), which
expresses the number of isomorphism classes
as an average of the numbers of connected realizations
fixed by permutations of vertices within each
degree class.
The main ideas underlying our counting algorithm,
together with the other contributions of this
paper, are as follows.

\begin{itemize}
  \item Based on classical stabilizer arguments
  (see also~\cite{Wormald1979,Luks1982}),
  we establish restrictions on the prime
  factorizations of the cycle lengths of
  automorphisms of connected graphs of bounded
  degree (Proposition~\ref{prop:prime-span}).
  These restrictions allow us to generate
  a quasipolynomial number of candidate cycle
  types, specified by the numbers of cycles of
  each length in each degree class, without
  enumerating all possible cycle types
  (Proposition~\ref{prop:type-count}).

  \item Starting from a single permutation cycle
  and processing only cycles reached through
  the edges selected so far, we extend
  histogram-based counting to connected
  realizations of prescribed JDMs.
  We show that the information needed about
  the connected components of the graph on
  the reached vertices can be reduced to
  their number.
  This leads to a counting recurrence with
  nonnegative integer weights
  (Theorems~\ref{thm:sufficient-state}
  and~\ref{thm:recurrence-correctness}).

  \item We determine the leading asymptotic term
  for the logarithm of the maximum number of
  distinct ordinary cycle types, that is,
  multisets of cycle lengths, realized by the
  automorphisms of a single tree on $n$ vertices
  with maximum degree at most $\Delta$
  (Theorem~\ref{thm:tree-asymptotic}).
  Consequently, the order of the exponent in
  our running-time bound cannot be improved
  merely by restricting the enumeration to
  cycle types contributing nonzero terms to
  Burnside's formula.

  \item We extend the counting method to graphs
  of bounded degree without prescribing a JDM
  (Section~\ref{subsec:bounded-degree-counting}),
  and to graphs with vertex types and edge colors
  subject to local constraints on the numbers
  of neighbors of each type joined by edges of
  each color.
  These local constraints yield refined
  complexity bounds
  (Theorem~\ref{thm:refined-incidence}).
  In particular, connected properly edge-colored
  simple graphs with a fixed set of colors,
  in which no two incident edges have the same
  color, can be counted exactly in polynomial
  time and space up to color-preserving
  isomorphism
  (Corollary~\ref{cor:proper-polynomial}).

  \item We reduce the information required to
  represent counting states and simplify the
  computation of the counting recurrence.
  We also develop a forward evaluation procedure
  that combines contributions from different
  cycle types and processes counting states
  in layers according to the number of remaining
  cycles, thereby reducing memory requirements
  (Section~\ref{sec:evaluation}).

  \item We give an alternative counting method
  based on the action of a permutation on
  connected components, achieving the same
  asymptotic complexity bound
  (Appendix~\ref{app:inversion}).
Moreover, using the Random Orbit algorithm
of Dixon and Wilf~\cite{DixonWilf1983},
our counting recurrence enables exact uniform
sampling of isomorphism classes in expected
polynomial time per sample after quasipolynomial
preprocessing, assuming random access to the
stored data
(Proposition~\ref{prop:class-uniform-sampling}).

  \item We obtain exact enumeration results
  for several families of prescribed JDMs,
  including the distribution of isomorphism
  classes over all JDMs for connected graphs
  in which half of the vertices have degree
  two and the other half have degree three,
  up to $40$ vertices.
  For the subfamily in which no two vertices
  of degree two are adjacent, we extend
  the counts to $68$ vertices.
  Further results include counts of connected
  cubic and quartic graphs up to $82$ and
  $51$ vertices, respectively, and connected
  properly edge-colored cubic graphs with
  three distinguished colors up to $86$
  vertices (Section~\ref{sec:computations}).
  Complete numerical tables are provided in
  Appendix~\ref{app:numerical}.
\end{itemize}

The source code implementing our counting
algorithms and the data underlying the
computational results will be made available at
\url{https://github.com/tus-zhujs/jdm-counting}.

\section{Preliminaries}
\label{sec:preliminaries}

In this section, we introduce the basic notation
and formulate the counting problem studied in this paper.
We then use Burnside's lemma to express the desired
count in terms of fixed-point counts.

Throughout the paper, graphs are finite, nonempty,
undirected, simple, and uncolored unless stated otherwise.
For a graph $G$, we denote its vertex and edge sets
by $V(G)$ and $E(G)$, respectively.
Let $d_G(v)$ denote the degree of a vertex $v$
and $\Delta(G)$ the maximum degree of $G$.
All logarithms are natural.
In the $O$-notation, a subscript indicates the
parameters on which the implied constant may depend.
Throughout the paper, we use the standard bit model,
in which running time is measured in bit operations
and space is measured in bits.

Let $\Delta$ be a positive integer and consider a graph
$G$ with $\Delta(G)\leq\Delta$.
For each $1\leq d\leq\Delta$, let
$V_d(G)\coloneqq\{v\in V(G):d_G(v)=d\}$
be the set of vertices of degree $d$ in $G$.
We call $V_d(G)$ a \emph{degree class} and
write $n_d\coloneqq |V_d(G)|$ for its size.
The \emph{joint-degree matrix} (JDM) of $G$
is the upper-triangular matrix
\[
 \jdm\coloneqq (J_{de})_{1\leq d\leq e\leq\Delta},
\]
where $J_{de}$ is the number of edges with one endpoint
in $V_d(G)$ and the other in $V_e(G)$.
In particular, each edge within $V_d(G)$ is counted
once in $J_{dd}$.
By counting the degrees of the vertices in $V_d(G)$,
we obtain
\begin{equation}\label{eq:jdm-consistency}
 dn_d
 =2J_{dd}+\sum_{e<d}J_{ed}+\sum_{e>d}J_{de}
 \qquad (1\leq d\leq\Delta).
\end{equation}
The numbers $n_1,\ldots,n_\Delta$ are therefore
determined by $\jdm$.
In particular, for a connected graph with at least
two vertices, the JDM also determines the total
number of vertices.

Now let $\jdm$ be an upper-triangular matrix with
nonnegative integer entries.
A graph $G$ with $\Delta(G)\leq\Delta$ is called a
\emph{realization} of $\jdm$ if its JDM is $\jdm$.
If $G$ is connected, we call it a
\emph{connected realization} of $\jdm$.
Let $\popvec\coloneqq(n_d)_{d=1}^{\Delta}$ be the vector
determined by \eqref{eq:jdm-consistency}.
By Czabarka et al.~\cite[Theorem~9]{CzabarkaEtAl2015}
(see also~\cite[Theorem~1]{AmanatidisGreenMihail2018}),
the matrix $\jdm$ has a realization if and only if
every $n_d$ is a nonnegative integer and
\[
 J_{dd}\leq\binom{n_d}{2}
 \quad (1\leq d\leq\Delta),
 \qquad
 J_{de}\leq n_dn_e
 \quad (1\leq d<e\leq\Delta).
\]
These conditions, however, do not guarantee the
existence of a connected realization.
For a nonzero matrix $\jdm$, every connected
realization has $n\coloneqq\sum_{d=1}^{\Delta}n_d$
vertices. Hence a further necessary condition is
\[
 \sum_{1\leq d\leq e\leq\Delta}J_{de}\geq n-1.
\]
For a necessary and sufficient condition for the
existence of a connected realization, we refer to
Amanatidis et al.~\cite[Theorem~5]{AmanatidisGreenMihail2018}.

In this paper, we are interested in counting connected
realizations of a given JDM up to isomorphism.
For a nonzero matrix $\jdm$, let $N(\jdm)$ denote
the number of such realizations.
The only connected realization of the zero matrix
$\jdm=\zerovec$ is the single-vertex graph.
We therefore assume $\jdm\neq\zerovec$ in what follows.

\begin{figure}[tbp]
\centering
\begin{tikzpicture}[graph edge,scale=.95]
\begin{scope}
 \foreach \i/\x in {0/0,1/1.2,2/2.4,3/3.6}{\coordinate (p\i) at (\x,0);}
 \draw (p0)--(p1)--(p2)--(p3);
 \foreach \i/\x/\y in {0/-.55/.75,0/-.55/-.75,1/1.2/.95,2/2.4/-.95,3/4.15/.75,3/4.15/-.75}{
  \draw (p\i)--(\x,\y); \node[openvertex] at (\x,\y) {};}
 \foreach \i in {0,...,3}{\node[vertex] at (p\i) {};}
\end{scope}
\begin{scope}[xshift=7cm]
 \coordinate (c) at (1.8,0);
 \coordinate (u) at (1.8,1);
 \coordinate (v) at (.8,-.6);
 \coordinate (w) at (2.8,-.6);
 \draw (c)--(u) (c)--(v) (c)--(w);
 \foreach \v/\x/\y in {u/1.25/1.65,u/2.35/1.65,v/0/-.3,v/.55/-1.4,w/3.6/-.3,w/3.05/-1.4}{
  \draw (\v)--(\x,\y); \node[openvertex] at (\x,\y) {};}
 \foreach \v in {c,u,v,w}{\node[vertex] at (\v) {};}
\end{scope}
\end{tikzpicture}
\caption{The two nonisomorphic connected realizations
of the JDM with $J_{13}=6$, $J_{33}=3$, and all other
entries zero.
Filled and open vertices have degrees three and one,
respectively.}
\label{fig:jdm-realizations}
\end{figure}
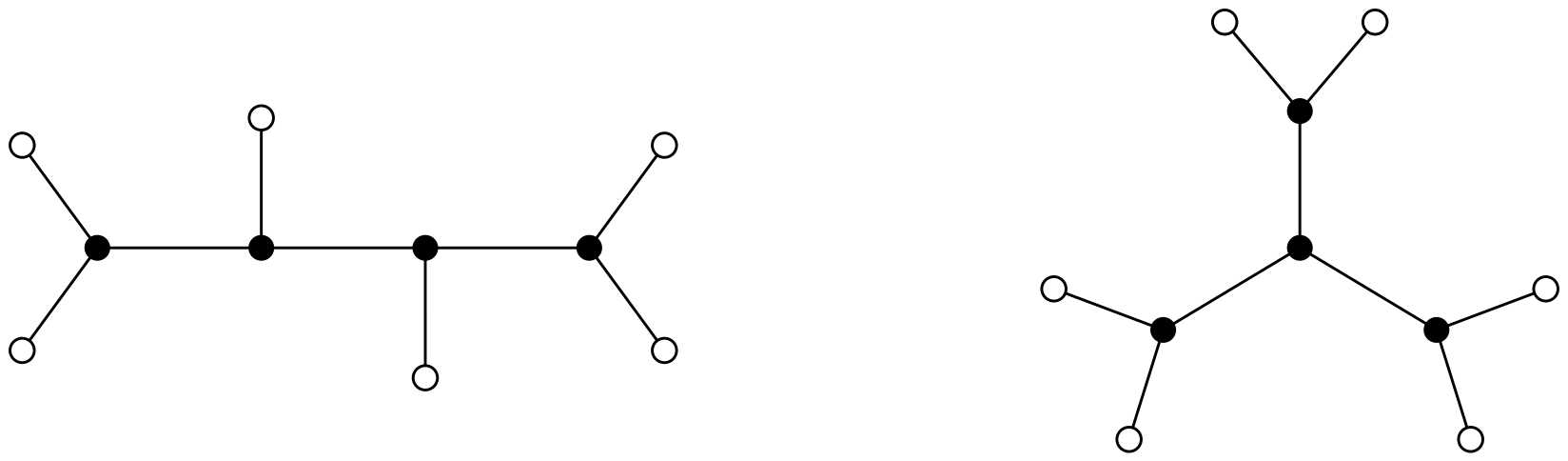

As an example, consider the matrix with $J_{13}=6$
and $J_{33}=3$, all other entries being zero.
By \eqref{eq:jdm-consistency}, every connected
realization has six vertices of degree one and four
vertices of degree three. Since it has ten vertices
and nine edges, it is a tree.
The four vertices of degree three induce a tree,
which is either a path or a star up to isomorphism.
In each case, the number of leaves attached to each
vertex is determined by its degree in the remaining tree.
Thus $N(\jdm)=2$, and the two isomorphism classes
are illustrated in Figure~\ref{fig:jdm-realizations}.

We use Burnside's lemma to compute $N(\jdm)$.
We may assume that $\jdm$ admits a realization,
since otherwise $N(\jdm)=0$.
Fix pairwise disjoint labeled vertex sets
$V_1,\ldots,V_\Delta$ with $|V_d|=n_d$, and let
$V\coloneqq\bigsqcup_{d=1}^{\Delta}V_d$.
Let $\mathscr G_{\jdm}$ denote the set of connected
realizations of $\jdm$ on $V$ in which every vertex
of $V_d$ has degree $d$.

For each $d$, let $S_{V_d}$ denote the symmetric group
on $V_d$. The group
\[
 \Gamma_{\jdm}\coloneqq
 \prod_{d=1}^{\Delta}S_{V_d}
\]
acts on $\mathscr G_{\jdm}$ by permuting vertices
within each $V_d$.
Since every connected realization can be labeled
in this way and every graph isomorphism preserves
vertex degrees, the orbits of this action correspond
exactly to the isomorphism classes counted by $N(\jdm)$.

For $\sigma\in\Gamma_{\jdm}$, let $\sigma G$ denote
the graph obtained by relabeling $G$ according to
$\sigma$, and define
\[
 F_\sigma(\jdm)\coloneqq
 |\{G\in\mathscr G_{\jdm}:\sigma G=G\}|.
\]
Thus $F_\sigma(\jdm)$ is the number of labeled
connected realizations fixed by $\sigma$.
By Burnside's lemma,
\[
 N(\jdm)
 =\frac{1}{|\Gamma_{\jdm}|}
  \sum_{\sigma\in\Gamma_{\jdm}}F_\sigma(\jdm).
\]

Since conjugate permutations have the same number
of fixed graphs, we need only consider one representative
from each conjugacy class of $\Gamma_{\jdm}$.
To describe these classes, we consider the cycle
structure of a permutation $\sigma\in\Gamma_{\jdm}$.
For each $a\geq1$ and $1\leq d\leq\Delta$, let
$m_{a,d}$ denote the number of cycles of length $a$
in the restriction of $\sigma$ to $V_d$.
We define the \emph{cycle type} of the permutation $\sigma$ by
\[
 \ctype\coloneqq(m_{a,d})_{a\geq1,\ 1\leq d\leq\Delta}.
\]
Since the cycles in $V_d$ partition its vertices,
we have
\[
 \sum_{a\geq1}a m_{a,d}=n_d
 \qquad (1\leq d\leq\Delta).
\]
Two permutations in $\Gamma_{\jdm}$ are conjugate
if and only if they have the same cycle type.
We may therefore write $F_{\ctype}(\jdm)$ for
$F_\sigma(\jdm)$ whenever $\sigma$ has cycle type
$\ctype$.

For a permutation of cycle type $\ctype$, let
$z_{\ctype}$ denote the order of its centralizer
in $\Gamma_{\jdm}$ and $c_{\ctype}$ the size of
its conjugacy class. By the standard formulas
for symmetric groups,
\begin{equation}\label{eq:centralizer}
 z_{\ctype}\coloneqq\prod_{a,d}a^{m_{a,d}}m_{a,d}!,
 \qquad
 c_{\ctype}\coloneqq\frac{|\Gamma_{\jdm}|}{z_{\ctype}},
\end{equation}
where $|\Gamma_{\jdm}|=\prod_{d=1}^{\Delta}n_d!$.
Grouping the terms in Burnside's formula by cycle
type yields
\begin{equation}\label{eq:burnside}
 N(\jdm)
 =\sum_{\ctype}\frac{F_{\ctype}(\jdm)}{z_{\ctype}}
 =\frac{1}{|\Gamma_{\jdm}|}
  \sum_{\ctype}c_{\ctype}F_{\ctype}(\jdm),
\end{equation}
where the sums are taken over all cycle types
of $\Gamma_{\jdm}$.
The latter expression is convenient for exact counting,
since it allows us to sum integer contributions
before dividing by $|\Gamma_{\jdm}|$.

We next consider how to compute $F_\sigma(\jdm)$
for a given permutation $\sigma\in\Gamma_{\jdm}$.
Recall that a graph $G$ is fixed by $\sigma$ if
and only if
\[
 \{u,v\}\in E(G)
 \quad\Longleftrightarrow\quad
 \{\sigma(u),\sigma(v)\}\in E(G)
\]
for every pair of distinct vertices $u,v\in V$.
Thus, if $\{u,v\}$ is an edge of $G$, then so is
$\{\sigma^k(u),\sigma^k(v)\}$ for every integer $k$.
We call an orbit of the action of $\sigma$ on
unordered pairs of distinct vertices an
\emph{edge orbit}.
The above observation shows that a graph is fixed
by $\sigma$ if and only if, for each edge orbit,
either all of its pairs are edges of the graph
or none of them are.
Consequently, we can construct every graph fixed
by $\sigma$ by deciding which edge orbits to include.
Among the resulting graphs, $F_\sigma(\jdm)$ counts
those that are connected, have degree $d$ at every
vertex of $V_d$, and have JDM $\jdm$.

To describe the edge orbits, write each cycle of
$\sigma$ of length $a$ as $C=(x_0,\ldots,x_{a-1})$,
where $\sigma(x_i)=x_{i+1}$ and the indices are
taken modulo $a$.
We distinguish two cases according to whether
the endpoints of a pair belong to the same cycle
or to two distinct cycles of $\sigma$.

We first consider two distinct cycles of $\sigma$,
say $C=(x_0,\ldots,x_{a-1})$ and
$D=(y_0,\ldots,y_{b-1})$.
Under the action of $\sigma$, a pair $\{x_i,y_j\}$
returns to itself precisely when the number of
applications of $\sigma$ is a multiple of both
$a$ and $b$.
Thus every edge orbit between $C$ and $D$ has
size $L_{ab}\coloneqq\lcm(a,b)$.
Since there are $ab$ pairs between the two cycles,
the number of such orbits is
$g\coloneqq ab/L_{ab}=\gcd(a,b)$.
Notice that the action of $\sigma$ preserves
the difference $j-i$ modulo $g$.
Since each of the $g$ residue classes occurs
among the pairs between $C$ and $D$, the edge
orbits are given by
\begin{equation}\label{eq:joining-orbit}
 O_s(C,D)\coloneqq
 \bigl\{\{x_i,y_j\}:
 i\in\Z/a\Z,\ j\in\Z/b\Z,\
 j-i\equiv s\pmod g\bigr\},
\end{equation}
for $s\in\Z/g\Z$.
We call $O_s(C,D)$ a \emph{joining orbit} and
$s$ its \emph{offset}.
Each joining orbit consists of $L_{ab}$ edges.
Since $\sigma$ acts transitively on the vertices
of each cycle, including one joining orbit in the
edge set contributes $L_{ab}/a=b/g$ to the degree
of each vertex in $C$ and $L_{ab}/b=a/g$ to that
of each vertex in $D$.
See also Cheng and Xu~\cite[Lemma~2.1]{ChengXu2026}
for these orbit formulas.

Next consider the edge orbits within a cycle
$C=(x_0,\ldots,x_{a-1})$ of $\sigma$.
Every unordered pair of distinct vertices in $C$
can be written as $\{x_i,x_{i+j}\}$ for some
$1\leq j\leq\lfloor a/2\rfloor$.
For each such $j$, the pairs
\[
 O_j(C)\coloneqq
 \{\{x_i,x_{i+j}\}:i\in\Z/a\Z\}
\]
form an edge orbit, which we call an
\emph{internal orbit} of distance $j$.
If $j<a/2$, then $O_j(C)$ consists of $a$ edges,
and each vertex in $C$ is incident with two of them.
Thus including $O_j(C)$ in the edge set contributes
two to the degree of each vertex in $C$.
If $a$ is even and $j=a/2$, then $O_j(C)$ forms
a perfect matching on $C$, consisting of $a/2$ edges
and contributing one to the degree of each vertex.
We call this special orbit the \emph{diameter matching}.

When the cycles are clear from the context,
we omit them from the notation and simply write
$O_s$ and $O_j$ for joining and internal orbits,
respectively.


The above description shows that, for a given
permutation $\sigma$, every graph fixed by $\sigma$
can be constructed by selecting joining and internal
orbits. To compute $F_\sigma(\jdm)$, we must count
the selections that yield connected realizations
of $\jdm$.
To compute $N(\jdm)$ using \eqref{eq:burnside},
however, we must also determine which cycle types
can contribute to the sum.
For this purpose, we first use connectedness and
the degree bound to restrict the possible cycle
types in Section~\ref{sec:cycle-types}.
Having established these restrictions, we then
develop a counting procedure based on joining
and internal orbits in Section~\ref{sec:fixed-counting}.

\section{Restrictions on Automorphism Cycle Types}
\label{sec:cycle-types}

In this section, we investigate restrictions on
the cycle lengths of automorphisms of connected
graphs of maximum degree at most $\Delta$.
Based on these restrictions, we show that a set
of cycle types containing all those with
$F_{\ctype}(\jdm)>0$ can be generated in
quasipolynomial time for every fixed $\Delta\geq3$.

We first consider automorphisms of prime-power order.
Our starting point is the classical argument based on
the action of an automorphism on the neighbors of a
fixed vertex.
Wormald uses this argument to bound the order of the
automorphism group of a connected regular graph~\cite[proof of Theorem~1]{Wormald1979}.
A related stabilizer result for cubic graphs,
due to Tutte, is stated by Luks~\cite[Proposition~2.2]{Luks1982}.
The following lemma gives the form of the argument
needed here.

\begin{lemma}\label{lem:prime-stabilizers}
Let $G$ be a connected graph with $\Delta(G)\leq\Delta$,
and let $\rho$ be an automorphism of $G$ whose order
is a power of a prime $p$.
Then the following hold.
\begin{enumerate}[label=(\roman*)]
 \item If $p>\Delta-1$ and $\rho$ fixes both endpoints
 of an edge, then $\rho$ is the identity.
 \item If $p>\Delta$ and $\rho$ fixes a vertex,
 then $\rho$ is the identity.
 \item If $p=\Delta$ and $\rho$ fixes a vertex,
 then $\rho^p$ is the identity.
\end{enumerate}
\end{lemma}

\begin{proof}
If $G$ has only one vertex, then $\rho$ is the identity.
Hence we assume that $G$ has at least two vertices.

To prove (i), suppose that $\rho$ fixes two adjacent
vertices $x$ and $y$.
Then $\rho$ permutes the neighbors of $y$ other than
$x$, of which there are at most $\Delta-1$.
Since the order of $\rho$ is a power of $p$,
the lengths of the cycles of this permutation
are also powers of $p$.
As $\Delta-1<p$, all these cycles have length one.
Hence every neighbor of $y$ is fixed by $\rho$.
Repeating this argument along paths from the fixed
edge, we see that every vertex of $G$ is fixed by
$\rho$, since $G$ is connected.

For (ii), suppose that $\rho$ fixes a vertex $x$.
Since $x$ has at most $\Delta<p$ neighbors,
the same argument shows that every neighbor of $x$
is fixed by $\rho$.
Thus $\rho$ fixes both endpoints of an edge,
and (i) implies that $\rho$ is the identity.

Finally, suppose that $p=\Delta$ and $\rho$ fixes
a vertex $x$.
Since $x$ has at most $p$ neighbors, every cycle
of the permutation induced by $\rho$ on these
neighbors has length either one or $p$.
Consequently, $\rho^p$ fixes $x$ and all its neighbors.
Applying (i) to $\rho^p$ gives (iii).
\end{proof}

The connectedness assumption in
Lemma~\ref{lem:prime-stabilizers} is essential.
Indeed, an automorphism of a disconnected graph
may fix every vertex of one component while acting
nontrivially on another.

We next use Lemma~\ref{lem:prime-stabilizers}
to derive restrictions on the cycle lengths of
an arbitrary automorphism.
For a positive integer $a$ and a prime $p$,
let $v_p(a)$ denote the exponent of $p$ in the
prime factorization of $a$.
Suppose that $\sigma$ is an automorphism of order
$L$ and that a vertex $v$ belongs to a cycle of
$\sigma$ of length $a$.
The stabilizer of $v$ in $\langle\sigma\rangle$
is the cyclic group $\langle\sigma^a\rangle$
of order $L/a$.
Since a cyclic group has a subgroup of each order
dividing its order, this stabilizer contains
a subgroup of order $p^{v_p(L)-v_p(a)}$
for every prime $p$.
Applying Lemma~\ref{lem:prime-stabilizers} to a
generator of this subgroup gives the following
result.

\begin{proposition}\label{prop:prime-span}
Let $\sigma$ be an automorphism of a connected
graph $G$ with $\Delta(G)\leq\Delta$, and let
$L\coloneqq\ord(\sigma)$.
For every cycle length $a$ of $\sigma$, we have
\[
 v_p(a)=v_p(L)
\]
for every prime $p>\Delta$.
If $p=\Delta$ is prime, then
\[
 \max\{0,v_p(L)-1\}\leq v_p(a)\leq v_p(L).
\]
In the latter case, if $p\mid L$, the vertices
belonging to cycles of length $a$ with
$v_p(a)=v_p(L)-1$ all have degree $p$ and form
an independent set.
Moreover, the neighbors of each such vertex lie
in a single cycle of $\sigma$ of length $b$ with
$v_p(b)=v_p(L)$.
\end{proposition}

\begin{proof}
Let $v$ be a vertex belonging to a cycle of
$\sigma$ of length $a$.
By the preceding observation, the stabilizer
of $v$ contains an element of order
$p^{v_p(L)-v_p(a)}$.
If $p>\Delta$, then by
Lemma~\ref{lem:prime-stabilizers}(ii) this element
must be the identity.
Hence $v_p(a)=v_p(L)$.
If $p=\Delta$ is prime, then
Lemma~\ref{lem:prime-stabilizers}(iii) implies
that the order of this element is at most $p$,
and we obtain the asserted bounds on $v_p(a)$.

Suppose now that $p=\Delta$ is prime and $p\mid L$,
and put $\rho\coloneqq\sigma^{L/p}$.
Then $\rho$ has order $p$.
A vertex belonging to a cycle of $\sigma$ of
length $a$ is fixed by $\rho$ if and only if
$a\mid L/p$.
By the bounds on $v_p(a)$ established above,
this is equivalent to $v_p(a)=v_p(L)-1$.
Since $\rho$ is not the identity,
Lemma~\ref{lem:prime-stabilizers}(i) implies that
no two vertices fixed by $\rho$ are adjacent.
Thus the vertices fixed by $\rho$ form an
independent set.

Now let $v$ be a vertex fixed by $\rho$.
The automorphism $\rho$ permutes the neighbors
of $v$, none of which is fixed by $\rho$.
Since $\rho$ has order $p$, every cycle of this
permutation has length $p$.
Moreover, since $G$ is connected and has at least
two vertices, we have $1\leq d_G(v)\leq p$.
It follows that $d_G(v)=p$ and that the neighbors
of $v$ form a single cycle of $\rho$.
Since $\rho$ is a power of $\sigma$, these neighbors
belong to a single cycle of $\sigma$.
Furthermore, as none of them is fixed by $\rho$,
the length $b$ of this cycle satisfies
$v_p(b)=v_p(L)$.
\end{proof}

Proposition~\ref{prop:prime-span} shows that the
exponents of primes greater than $\Delta$ are
the same in all cycle lengths of $\sigma$.
If $\Delta$ itself is prime, its exponent can
differ by at most one.
To describe the resulting restrictions on the
cycle lengths, we introduce some notation.

For a positive integer $b$, a positive integer
is called \emph{$b$-smooth} if all its prime
divisors are at most $b$, and \emph{$b$-rough}
if all its prime divisors are greater than $b$.
In particular, $1$ is both $b$-smooth and $b$-rough.
For a positive integer $a$, define its
\emph{$b$-rough part} by
\[
 \operatorname{rough}_b(a)
 \coloneqq
 \prod_{\substack{p>b\\p\text{ prime}}}p^{v_p(a)}.
\]

For $\Delta\geq3$, let
$P_\Delta\coloneqq\{p\leq\Delta-1:p\text{ is prime}\}$
and let $\mathcal S_\Delta$ denote the set of
$(\Delta-1)$-smooth positive integers.
To account for the case where $\Delta$ is prime,
we also define
\[
 E_\Delta\coloneqq
 \begin{cases}
  \{1,\Delta\},&\text{if $\Delta$ is prime},\\
  \{1\},&\text{otherwise}.
 \end{cases}
\]
With this notation, we can express the possible
cycle lengths in terms of a common rough factor
and a smooth factor, together with the additional
factor $\Delta$ when applicable.

\begin{corollary}\label{cor:support}
Let $G$ be a connected graph on $n$ vertices
with $\Delta(G)\leq\Delta$, where $\Delta\geq3$,
and let $\sigma$ be an automorphism of $G$.
Define
\[
 R\coloneqq
 \operatorname{rough}_{\Delta-1}
 \bigl(\gcd\{a:a\text{ is a cycle length of }\sigma\}\bigr).
\]
Then every cycle length of $\sigma$ belongs to the set
\begin{equation}\label{eq:restricted-support}
 \mathcal A_R(n)\coloneqq
 \{ueR:u\in\mathcal S_\Delta,\ e\in E_\Delta,\
 ueR\leq n\}.
\end{equation}
Moreover, $R$ divides the size of every vertex
set preserved by $\sigma$.

If $\Delta$ is prime and at least one cycle length
of $\sigma$ is divisible by $\Delta R$, then every
cycle whose length is not divisible by $\Delta R$
consists of vertices of degree $\Delta$.
\end{corollary}

\begin{proof}
By definition, for every prime $p>\Delta-1$,
the exponent $v_p(R)$ is the minimum of $v_p(a)$
over all cycle lengths $a$ of $\sigma$.
By Proposition~\ref{prop:prime-span}, we have
$v_p(a)=v_p(R)$ for every prime $p>\Delta$,
whereas if $p=\Delta$ is prime, we have
\[
 v_p(R)\leq v_p(a)\leq v_p(R)+1.
\]
Consequently, every cycle length $a$ of $\sigma$
can be written as $a=ueR$, where
$u\in\mathcal S_\Delta$ and $e\in E_\Delta$.
Since $a\leq n$, we have $a\in\mathcal A_R(n)$.

Any vertex set preserved by $\sigma$ is a disjoint
union of cycles of $\sigma$.
As all their lengths are multiples of $R$, the
size of this set is also a multiple of $R$.

Finally, suppose that $p=\Delta$ is prime and
some cycle length of $\sigma$ is divisible by $pR$.
As shown above, every cycle length $a$ satisfies
\(
 v_p(R)\leq v_p(a)\leq v_p(R)+1.
\)
Since at least one cycle length is divisible by
$pR$, the maximum of $v_p(a)$ over all cycle
lengths is $v_p(R)+1$.
The order $L$ of $\sigma$ is the least common
multiple of its cycle lengths, and hence
$v_p(L)=v_p(R)+1$.
On the other hand, if a cycle length $a$ is not
divisible by $pR$, then $R\mid a$ and $pR\nmid a$
imply that $v_p(a)=v_p(R)$.
Thus we have $v_p(a)=v_p(L)-1$, and by
Proposition~\ref{prop:prime-span}, every vertex
in such a cycle has degree $p=\Delta$.
\end{proof}

To illustrate these restrictions, consider the case
$\Delta=3$.
Since $\mathcal S_3$ consists of powers of two
and $E_3=\{1,3\}$, every cycle length of $\sigma$
is of the form $2^iR$ or $3\cdot 2^iR$,
where $R$ is odd and $i$ is a nonnegative integer.
Thus, for a given $R$, there are only $O(1+\log n)$
possible cycle lengths.
Corollary~\ref{cor:support} also restricts the degree
classes in which these cycle lengths can occur.
If a cycle of length $3\cdot 2^iR$ occurs, then
every cycle of length $2^jR$ consists of vertices
of degree three.
Consequently, all cycles in $V_1$ and $V_2$
have lengths divisible by $3R$, so both $n_1$
and $n_2$ must be divisible by $3R$.
Hence, if either of these divisibility conditions
fails, we need only consider cycle lengths of
the form $2^iR$.

We now extend the above bound on the number of
possible cycle lengths to general $\Delta\geq3$.
Let $k\coloneqq |P_\Delta|=\pi(\Delta-1)$,
where $\pi(x)$ denotes the number of primes not
exceeding $x$.
Every $(\Delta-1)$-smooth integer $u\leq n$
can be written uniquely as
\[
 u=\prod_{p\in P_\Delta}p^{e_p},
\]
where each $e_p$ is a nonnegative integer satisfying
$e_p\leq\log n/\log p$.
Thus, by counting the possible choices of the
exponents, we see that the number of such integers
is at most
\[
 \prod_{p\in P_\Delta}
 \left(1+\left\lfloor\frac{\log n}{\log p}\right\rfloor\right)
 =O_\Delta((1+\log n)^k).
\]
By the definition of $\mathcal A_R(n)$, each of
its elements is of the form $ueR$ with $u\leq n$
and $e\in E_\Delta$.
Since $|E_\Delta|\leq2$, we obtain
\[
 |\mathcal A_R(n)|=O_\Delta((1+\log n)^k)
\]
uniformly in $R$.

Having bounded the number of possible cycle lengths
for each $R$, we now consider how to generate the
cycle types needed to evaluate \eqref{eq:burnside}.
For a cycle type $\ctype$ with degree-class sizes
$\popvec=(n_d)_{d=1}^{\Delta}$, let
\[
 \mathcal L(\ctype)
 \coloneqq
 \left\{a:\sum_{d=1}^{\Delta}m_{a,d}>0\right\}
\]
be the set of its distinct cycle lengths, and define
\[
 R_{\ctype}\coloneqq
 \operatorname{rough}_{\Delta-1}
 \bigl(\gcd\mathcal L(\ctype)\bigr).
\]
We call $\ctype$ a \emph{candidate cycle type} if
$\mathcal L(\ctype)\subseteq\mathcal A_{R_{\ctype}}(n)$
and the following additional condition holds:
if $\Delta$ is prime and some cycle length in
$\mathcal L(\ctype)$ is divisible by $\Delta R_{\ctype}$,
then $m_{a,d}=0$ whenever $\Delta R_{\ctype}\nmid a$
and $1\leq d<\Delta$.
We denote the set of all candidate cycle types
with degree-class sizes $\popvec$ by
$\mathcal M_\Delta(\popvec)$.
By Corollary~\ref{cor:support}, a permutation whose
cycle type is not a candidate cycle type cannot
be an automorphism of any connected realization
of $\jdm$.
Hence $F_{\ctype}(\jdm)=0$ for every cycle type
$\ctype\notin\mathcal M_\Delta(\popvec)$, and it
suffices to evaluate the terms in \eqref{eq:burnside}
corresponding to candidate cycle types.

To make use of this restriction, however, we need
a way to generate the candidate cycle types without
first enumerating all cycle types of $\Gamma_{\jdm}$.
The following proposition shows that this can be done
in quasipolynomial time for every fixed $\Delta\geq3$.

\begin{proposition}\label{prop:type-count}
Fix $\Delta\geq3$ and let
$\popvec=(n_d)_{d=1}^{\Delta}$ be a vector of
nonnegative integers with
$n\coloneqq\sum_{d=1}^{\Delta}n_d>0$.
There is an algorithm that generates every element
of $\mathcal M_\Delta(\popvec)$ exactly once.
Both the number of candidate cycle types and the
running time of the algorithm in the standard bit
model are bounded by
\[
 \exp\!\left(O_\Delta((1+\log n)^{k+1})\right).
\]
Moreover, each candidate cycle type contains at most
$O_\Delta((1+\log n)^k)$ distinct cycle lengths.
\end{proposition}

\begin{proof}
We first determine the possible values of the common
rough factor $R$.
For every candidate cycle type $\ctype$,
the definition of $R_{\ctype}$ implies that
$R_{\ctype}$ divides every cycle length in
$\mathcal L(\ctype)$.
Since the size of each degree class is the sum of
the lengths of its cycles, $R_{\ctype}$ divides
every $n_d$.
Therefore, it suffices to consider the
$(\Delta-1)$-rough divisors of
\(
 D\coloneqq\gcd\{n_d:n_d>0\}.
\)
Since $D\leq n$, these divisors can be found in
polynomial time in $n$ by examining the positive
integers not exceeding $D$.

For each such divisor $R$, we construct
$\mathcal A_R(n)$ according to
\eqref{eq:restricted-support}.
To this end, we enumerate all tuples of nonnegative
integers $(e_p)_{p\in P_\Delta}$ satisfying
$p^{e_p}\leq n$ for every $p\in P_\Delta$.
For each tuple, we compute
$u=\prod_{p\in P_\Delta}p^{e_p}$
and include $ueR$ in $\mathcal A_R(n)$ for each
$e\in E_\Delta$ satisfying $ueR\leq n$.
The range of each exponent $e_p$ can be determined
by successive multiplication by $p$.
As shown above, the number of exponent tuples is
$O_\Delta((1+\log n)^k)$.
Thus $\mathcal A_R(n)$ can be constructed in
polynomial time in $n$ for fixed $\Delta$.

Let $\mathcal A_R(n)=\{a_1,\ldots,a_q\}$,
where $a_1<\cdots<a_q$.
We next determine the possible cycle multiplicities
for each degree class.
For each $1\leq d\leq\Delta$, we enumerate all
tuples of nonnegative integers $(m_{a_i,d})_{i=1}^q$
satisfying
\[
 \sum_{i=1}^q a_i m_{a_i,d}=n_d.
\]
Such tuples can be generated recursively.
We first choose $m_{a_1,d}$ from zero to
$\lfloor n_d/a_1\rfloor$ and then apply the same
procedure to the remaining cycle lengths, with
$n_d-a_1m_{a_1,d}$ vertices left to be assigned
to cycles.
A tuple is accepted if no vertices remain after
the multiplicity of the last cycle length has
been determined.
By combining the tuples obtained for all degree
classes, we obtain all cycle types with degree-class
sizes $\popvec$ whose cycle lengths belong to
$\mathcal A_R(n)$.

However, not all of these cycle types are candidate
cycle types with common rough factor $R$.
We retain a cycle type $\ctype$ only if
$R_{\ctype}=R$ and the degree restriction in
Corollary~\ref{cor:support} is satisfied.
In particular, requiring $R_{\ctype}=R$ prevents
the same cycle type from being retained for
different choices of $R$.
Conversely, every candidate cycle type is obtained
when $R=R_{\ctype}$, since this value of $R$ is
among the divisors of $D$ considered above.
Hence the procedure generates every element of
$\mathcal M_\Delta(\popvec)$ exactly once.

It remains to bound the running time of the
procedure.
Since each cycle multiplicity is at most $n$,
there are at most $(n+1)^q$ possible multiplicity
tuples for each degree class.
The number of recursive calls required to generate
these tuples is at most $(q+1)(n+1)^q$.
Combining the tuples for all $\Delta$ degree
classes gives at most $(n+1)^{\Delta q}$ cycle types
to be examined for each $R$.
Since the arithmetic operations and the tests for
each cycle type require only polynomial time in
$n$, the total running time for a given $R$ is
$(n+1)^{O_\Delta(q)}$ in the standard bit model.

By the bound on $|\mathcal A_R(n)|$ established
above, we have $q=O_\Delta((1+\log n)^k)$
uniformly in $R$.
Together with the fact that there are at most
$n$ choices for $R$, this gives an upper bound of
\[
 n(n+1)^{O_\Delta((1+\log n)^k)}
 =\exp\!\left(O_\Delta((1+\log n)^{k+1})\right)
\]
on the running time of the entire procedure.
The number of candidate cycle types is also
bounded by this quantity.
Finally, since the cycle lengths of each candidate
cycle type belong to $\mathcal A_R(n)$ for some $R$,
their number of distinct values is at most
$O_\Delta((1+\log n)^k)$.
\end{proof}


We summarize the generation procedure described
in the proof of Proposition~\ref{prop:type-count}
in Algorithm~\ref{alg:candidate-types}.
Here, the auxiliary function \textsc{Multiplicities}
enumerates the tuples of cycle multiplicities
for a given degree class.

\begin{breakablealgorithm}
\algcaption{Generation of candidate cycle types}
           {alg:candidate-types}
\begin{algorithmic}[1]
\Require Degree bound $\Delta\geq3$ and degree-class sizes
         $\popvec=(n_d)_{d=1}^{\Delta}$,
         with $n=\sum_{d=1}^{\Delta}n_d>0$.
\Ensure All candidate cycle types in
        $\mathcal M_\Delta(\popvec)$,
        each generated exactly once.

\Function{Multiplicities}{$A=(a_1,\ldots,a_q),i,N$}
  \If{$i=q+1$}
    \State \algyield\ the empty tuple if $N=0$
    \State \Return
  \EndIf
  \For{$h=0,\ldots,\lfloor N/a_i\rfloor$}
    \For{each tuple $\mathbf v$ yielded by
         \Call{Multiplicities}{$A,i+1,N-ha_i$}}
      \State \algyield\ the tuple obtained by
             prepending $h$ to $\mathbf v$
    \EndFor
  \EndFor
\EndFunction

\Statex
\Statex \textbf{Main procedure}
\State $D\gets\gcd\{n_d:n_d>0\}$
\For{each $(\Delta-1)$-rough divisor $R$ of $D$}
  \State Let $A=(a_1,\ldots,a_q)$ be the increasing
         list of $\mathcal A_R(n)$ given by
         \eqref{eq:restricted-support}
  \State $\mathcal H_d\gets$ the tuples yielded by
         \Call{Multiplicities}{$A,1,n_d$}
         for $d=1,\ldots,\Delta$
  \For{each $(\mathbf h_1,\ldots,\mathbf h_\Delta)
        \in\mathcal H_1\times\cdots\times\mathcal H_\Delta$}
    \State Set $m_{a_i,d}\gets(\mathbf h_d)_i$
           and all other entries to zero
    \If{$R_{\ctype}=R$ and $\ctype$ satisfies the
        degree restriction in
        Corollary~\ref{cor:support}}
      \State \algyield\ $\ctype$
    \EndIf
  \EndFor
\EndFor
\end{algorithmic}
\end{breakablealgorithm}


\section{Counting Connected Graphs Fixed by a Permutation}
\label{sec:fixed-counting}

In this section, we develop an algorithm for computing
$F_\sigma(\jdm)$ for a given permutation
$\sigma\in\Gamma_{\jdm}$.
As described in Section~\ref{sec:preliminaries},
every graph fixed by $\sigma$ can be constructed
by selecting joining and internal orbits.
We make these choices one cycle of $\sigma$ at a time,
as in the counting method of Cheng and
Xu~\cite{ChengXu2026}.
To count connected realizations, however, we also
need to keep track of how the vertices are connected
by the edges already selected.
We show that this information can be represented
without retaining the entire partially constructed
graph.

\subsection{Cycle-by-Cycle Graph Construction}
\label{subsec:partial-graphs}

In this subsection, we describe how to construct
a graph fixed by a given permutation $\sigma$ 
by successively processing the cycles of $\sigma$.
In particular, we specify the order in which the
cycles are processed so that the connectedness
of the resulting graph can be examined during
its construction.

Initially, all edge orbits of $\sigma$ are undecided,
that is, we have not yet determined whether they
are to be included in the edge set.
At each step, we choose one cycle of $\sigma$,
which we call the \emph{source cycle}, and decide
whether to include each of the undecided edge orbits
incident with it.
Once these decisions have been made, the source
cycle is said to be \emph{processed}.
We call the cycles that have not yet been processed
\emph{active cycles}.
In particular, all cycles are initially active.

To determine the order in which the cycles are
processed, we first designate one cycle of $\sigma$
as the \emph{root cycle}, denoted by $C_0$.
Let $a_0$ denote its length.
For definiteness, we choose a cycle of minimum length,
breaking ties first by degree class and then by
a fixed ordering of the cycles of $\sigma$.

We say that a vertex is \emph{reached} if it belongs
to the root cycle $C_0$ or is connected to a vertex
of $C_0$ by a path consisting of edges selected so far.
Since $C_0$ is preserved by $\sigma$ and the selected
edge set is a union of edge orbits, the set of reached
vertices is also preserved by $\sigma$.
Consequently, for each cycle of $\sigma$, either
all of its vertices are reached or none of them is.
We call a cycle \emph{reached} in the former case
and \emph{unreached} in the latter case.
Initially, only the root cycle is reached.
Suppose that a joining orbit between a reached
cycle of length $a$ and an unreached cycle of
length $b$ is selected.
As shown in Section~\ref{sec:preliminaries},
each vertex of the latter cycle is incident with
$a/\gcd(a,b)$ edges of this orbit.
Since $a/\gcd(a,b)\geq1$, every vertex of the
unreached cycle becomes adjacent to at least
one reached vertex.
Thus the entire cycle becomes reached.
Since selected edges are never removed, a reached
cycle remains reached even after it has been processed.

We now describe the construction procedure in detail.
At each step of the procedure, we choose one of
the reached active cycles as the source cycle
according to a fixed deterministic rule.
Since all edge orbits incident with processed cycles
have already been decided, the edge orbits that
remain to be considered at this step are the
internal orbits of the source cycle and the joining
orbits between the source cycle and the other
active cycles.

Among these edge orbits, we select a subset to be
included in the graph and exclude all the others.
Together with the edges selected in previous steps,
the newly selected edges must satisfy the following
conditions:
\begin{enumerate}[label=(\roman*)]
 \item The degree of each vertex in the source cycle
 is equal to its prescribed degree.
 \item The degree of each vertex in the other
 active cycles is at most its prescribed degree.
 \item For each $1\leq d\leq e\leq\Delta$, the number
 of selected edges with one endpoint in $V_d$ and
 the other in $V_e$ is at most $J_{de}$.
\end{enumerate}
If no subset satisfies these conditions,
the current selection of edges cannot be extended
to a realization of $\jdm$.
Having made these decisions, we mark the source
cycle as processed.
Any previously unreached cycle joined to the source
cycle by at least one selected joining orbit is now
marked as reached.
We repeat this procedure until no reached active
cycle remains.

\begin{figure}[tbp]
\centering
\begin{tikzpicture}[
  graph edge,
  font=\small,
  pg processed/.style={vertex,inner sep=0pt,minimum size=5pt},
  pg reached/.style={openvertex,inner sep=0pt,minimum size=5pt},
  pg unreached/.style={circle,draw=black!65,densely dashed,
    fill=white,inner sep=0pt,minimum size=5pt},
  pg boundary/.style={draw,dashed,rounded corners=2pt,line width=.5pt},
  pg status/.style={font=\scriptsize,inner sep=1pt}
]
\foreach \stage/\shift/\last/\panel/\components in {
  0/0cm/0.38/{(a) Initial configuration}/{Two explored components},
  1/5.35cm/1.58/{(b) After processing $C_0$}/{Two explored components},
  2/10.70cm/2.78/{(c) After processing $C_1$}/{One explored component}}
{
  \begin{scope}[xshift=\shift]
    \draw[pg boundary] (-.38,-.31) rectangle (\last,1.51);
    \foreach \i/\x in {0/0,1/1.2,2/2.4}{
      \coordinate (v\i-0) at (\x,1.2);
      \coordinate (v\i-1) at (\x,0);
      \node at (\x,1.88) {$C_{\i}$};
    }
    \ifnum\stage>0\relax
      \draw (v0-0)--(v1-0) (v0-1)--(v1-1);
    \fi
    \ifnum\stage>1\relax
      \draw (v1-0)--(v2-0) (v1-1)--(v2-1)
            (v1-0)--(v1-1);
    \fi
    \foreach \i/\x in {0/0,1/1.2,2/2.4}{
      \ifnum\i<\stage\relax
        \foreach \j in {0,1}{\node[pg processed] at (v\i-\j) {};}
        \node[pg status] at (\x,-.61) {P};
      \else
        \ifnum\i=\stage\relax
          \foreach \j in {0,1}{\node[pg reached] at (v\i-\j) {};}
          \node[pg status] at (\x,-.61) {R};
        \else
          \foreach \j in {0,1}{\node[pg unreached] at (v\i-\j) {};}
          \node[pg status,text=black!65] at (\x,-.61) {U};
        \fi
      \fi
    }
    \node at (1.2,-1.06) {\panel};
    \node[font=\scriptsize] at (1.2,-1.47) {\components};
  \end{scope}
}
\draw[-{Latex[length=2mm]},line width=.55pt] (3.15,.60)--(4.60,.60);
\draw[-{Latex[length=2mm]},line width=.55pt] (8.50,.60)--(9.95,.60);
\begin{scope}[yshift=-2.16cm,font=\footnotesize]
  \node[pg processed] at (-.1,0) {};
  \node[anchor=west] at (.12,0) {P: Processed};
  \node[pg reached] at (3.2,0) {};
  \node[anchor=west] at (3.42,0) {R: Reached active};
  \node[pg unreached] at (7.25,0) {};
  \node[anchor=west] at (7.47,0) {U: Unreached};
  \draw[pg boundary] (10.47,-.13) rectangle (10.98,.13);
  \node[anchor=west] at (11.10,0) {Explored graph};
\end{scope}
\end{tikzpicture}
\caption{Successive stages in the construction of a graph
fixed by a permutation with three cycles $C_0,C_1,C_2$
of length two.
The prescribed degrees of their vertices are one, three,
and one, respectively, and the nonzero JDM entries are
$J_{13}=4$ and $J_{33}=1$.
In (b), processing $C_0$ selects a joining orbit to $C_1$.
In (c), processing $C_1$ selects its diameter matching
and a joining orbit to $C_2$, merging the two explored
components into one.
The remaining active cycle $C_2$ is then processed
without selecting any further edge orbits.}
\label{fig:partial-graph-construction}
\end{figure}
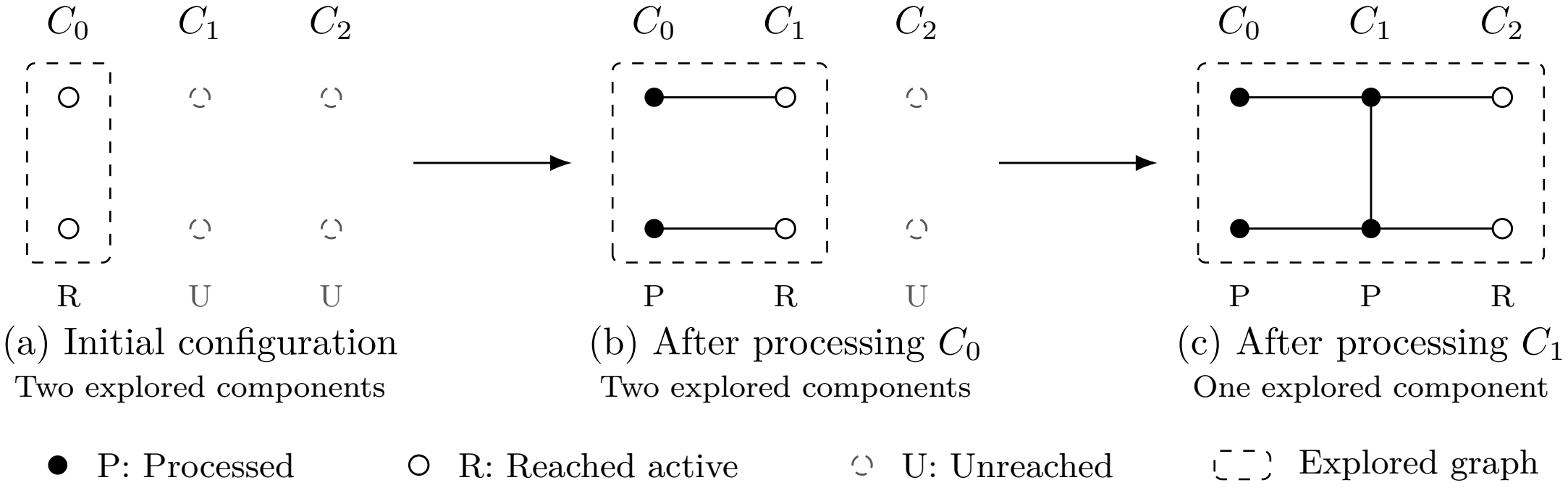

At the beginning of the procedure and after each
step, we call the graph whose vertex set consists
of the reached vertices and whose edge set consists
of the edges selected so far the \emph{explored graph}.
Initially, this graph consists of the $a_0$ isolated
vertices of the root cycle $C_0$.
In particular, the explored graph need not be
connected.
Since both its vertex set and its edge set are
preserved by $\sigma$, the restriction of $\sigma$
to the reached vertices is an automorphism of
the explored graph.
Figure~\ref{fig:partial-graph-construction}
illustrates the above construction procedure.

We call any finite sequence of steps performed
according to the above procedure, starting before
any cycle has been processed, a valid
\emph{exploration history}.
We also allow the empty sequence, corresponding
to the stage before the root cycle is processed.

An important property of the above procedure is
that an edge orbit remains undecided if and only
if both endpoints of each pair in the orbit
belong to active cycles.
In particular, the degrees of the processed
vertices cannot change in subsequent steps.
Thus, when counting the possible completions of
the explored graph, we only need to determine
which edge orbits among the active cycles are to
be selected.
However, to ensure that the completed graph is
connected, we still need information about the
connected components of the explored graph.

\subsection{Tracking Connected Components}
\label{subsec:connected-components}

As illustrated in Figure~\ref{fig:partial-graph-construction},
the explored graph may have several connected
components, which may merge as new edge orbits
are selected.
In this subsection, we investigate the structure
of these components and show how to compute
their number after each step of the construction
procedure without retaining the entire explored graph.

We first consider the action of $\sigma$ on the
connected components of the explored graph.
Recall from Section~\ref{subsec:partial-graphs}
that the restriction of $\sigma$ to the reached
vertices is an automorphism of the explored graph.
Thus $\sigma$ induces a permutation of its
connected components.
The following lemma describes this permutation
and the distribution of the vertices of each
reached cycle among the components.

\begin{lemma}\label{lem:cyclic-components}
Consider the explored graph obtained from a valid
exploration history, and let $K$ be the number of
its connected components.
Every connected component contains at least one
vertex of the root cycle $C_0$.
Moreover, the vertex sets of the connected components
can be indexed as $Q_0,\ldots,Q_{K-1}$ so that
\[
 \sigma(Q_i)=Q_{i+1}
 \qquad (0\leq i<K),
\]
where the indices are taken modulo $K$.
For every reached cycle $C$ of $\sigma$ of length $a$,
we have $K\mid a$.
Moreover, the vertices of $C$ can be indexed as
$C=(x_0,\ldots,x_{a-1})$ so that
\[
 \sigma(x_i)=x_{i+1}
 \quad\text{and}\quad
 x_i\in Q_i
 \qquad (0\leq i<a),
\]
where the subscripts of $x_i$ and $Q_i$ are taken
modulo $a$ and $K$, respectively.
In particular, every reached cycle contains
vertices in all $K$ connected components.
\end{lemma}

\begin{proof}
By the definition of a reached vertex, every
vertex of the explored graph either belongs to
$C_0$ or is connected to a vertex of $C_0$ by a
path in the explored graph.
Hence every connected component contains at least
one vertex of $C_0$.

Let $Q$ and $Q'$ be the vertex sets of any two
connected components.
Choose vertices $x\in Q\cap C_0$ and
$y\in Q'\cap C_0$.
Since $x$ and $y$ belong to the same cycle of
$\sigma$, there exists an integer $k$ such that
$\sigma^k(x)=y$.
Since $\sigma$ induces a permutation of the
connected components, it follows that
$\sigma^k(Q)=Q'$.
Thus the action of $\sigma$ on the connected
components is transitive.
We may therefore index their vertex sets as
$Q_0,\ldots,Q_{K-1}$ so that
$\sigma(Q_i)=Q_{i+1}$, with the indices taken
modulo $K$.

Now let $C$ be a reached cycle of length $a$.
Choose any vertex $x\in C$, and let $Q_j$ be
the vertex set of the connected component
containing $x$.
Since $\sigma$ acts transitively on the connected
components, there exists a nonnegative integer $k$
such that $\sigma^k(Q_j)=Q_0$.
Since $C$ is preserved by $\sigma$, the vertex
$x_0\coloneqq\sigma^k(x)$ belongs to $C\cap Q_0$.
Put $x_i\coloneqq\sigma^i(x_0)$ for $0\leq i<a$.
Since $\sigma(Q_i)=Q_{i+1}$, we have $x_i\in Q_i$
for every $0\leq i<a$.
Moreover, since $\sigma^a(x_0)=x_0$,
we must have $\sigma^a(Q_0)=Q_0$.
As $\sigma^a(Q_0)=Q_a$, it follows that $K\mid a$.
Consequently, every connected component contains
at least one vertex of $C$.
\end{proof}

Fix an indexing $Q_0,\ldots,Q_{K-1}$ of the
connected components as in
Lemma~\ref{lem:cyclic-components}.
For a reached cycle $C=(x_0,\ldots,x_{a-1})$,
we call its cyclic indexing a \emph{normalized indexing}
if $x_0\in Q_0$.
By Lemma~\ref{lem:cyclic-components}, such an
indexing always exists and satisfies $x_i\in Q_i$
for every $0\leq i<a$.
In what follows, we use normalized indexings
for all reached cycles.
This choice only determines which vertex is
written first in each cycle and does not change
the original vertex labels.

With these indexings, two vertices with indices
$i$ and $j$, possibly belonging to different
reached cycles, belong to the same connected
component if and only if $i\equiv j\pmod K$.
Thus, once the indexings are normalized,
we need only know $K$ to determine whether
two reached vertices belong to the same
connected component.
Moreover, since every reached cycle meets
all $K$ components, every connected component
contains at least one active vertex whenever
there is a reached active cycle.

We now use normalized indexings to determine how
the number of connected components changes when
a source cycle is processed.
Let $C$ be the source cycle at a given step.
We call each of the other active cycles a
\emph{target cycle}.
Let $a$ be the length of $C$ and $b$ the length
of a target cycle $D$.
As described in Section~\ref{sec:preliminaries},
the joining orbits between $C$ and $D$ are
specified by their offsets, which we represent
by integers $0,\ldots,g-1$, where
$g\coloneqq\gcd(a,b)$.
We use normalized indexings for the source cycle
and all reached target cycles, and arbitrary
cyclic indexings for unreached target cycles.

We first examine how the connected components
change when an internal orbit or a set of joining
orbits to a single target cycle is added.
We then combine these results to determine the
number of connected components after a complete
step of the construction procedure.

\begin{lemma}\label{lem:gcd-update}
Suppose that the explored graph has $K$ connected
components before processing a source cycle $C$
of length $a$.
Then the following hold.
\begin{enumerate}[label=(\roman*)]
 \item If only the internal orbit of distance $j$
 in $C$ is added to the explored graph, the number
 of connected components becomes $\gcd(K,j)$.

 \item Let $D$ be a target cycle of length $b$,
 and let $S=\{s_1,\ldots,s_\ell\}$ be a nonempty
 set of offsets of joining orbits between $C$
 and $D$.
Add only these joining orbits to the explored
graph, together with the vertices of $D$ if
$D$ is unreached.
Then the number of connected components becomes
 \begin{equation}\label{eq:gcd-update}
  \begin{cases}
   \gcd(K,s_1,\ldots,s_\ell),
   &\text{if $D$ is reached},\\[2pt]
   \gcd(K,b,s_1-s_0,\ldots,s_\ell-s_0),
   &\text{if $D$ is unreached},
  \end{cases}
 \end{equation}
 where $s_0$ is any element of $S$.

 \item Suppose that, in processing $C$, we select
 internal orbits of distances $j_1,\ldots,j_m$
 and joining orbits to target cycles
 $D_1,\ldots,D_h$.
 For each $1\leq i\leq h$, let $\eta_i$ be the
 number of connected components obtained by
 adding only the selected joining orbits
 between $C$ and $D_i$, as given by
 \eqref{eq:gcd-update}.
 Then the number of connected components after
 processing $C$ is
 \[
  K'=\gcd(K,j_1,\ldots,j_m,\eta_1,\ldots,\eta_h).
 \]
 Here, the list $j_1,\ldots,j_m$ or
 $\eta_1,\ldots,\eta_h$ is omitted if $m=0$
 or $h=0$, respectively, and we use the
 convention that $\gcd(K)=K$.
\end{enumerate}
\end{lemma}

\begin{proof}
Let $Q_0,\ldots,Q_{K-1}$ be the vertex sets of
the connected components before processing $C$,
indexed as in Lemma~\ref{lem:cyclic-components}.
Write the source cycle as $C=(x_0,\ldots,x_{a-1})$
using its normalized indexing.
We first explain how the number of connected
components can be computed from the differences
between component indices.
After new edge orbits are added, we write
$i\sim i'$ if $Q_i$ and $Q_{i'}$ are contained
in the same connected component of the resulting graph.
Suppose that this equivalence relation is generated
by the relations
\[
 i\sim i+t_j
 \qquad (0\leq i<K,\ 1\leq j\leq p)
\]
for some integers $t_1,\ldots,t_p$,
where the component indices are taken modulo $K$.
Then $i\sim i'$ holds if and only if $i'-i$
is an integer linear combination of
$K,t_1,\ldots,t_p$.
By B\'ezout's identity, this is equivalent to
\[
 i\equiv i'\pmod q,
 \qquad q=\gcd(K,t_1,\ldots,t_p).
\]
Thus the number of equivalence classes is $q$.
If every newly added vertex is connected to
a vertex of the original explored graph,
then $q$ is also the number of connected
components of the resulting graph.

To prove (i), recall that the internal orbit
of distance $j$ consists of the edges
$\{x_i,x_{i+j}\}$ for $0\leq i<a$.
Since the indexing of $C$ is normalized,
we have $x_i\in Q_i$ and $x_{i+j}\in Q_{i+j}$.
Moreover, since $K\mid a$, every component index
occurs among the indices of the vertices of $C$.
Hence adding this internal orbit generates
precisely the relations
\[
 i\sim i+j
 \qquad (0\leq i<K).
\]
By the above observation, the resulting number
of connected components is $\gcd(K,j)$.

To prove (ii), write $D=(y_0,\ldots,y_{b-1})$
and put $g\coloneqq\gcd(a,b)$.
First suppose that $D$ is reached.
By Lemma~\ref{lem:cyclic-components},
we have $K\mid a$ and $K\mid b$, and hence $K\mid g$.
By \eqref{eq:joining-orbit}, every edge
$\{x_i,y_j\}$ in the joining orbit of offset $s$
satisfies
\[
 j-i\equiv s\pmod g.
\]
Since $K\mid g$, we also have
$j-i\equiv s\pmod K$.
As both $C$ and $D$ have normalized indexings,
the endpoints of this edge belong to components
whose indices differ by $s$ modulo $K$.
Conversely, for every $0\leq i<a$, the edge
$\{x_i,y_{i+s}\}$ belongs to the joining orbit
of offset $s$.
Since $K\mid a$, adding this orbit generates
the relations $i\sim i+s$ for all $0\leq i<K$.
Thus, when the joining orbits of offsets
$s_1,\ldots,s_\ell$ are added, the resulting
number of connected components is
$\gcd(K,s_1,\ldots,s_\ell)$.

Next suppose that $D$ is unreached.
In this case, the vertices of $D$ do not yet
belong to the explored graph.
Adding the selected joining orbits may therefore
connect previously distinct components through
a common neighbor in $D$.

Choose any $s_0\in S$.
For every $0\leq i<a$, both $x_i$ and $x_{i+g}$
are adjacent to $y_{i+s_0}$ in the joining orbit
of offset $s_0$.
Thus these two vertices belong to the same
connected component after the orbit is added.
Since the indexing of $C$ is normalized,
this gives the relation $i\sim i+g$.
Similarly, for any $s\in S$, the vertex $x_i$
is adjacent to $y_{i+s}$ in the joining orbit
of offset $s$, and the vertex $x_{i+s-s_0}$
is adjacent to the same vertex in the joining
orbit of offset $s_0$.
This gives the relation $i\sim i+s-s_0$.
Consequently, adding the selected joining orbits
generates the relations
\[
 i\sim i+g
 \quad\text{and}\quad
 i\sim i+s-s_0
 \qquad (0\leq i<K,\ s\in S).
\]

We now show that these relations account for
all mergers of the original connected components.
Suppose that two vertices $x_i$ and $x_{i'}$
have a common neighbor $y_j$ through joining
orbits of offsets $s,s'\in S$, respectively.
Then
\(
 j-i\equiv s\pmod g
\)
and
\(
 j-i'\equiv s'\pmod g.
\)
Subtracting the second congruence from the first,
we obtain
\[
 i'-i\equiv s-s'\pmod g.
\]
Since $s-s'=(s-s_0)-(s'-s_0)$, the difference
$i'-i$ is an integer linear combination of
$g$, $s-s_0$, and $s'-s_0$.
Hence the relation $i\sim i'$ is already
implied by the relations obtained above.

Since no edges within $D$ are added,
every connection between the original components
through vertices of $D$ is generated by such
pairs of edges with a common endpoint in $D$.
Moreover, every vertex of $D$ is adjacent to
at least one vertex of $C$.
Thus no new connected component disjoint from
the original explored graph is created.
By the above observation, the resulting number
of connected components is
\(
 \gcd(K,g,s_1-s_0,\ldots,s_\ell-s_0).
\)
Since $K\mid a$ and $g=\gcd(a,b)$, we have
$\gcd(K,g)=\gcd(K,b)$.
The above expression is therefore equal to
\[
 \gcd(K,b,s_1-s_0,\ldots,s_\ell-s_0),
\]
which proves the second case of
\eqref{eq:gcd-update}.

Finally, to prove (iii), we consider all the
edge orbits selected when processing $C$.
By the proof of (i), each selected internal orbit
of distance $j_u$ generates the relations
$i\sim i+j_u$ for all $0\leq i<K$.
By the proof of (ii), adding only the selected
joining orbits between $C$ and $D_v$ generates
the equivalence relation given by congruence
modulo $\eta_v$.
This equivalence relation is generated by
the relations $i\sim i+\eta_v$ for all
$0\leq i<K$.

Every newly added edge either joins two vertices
of the original explored graph or joins a vertex
of $C$ to a vertex of a previously unreached
target cycle.
Since no edges between newly reached vertices
are added at this step, all mergers of the
original components are generated by the
relations described in (i) and (ii).
Furthermore, every newly reached vertex is
adjacent to a vertex of $C$.
Combining all these relations, we obtain
\[
 K'=\gcd(K,j_1,\ldots,j_m,\eta_1,\ldots,\eta_h).
\]
This completes the proof.
\end{proof}

The distinction between the two cases of
\eqref{eq:gcd-update} can be seen by considering
a single joining orbit.
If the target cycle is already reached, adding
the joining orbit of offset zero does not change
the number of connected components.
If the target cycle is unreached and has length $b$,
adding any single joining orbit gives
$\gcd(K,b)$ connected components, regardless
of its offset.
In particular, the number of connected components
decreases if $K\nmid b$.

We next consider how to maintain normalized
indexings after processing a source cycle.
Let $Q_0,\ldots,Q_{K-1}$ be the vertex sets of
the connected components before processing
the source cycle, and let $K'$ be the number
of connected components after processing it.
The proof of Lemma~\ref{lem:gcd-update} shows
that $K'\mid K$ and that $Q_i$ and $Q_j$ are
contained in the same new connected component
if and only if $i\equiv j\pmod{K'}$.
Thus we can index the vertex sets of the new
connected components as $Q'_0,\ldots,Q'_{K'-1}$
so that $Q_i\subseteq Q'_i$ for every $0\leq i<K$,
where the subscripts of $Q'_i$ are taken modulo $K'$.
Since $\sigma(Q_i)=Q_{i+1}$, we also have
$\sigma(Q'_i)=Q'_{i+1}$.
Consequently, the indexings of all previously
reached cycles remain normalized with respect
to the new connected components.
Now consider a newly reached target cycle
$D=(y_0,\ldots,y_{b-1})$, and let
$C=(x_0,\ldots,x_{a-1})$ be the source cycle
with its normalized indexing.
Choose any offset $s_0$ of a selected joining
orbit between $C$ and $D$.
By \eqref{eq:joining-orbit}, this orbit contains
the edge $\{x_0,y_{s_0}\}$.
Since $x_0\in Q_0\subseteq Q'_0$, we have
$y_{s_0}\in Q'_0$.
Hence choosing $y_{s_0}$ as the first vertex
in the cyclic indexing of $D$ gives a normalized
indexing with respect to the new connected components.

The formulas in Lemma~\ref{lem:gcd-update}
are related to connectivity criteria for
generalized voltage graphs.
Poto\v{c}nik and Toledo~\cite[Theorem~33]{PotocnikToledo2021}
give a connectivity criterion based on subgroup
generation after normalizing the voltages with
respect to a spanning tree.
In the cyclic setting, a connectivity criterion
in terms of the greatest common divisor of
vertex-orbit lengths and voltages is given
in~\cite[Theorem~6.8]{PotocnikToledoCubic2021}.
In our construction, the same principle allows
us to determine the number of connected components
at each step without retaining the entire
explored graph.

\subsection{Counting States and Connected Completions}
\label{subsec:counting-states}

In the previous subsection, we showed that,
by using normalized indexings, the information
about the connected components of the explored
graph can be represented by their number $K$.
To count the ways of extending the explored
graph to a connected realization of $\jdm$,
we also need information about the active cycles
and the edges that remain to be selected.
In this subsection, we introduce a counting state
that records the information required for this
counting problem and prove that the number of
such extensions depends only on this state,
rather than on the entire exploration history.

Consider a valid exploration history.
Since the degrees of the processed vertices
are already equal to their prescribed degrees,
we only need to consider the degree requirements
of the active vertices.
Let $C$ be an active cycle contained in $V_d$.
Since the edges selected so far form a union
of edge orbits of $\sigma$, every vertex of $C$
has the same degree with respect to the selected edges.
We define the \emph{residual degree} $r$ of $C$
as the number of additional edges required
at each vertex of $C$ to attain its prescribed
degree $d$.
By construction, we have $0\leq r\leq d$.

For each active cycle, let $t=1$ if the cycle
is reached and $t=0$ otherwise.
We classify the active cycles according to their
length $a$, prescribed degree $d$, residual
degree $r$, and reached indicator $t$,
and call the tuple $(a,d,r,t)$ the \emph{category}
of an active cycle.
Extending the histogram of Cheng and
Xu~\cite[Definition~3.1]{ChengXu2026},
we define the \emph{histogram} of the active cycles by
\[
 \hist\coloneqq(H_{a,d,r,t})_{
 a\geq1,\ 1\leq d\leq\Delta,\
 0\leq r\leq d,\ t\in\{0,1\}},
\]
where $H_{a,d,r,t}$ is the number of active
cycles in category $(a,d,r,t)$.

We also need to record how many edges remain
to be selected between each pair of degree classes.
For each $1\leq d\leq e\leq\Delta$, let $B_{de}$
be the difference between $J_{de}$ and the number
of edges already selected with one endpoint in
$V_d$ and the other in $V_e$.
We call the upper-triangular matrix
\[
 \budget\coloneqq(B_{de})_{1\leq d\leq e\leq\Delta}
\]
the \emph{remaining joint-degree budget}.

Let $K$ be the number of connected components
of the explored graph.
We define the \emph{counting state} by
\begin{equation}\label{eq:counting-state}
 s\coloneqq(\hist,\budget,K).
\end{equation}
A counting state is called \emph{valid} if it
arises from a valid exploration history.
By counting the additional edge incidences required
at vertices in $V_d$ in the same way as in
\eqref{eq:jdm-consistency}, we obtain
\begin{equation}\label{eq:residual-consistency}
 \sum_{a,r,t}arH_{a,d,r,t}
 =
 2B_{dd}+\sum_{e<d}B_{ed}+\sum_{e>d}B_{de}
 \qquad(1\leq d\leq\Delta).
\end{equation}
In particular, every valid counting state satisfies
\eqref{eq:residual-consistency}.

Let $\mathscr H$ be a valid exploration history
and let $E_0$ be the set of edges selected in
$\mathscr H$.
We call an edge set $E^+$ a \emph{connected completion}
of $\mathscr H$ if $E^+$ is a union of undecided
edge orbits and the graph $(V,E_0\cup E^+)$ is
a connected realization of $\jdm$ in which
every vertex of $V_d$ has degree $d$.
Let $\completion(\mathscr H)$ denote the set
of all connected completions of $\mathscr H$.
Before showing that the counting state determines
$|\completion(\mathscr H)|$, we give an example
illustrating why the histogram $\hist$ and the
remaining joint-degree budget $\budget$ alone
are insufficient.

\begin{example}\label{ex:component-information}
Consider a permutation $\sigma$ consisting of
two cycles $C=(x_0,\ldots,x_5)$ and
$D=(y_0,\ldots,y_5)$ in $V_3$, with $J_{33}=18$
and all other JDM entries zero.
Let $C$ be the root cycle.
We consider two exploration histories in which
$C$ is processed by selecting the internal orbit
of distance one or two, respectively, together
with the joining orbit of offset zero between
$C$ and $D$.

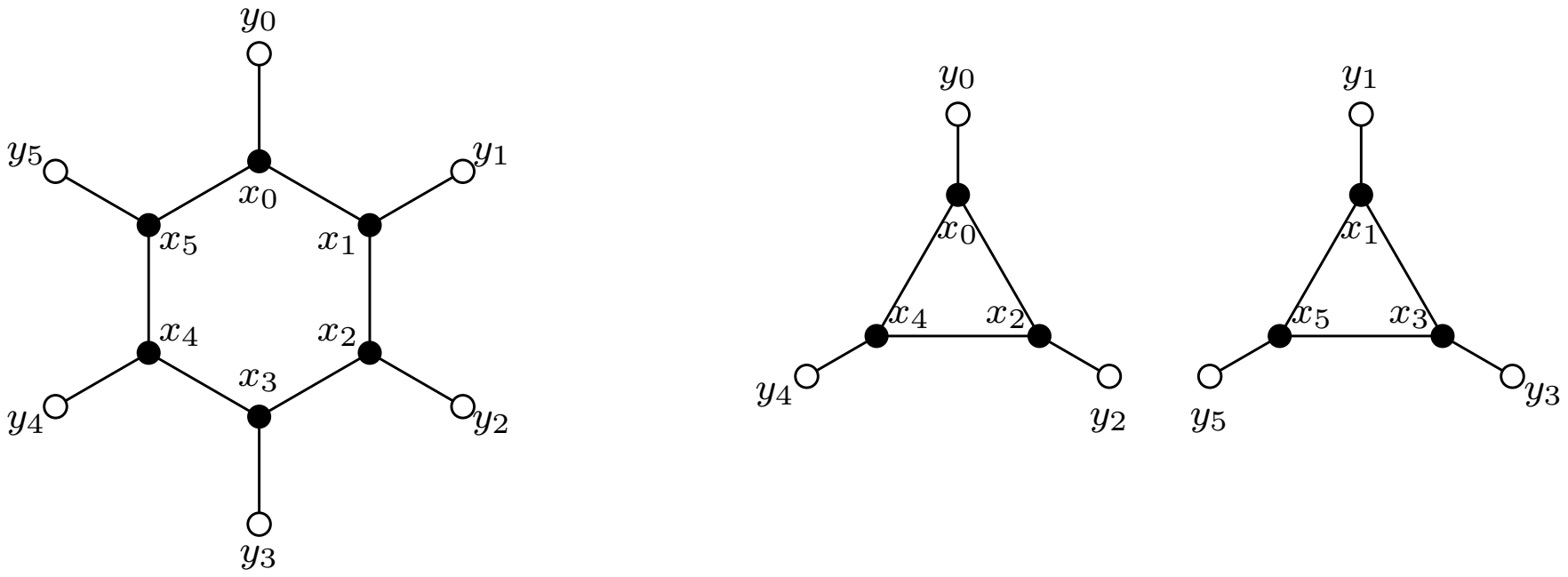
\begin{figure}[tbp]
\centering
\begin{tikzpicture}[graph edge,font=\scriptsize]
\begin{scope}[xshift=2.1cm,yshift=2cm]
\coordinate (x0) at (0.0000,0.9500);
\coordinate (y0) at (0.0000,1.7500);
\coordinate (x1) at (0.8227,0.4750);
\coordinate (y1) at (1.5155,0.8750);
\coordinate (x2) at (0.8227,-0.4750);
\coordinate (y2) at (1.5155,-0.8750);
\coordinate (x3) at (0.0000,-0.9500);
\coordinate (y3) at (0.0000,-1.7500);
\coordinate (x4) at (-0.8227,-0.4750);
\coordinate (y4) at (-1.5155,-0.8750);
\coordinate (x5) at (-0.8227,0.4750);
\coordinate (y5) at (-1.5155,0.8750);
\draw (x0)--(x1)--(x2)--(x3)--(x4)--(x5)--cycle;
\draw (x0)--(y0);
\node[vertex] at (x0) {};
\node[openvertex] at (y0) {};
\node at (0.0000,0.6800) {$x_0$};
\node at (0.0000,2.0000) {$y_0$};
\draw (x1)--(y1);
\node[vertex] at (x1) {};
\node[openvertex] at (y1) {};
\node at (0.5889,0.3400) {$x_1$};
\node at (1.7321,1.0000) {$y_1$};
\draw (x2)--(y2);
\node[vertex] at (x2) {};
\node[openvertex] at (y2) {};
\node at (0.5889,-0.3400) {$x_2$};
\node at (1.7321,-1.0000) {$y_2$};
\draw (x3)--(y3);
\node[vertex] at (x3) {};
\node[openvertex] at (y3) {};
\node at (0.0000,-0.6800) {$x_3$};
\node at (0.0000,-2.0000) {$y_3$};
\draw (x4)--(y4);
\node[vertex] at (x4) {};
\node[openvertex] at (y4) {};
\node at (-0.5889,-0.3400) {$x_4$};
\node at (-1.7321,-1.0000) {$y_4$};
\draw (x5)--(y5);
\node[vertex] at (x5) {};
\node[openvertex] at (y5) {};
\node at (-0.5889,0.3400) {$x_5$};
\node at (-1.7321,1.0000) {$y_5$};
\node[font=\small,align=center] at (0,-2.65) {(a) Internal distance $1$ ($K=1$)\\
Two connected completions};
\end{scope}
\begin{scope}[xshift=8.8cm,yshift=2cm]
\coordinate (u0) at (-1.5000,0.7000);
\coordinate (v0) at (-1.5000,1.3000);
\coordinate (u2) at (-0.8938,-0.3500);
\coordinate (v2) at (-0.3742,-0.6500);
\coordinate (u4) at (-2.1062,-0.3500);
\coordinate (v4) at (-2.6258,-0.6500);
\draw (u0)--(u2)--(u4)--cycle;
\draw (u0)--(v0);
\node[vertex] at (u0) {};
\node[openvertex] at (v0) {};
\node at (-1.5000,0.4200) {$x_0$};
\node at (-1.5000,1.5700) {$y_0$};
\draw (u2)--(v2);
\node[vertex] at (u2) {};
\node[openvertex] at (v2) {};
\node at (-1.1363,-0.2100) {$x_2$};
\node at (-0.3742,-0.9800) {$y_2$};
\draw (u4)--(v4);
\node[vertex] at (u4) {};
\node[openvertex] at (v4) {};
\node at (-1.8637,-0.2100) {$x_4$};
\node at (-2.8597,-0.7850) {$y_4$};
\coordinate (u1) at (1.5000,0.7000);
\coordinate (v1) at (1.5000,1.3000);
\coordinate (u3) at (2.1062,-0.3500);
\coordinate (v3) at (2.6258,-0.6500);
\coordinate (u5) at (0.8938,-0.3500);
\coordinate (v5) at (0.3742,-0.6500);
\draw (u1)--(u3)--(u5)--cycle;
\draw (u1)--(v1);
\node[vertex] at (u1) {};
\node[openvertex] at (v1) {};
\node at (1.5000,0.4200) {$x_1$};
\node at (1.5000,1.5700) {$y_1$};
\draw (u3)--(v3);
\node[vertex] at (u3) {};
\node[openvertex] at (v3) {};
\node at (1.8637,-0.2100) {$x_3$};
\node at (2.8597,-0.7850) {$y_3$};
\draw (u5)--(v5);
\node[vertex] at (u5) {};
\node[openvertex] at (v5) {};
\node at (1.1363,-0.2100) {$x_5$};
\node at (0.3742,-0.9800) {$y_5$};
\node[font=\small,align=center] at (0,-2.65) {(b) Internal distance $2$ ($K=2$)\\
One connected completion};
\end{scope}
\end{tikzpicture}
\caption{The explored graphs obtained after processing
the root cycle $C$ in the two histories of
Example~\ref{ex:component-information}.
Filled and open vertices belong to the processed
cycle $C$ and the active cycle $D$, respectively.
The two histories have identical $\hist$ and $\budget$
but different numbers of connected components.}
\label{fig:component-information}
\end{figure}

The resulting explored graphs are shown in
Figure~\ref{fig:component-information}.
In both histories, the only active cycle is $D$,
which is reached and has residual degree two.
Thus the two histories have the same histogram,
with $H_{6,3,2,1}=1$ and all other entries zero,
and the same remaining joint-degree budget,
with $B_{33}=6$.
However, the explored graph has one connected
component in the first history and two in the
second.

In either history, the only ways to satisfy the
remaining degree and JDM requirements are to
select the internal orbit of distance one or
that of distance two in $D$.
Both choices give connected completions in the
first history, whereas only the orbit of distance
one gives a connected completion in the second.
Hence the numbers of connected completions are
two and one, respectively, despite the two histories
having identical $\hist$ and $\budget$.
\end{example}

We now show that the histogram $\hist$,
the remaining joint-degree budget $\budget$,
and the number $K$ of connected components
together determine the number of connected
completions.
For regular graphs, Cheng and
Xu~\cite[Theorem~3.2]{ChengXu2026}
showed that a histogram recording only cycle
lengths and residual degrees suffices to count
completions without imposing connectedness.
In our setting, the vertex degrees need not
be uniform, and the number of edges between
each pair of degree classes is prescribed.
Moreover, we require the resulting graph
to be connected.
The following theorem extends their result
to our counting problem by using the structure
of the connected components established in
Section~\ref{subsec:connected-components}.

\begin{theorem}\label{thm:sufficient-state}
Let $\mathscr H$ and $\mathscr H'$ be two valid
exploration histories for the same JDM $\jdm$,
possibly arising from different permutations
in $\Gamma_{\jdm}$.
If $\mathscr H$ and $\mathscr H'$ have the same
counting state $(\hist,\budget,K)$, then there
exists a bijection between
$\completion(\mathscr H)$ and
$\completion(\mathscr H')$.
In particular,
\[
 |\completion(\mathscr H)|
 =
 |\completion(\mathscr H')|.
\]
\end{theorem}

\begin{proof}
First, suppose that no active cycle remains.
In this case, all vertices have been processed
and all edge orbits have been decided.
Thus the empty edge set is the only possible
choice of additional edges, and it is a connected
completion if and only if $K=1$ and
$\budget=\zerovec$.
Since the two histories have the same counting
state, their completion sets are either both
empty or both consist of the empty edge set.
Next, suppose that active cycles remain but none
of them is reached.
Then all reached vertices belong to processed
cycles, and hence all edge orbits incident with
vertices of the explored graph have been decided.
Thus no additional edge can join a reached vertex
to an unreached vertex.
Consequently, neither history admits a connected
completion.

We may therefore assume that both histories
have at least one reached active cycle.
Let $\sigma$ and $\sigma'$ be the permutations
corresponding to $\mathscr H$ and $\mathscr H'$,
respectively, and let $A$ and $A'$ be the sets
of active vertices in the two histories.
Since the two histories have the same histogram
$\hist$, they have the same number of active
cycles in each category $(a,d,r,t)$.
For each category, we choose an arbitrary
one-to-one correspondence between the active
cycles belonging to that category in the two
histories.

Using this chosen correspondence between active
cycles, we construct a bijection between $A$
and $A'$.
For each of the two explored graphs, fix an
indexing of its connected components as in
Lemma~\ref{lem:cyclic-components}.
We use normalized indexings for all reached
cycles with respect to these component indexings,
and arbitrary cyclic indexings for the
unreached cycles.
For each pair of corresponding active cycles
\(
 C=(x_0,\ldots,x_{a-1})
\)
and
\(
 C'=(y_0,\ldots,y_{a-1}),
\)
we set $f(x_i)=y_i$ for every $0\leq i<a$.
Since the active cycles partition $A$ and $A'$,
respectively, this defines a bijection
\[
 f\colon A\longrightarrow A'.
\]
As corresponding cycles have the same
category, $f$ preserves the degree class,
residual degree, and reached status of each
active vertex.
Moreover, since $\sigma(x_i)=x_{i+1}$ and
$\sigma'(y_i)=y_{i+1}$, we have
\[
 f(\sigma(v))=\sigma'(f(v))
 \qquad(v\in A).
\]

Let $Q_0,\ldots,Q_{K-1}$ and
$Q'_0,\ldots,Q'_{K-1}$ denote the vertex sets
of the connected components of the two explored
graphs in the indexings fixed above.
For each pair of corresponding reached cycles,
the normalized indexings give $x_i\in Q_i$
and $y_i\in Q'_i$, where the component indices
are taken modulo $K$.
Since $f(x_i)=y_i$, it follows that $f$ maps
the active vertices in $Q_i$ bijectively onto
those in $Q'_i$ for every $0\leq i<K$.

We now extend the bijection $f$ to edge sets among
the active vertices by defining
\[
 f(E^+)\coloneqq
 \bigl\{\{f(u),f(v)\}:\{u,v\}\in E^+\bigr\}
\]
for every edge set $E^+$ on $A$.
Recall from Section~\ref{subsec:partial-graphs}
that the undecided edge orbits are precisely
those among the active vertices.
Since $f$ satisfies
$f(\sigma(v))=\sigma'(f(v))$ for every $v\in A$,
it maps each undecided edge orbit in $\mathscr H$
onto an undecided edge orbit in $\mathscr H'$.
The inverse mapping induced by $f^{-1}$ has
the same property.
Consequently, the mapping $E^+\mapsto f(E^+)$
gives a bijection between the unions of
undecided edge orbits in the two histories.

It remains to show that this bijection preserves
the conditions for a connected completion.
Let $E_0$ and $E'_0$ be the sets of edges already
selected in $\mathscr H$ and $\mathscr H'$,
respectively.
For an arbitrary union $E^+$ of undecided edge
orbits in $\mathscr H$, consider the graphs
\[
 G=(V,E_0\cup E^+),
 \qquad
 G'=(V,E'_0\cup f(E^+)).
\]
Since $f$ preserves residual degrees, the active
vertices in $G$ have their prescribed degrees
if and only if those in $G'$ do.
In both graphs, the processed vertices already
have their prescribed degrees.
Moreover, since $f$ preserves degree classes,
$E^+$ and $f(E^+)$ contain the same number of
edges between each pair of degree classes.
As the two histories have the same remaining
joint-degree budget $\budget$, the prescribed
degree and JDM requirements are satisfied in
$G$ if and only if they are satisfied in $G'$.

We now show that $G$ is connected if and only
if $G'$ is connected.
Let $\overline G$ be the graph obtained from $G$
by contracting each $Q_i$ to a single vertex $q_i$,
leaving the unreached vertices unchanged.
Similarly, obtain $\overline G'$ from $G'$
by contracting each $Q'_i$ to a single vertex $q'_i$.
In both cases, loops are removed and multiple
edges are replaced by single edges.
Since each contracted vertex set induces a
connected subgraph, these operations preserve
connectedness.
All edges of $E_0$ and $E'_0$ disappear under
these contractions.
Thus the edges of $\overline G$ and $\overline G'$
must arise from $E^+$ and $f(E^+)$, respectively.
Since $f$ maps the active vertices in $Q_i$
bijectively onto those in $Q'_i$ and preserves
reached status, mapping $q_i$ to $q'_i$ for
each $0\leq i<K$ and each unreached vertex $v$
to $f(v)$ defines a bijection between the vertex
sets of $\overline G$ and $\overline G'$.
Under this correspondence, the endpoints of
each edge of $E^+$ after contraction correspond
to those of its image in $f(E^+)$.
Hence $\overline G$ and $\overline G'$ are
isomorphic, and therefore $G$ is connected
if and only if $G'$ is connected.

We have thus shown that $E^+$ is a connected
completion of $\mathscr H$ if and only if
$f(E^+)$ is a connected completion of
$\mathscr H'$.
This gives a bijection from $\completion(\mathscr H)$
to $\completion(\mathscr H')$, completing the proof.
\end{proof}

By Theorem~\ref{thm:sufficient-state}, we need only
retain the counting state defined in
\eqref{eq:counting-state}, rather than the entire
exploration history.
Moreover, since the theorem applies to histories
arising from different permutations, completion
counts can be shared across different initial
cycle types, as discussed in
Section~\ref{sec:evaluation}.

We finish this subsection with an observation
on the reached indicator of an active cycle.

\begin{proposition}\label{prop:reached-flag}
After the root cycle has been processed, an
active cycle in degree class $V_d$ with
residual degree $r$ is reached if and only
if $r<d$.
\end{proposition}

\begin{proof}
By the definition of a reached vertex, every
reached vertex outside the root cycle is incident
with at least one selected edge.
Conversely, every endpoint of a selected edge
is reached by construction.
Since the root cycle is no longer active and
each vertex of an active cycle with residual
degree $r$ is incident with exactly $d-r$
selected edges, the cycle is reached if and
only if $r<d$.
\end{proof}

Although the reached indicator is determined
by $d$ and $r$ after the first step, the root
cycle is initially reached with residual degree
$d$.
We therefore retain the reached indicator $t$
in the histogram to use the same representation
throughout the construction procedure.
We also retain active cycles of residual degree
zero until they are processed, in which case
no additional edge orbit is selected.
In Section~\ref{sec:evaluation}, we discuss
a more compact representation of the counting
state based on Proposition~\ref{prop:reached-flag}.

\subsection{Counting Recurrence}
\label{subsec:counting-recurrence}

We have shown that the number of connected
completions of an exploration history is
determined by its counting state.
In this subsection, we use this fact to derive
a recurrence that relates the number of connected
completions before processing a source cycle
to those after processing it.
This recurrence allows us to compute
$F_\sigma(\jdm)$ for a given permutation
$\sigma\in\Gamma_{\jdm}$ efficiently.

For a valid counting state $s=(\hist,\budget,K)$,
let $F(s)$ denote the number of connected
completions of an exploration history with
counting state $s$, that is,
\[
 F(s)\coloneqq|\completion(\mathscr H)|,
\]
where $\mathscr H$ is any valid exploration
history with counting state $s$.
By Theorem~\ref{thm:sufficient-state}, $F(s)$
is well-defined.

Suppose that $\hist$ contains at least one
reached active cycle.
As described in Section~\ref{subsec:partial-graphs},
we choose one of the reached active cycles
as the source cycle according to a fixed
deterministic rule.
In what follows, we choose a cycle in the
lexicographically smallest category $(a,d,r,1)$
with $H_{a,d,r,1}>0$, breaking ties according
to a fixed ordering of the cycles.
Let $C$ be the chosen source cycle.
To process $C$, we select a subset of its
internal orbits and of the joining orbits
between $C$ and the target cycles.
We call such a selection an \emph{admissible choice}
if it exhausts the residual degree $r$ of $C$
while keeping all target residual degrees and
remaining joint-degree budget entries nonnegative.
Each admissible choice gives a new counting state
$s'=(\hist',\budget',K')$, which we call a
\emph{successor state} of $s$.

For each successor state $s'$ of $s$, we define
the \emph{transition weight} $w(s,s')$ as the
number of admissible choices that lead from
$s$ to $s'$.
The bijection constructed in the proof of
Theorem~\ref{thm:sufficient-state} can be chosen
to match the source cycles of two histories with
the same counting state.
It thus induces a bijection between the admissible
choices in the two histories.
Corresponding choices preserve the distances of
internal orbits and the offsets of joining orbits,
and hence give the same updates to $\hist$ and
$\budget$ and, by Lemma~\ref{lem:gcd-update},
to $K$.
Therefore, $w(s,s')$ is well-defined.

By grouping the admissible choices according to
their successor states, we obtain the following
dynamic programming recurrence:
\begin{equation}\label{eq:positive-recurrence}
 F(s)=\sum_{s'}w(s,s')F(s'),
\end{equation}
where the sum is taken over all successor states
of $s$.
Since each transition decreases the number of
active cycles by one, the recurrence is acyclic.

We next show how to compute the transition
weights $w(s,s')$.
To this end, we classify the selections of
internal and joining orbits according to their
effects on the counting state.

Fix a counting state $s=(\hist,\budget,K)$
with a source cycle $C$ of category $(a,d,r,1)$.
We first consider the internal orbits of $C$.
Suppose that we select $m$ internal orbits
$O_{j_1}(C),\ldots,O_{j_m}(C)$, where the
distances $j_1,\ldots,j_m$ are distinct and
satisfy $1\leq j_i<a/2$.
If $a$ is even, we may also select the diameter
matching $O_{a/2}(C)$.
Let $\varepsilon=1$ if the diameter matching
is selected and $\varepsilon=0$ otherwise.
By the orbit formulas in
Section~\ref{sec:preliminaries}, the selected
internal orbits contribute $2m+\varepsilon$
to the degree of each vertex of $C$ and contain
$am+\varepsilon a/2$ edges.
By Lemma~\ref{lem:gcd-update}, adding only
these internal orbits gives
\[
 \eta_0=
 \begin{cases}
  \gcd(K,j_1,\ldots,j_m),&\varepsilon=0,\\
  \gcd(K,j_1,\ldots,j_m,a/2),&\varepsilon=1
 \end{cases}
\]
connected components.
We classify the selections of internal orbits
by the triple $(m,\varepsilon,\eta_0)$ and let
$w_{\mathrm{int}}(m,\varepsilon,\eta_0)$ denote
the number of selections in this class.

We next consider the joining orbits.
For each target category $\gamma=(b,e,u,t)$,
let $h_\gamma$ denote the number of target cycles
in this category and put $g_\gamma\coloneqq\gcd(a,b)$.
Let $D$ be a target cycle in category $\gamma$.
Suppose that we select $\ell\geq1$ joining orbits
$O_{s_1}(C,D),\ldots,O_{s_\ell}(C,D)$,
where the offsets $s_1,\ldots,s_\ell$ are
distinct and satisfy $0\leq s_i<g_\gamma$.
Let $S\coloneqq\{s_1,\ldots,s_\ell\}$.
By the orbit formulas in
Section~\ref{sec:preliminaries}, the selected
joining orbits contribute $\ell b/g_\gamma$
to the degree of each vertex of $C$ and
$\ell a/g_\gamma$ to that of each vertex of $D$.
They contain a total of $\ell L_{ab}$ edges.
Although selecting the same number of joining
orbits gives the same contributions to the
degrees and the JDM, different sets of offsets
may have different effects on the number of
connected components.
We therefore classify the nonempty sets of
offsets by the pair $\xi=(\ell,\eta)$, where
$\eta$ is the number of connected components
obtained by adding only the corresponding
joining orbits, as given by
\eqref{eq:gcd-update}.
Let $w_{\gamma,\xi}$ denote the number of sets
of offsets in class $\xi$.
In what follows, we consider only classes
$\xi=(\ell,\eta)$ satisfying $w_{\gamma,\xi}>0$,
$\ell b/g_\gamma\leq r$, and
$\ell a/g_\gamma\leq u$.
For each target category $\gamma$ and each
class $\xi$, let $\nu_{\gamma,\xi}$ denote the
number of target cycles in category $\gamma$
for which the set of selected offsets belongs
to class $\xi$.
Put $v_\gamma\coloneqq\sum_\xi\nu_{\gamma,\xi}$.
Then $v_\gamma\leq h_\gamma$, and no joining
orbit is selected for the remaining
$h_\gamma-v_\gamma$ target cycles.
For a given array $\nu=(\nu_{\gamma,\xi})$,
let $M_\gamma(\nu)$ denote the number of ways
of selecting joining orbits between $C$ and
the target cycles in category $\gamma$ with
the specified values of $\nu_{\gamma,\xi}$.
Then
\begin{equation}\label{eq:target-multiplicity}
 M_\gamma(\nu)=
 \frac{h_\gamma!}
 {(h_\gamma-v_\gamma)!\prod_\xi\nu_{\gamma,\xi}!}
 \prod_\xi w_{\gamma,\xi}^{\nu_{\gamma,\xi}}.
\end{equation}

Using these quantities, we can express the
transition weights as follows.

\begin{proposition}\label{prop:transition-weights}
Let $s=(\hist,\budget,K)$ be a valid counting
state with a source cycle of category $(a,d,r,1)$,
and let $s'=(\hist',\budget',K')$ be a successor
state of $s$.
Then
\begin{equation}\label{eq:transition-weight}
 w(s,s')=
 \sum_{(m,\varepsilon,\eta_0,\nu)\in\mathcal A(s,s')}
 w_{\mathrm{int}}(m,\varepsilon,\eta_0)
 \prod_\gamma M_\gamma(\nu),
\end{equation}
where $\mathcal A(s,s')$ is the set of tuples
$(m,\varepsilon,\eta_0,\nu)$ satisfying the
following conditions:
\begin{enumerate}[label=(\roman*)]
 \item We have $w_{\mathrm{int}}(m,\varepsilon,\eta_0)>0$
 and, for every target category $\gamma$,
 the entries $\nu_{\gamma,\xi}$ are nonnegative
 integers satisfying $v_\gamma\leq h_\gamma$.
 Moreover,
 \[
  2m+\varepsilon+
  \sum_\gamma\sum_{\xi=(\ell,\eta)}
  \nu_{\gamma,\xi}\frac{\ell b}{g_\gamma}
  =r.
 \]

 \item The histogram $\hist'$ consists of
 $h_\gamma-v_\gamma$ cycles in category
 $\gamma=(b,e,u,t)$ and $\nu_{\gamma,\xi}$
 cycles in category $(b,e,u-\ell a/g_\gamma,1)$
 for each $\gamma$ and $\xi=(\ell,\eta)$.
 The numbers of cycles contributed to the
 same category are added.

 \item The budget $\budget'$ is obtained from
 $\budget$ by subtracting $am+\varepsilon a/2$
 from $B_{dd}$ and, for each
 $\gamma=(b,e,u,t)$ and $\xi=(\ell,\eta)$,
 subtracting $\nu_{\gamma,\xi}\ell L_{ab}$
 from $B_{\min(d,e),\max(d,e)}$.
 All entries of $\budget'$ are nonnegative.

 \item Let $\eta_1,\ldots,\eta_h$ be the distinct
 values of $\eta$ for which
 $\nu_{\gamma,(\ell,\eta)}>0$ for some
 $\gamma$ and $\ell$.
 Then
 \[
  K'=\gcd(\eta_0,\eta_1,\ldots,\eta_h).
 \]
 If $h=0$, we have $K'=\eta_0$.
\end{enumerate}
\end{proposition}

\begin{proof}
Every admissible choice yielding $s'$ uniquely
determines a tuple in $\mathcal A(s,s')$.
Conversely, conditions (i)--(iii) ensure that
every selection of edge orbits corresponding
to a tuple in $\mathcal A(s,s')$ is admissible
and yields $\hist'$ and $\budget'$.
By Lemma~\ref{lem:gcd-update}(iii), condition (iv)
ensures that the resulting number of connected
components is $K'$.
Thus every such selection yields $s'$.

For a fixed tuple, there are
$w_{\mathrm{int}}(m,\varepsilon,\eta_0)$ ways
to select the internal orbits and, by
\eqref{eq:target-multiplicity}, $M_\gamma(\nu)$
ways to select the joining orbits between $C$
and the target cycles in each category $\gamma$.
Since these selections can be made independently,
their numbers multiply.
Summing over all tuples in $\mathcal A(s,s')$
gives \eqref{eq:transition-weight}.
\end{proof}

Cheng and Xu~\cite[Theorem~4.1]{ChengXu2026}
used a similar counting argument for regular
graphs.
In our setting, we additionally distinguish
selections of edge orbits according to their
effects on the number of connected components.

The values of $w_{\mathrm{int}}(m,\varepsilon,\eta_0)$
and $w_{\gamma,\xi}$ can be computed by
enumerating the corresponding sets of distances
and offsets, respectively, or by applying
M\"obius inversion on the divisor lattice.

%

We next specify the terminal conditions of
the recurrence.
As shown in the proof of
Theorem~\ref{thm:sufficient-state}, if no active
cycle remains, the empty edge set is a connected
completion if and only if $\budget=\zerovec$
and $K=1$.
Hence
\begin{equation}\label{eq:terminal}
 F(\zerovec,\budget,K)=
 \begin{cases}
  1,&\budget=\zerovec,\ K=1,\\
  0,&\text{otherwise}.
 \end{cases}
\end{equation}
If active cycles remain but none is reached,
we have $F(s)=0$.

To compute $F_\sigma(\jdm)$ using
\eqref{eq:positive-recurrence}, we need to
determine the counting state before any cycle
has been processed.
Let $\ctype=(m_{a,d})$ be the cycle type of
$\sigma$, and let $a_0$ and $d_0$ be the length
and prescribed degree of the root cycle chosen
as in Section~\ref{subsec:partial-graphs}.
Initially, all cycles are active with residual
degrees equal to their prescribed degrees,
and only the root cycle is reached.
Thus we obtain the initial histogram by setting
$H_{a,d,d,0}=m_{a,d}$ and all other entries to
zero, and then moving one cycle from category
$(a_0,d_0,d_0,0)$ to category $(a_0,d_0,d_0,1)$.
Since no edge has yet been selected, we have
$\budget=\jdm$ and $K=a_0$.
We denote the resulting initial counting state
by $s_{\ctype}=(\hist,\jdm,a_0)$.

We now establish the correctness of the
counting recurrence.

\begin{theorem}\label{thm:recurrence-correctness}
For a permutation $\sigma\in\Gamma_{\jdm}$
with cycle type $\ctype$, the recurrence
\eqref{eq:positive-recurrence} with the above
terminal conditions gives
\[
 F(s_{\ctype})=F_\sigma(\jdm)=F_{\ctype}(\jdm).
\]
\end{theorem}

\begin{proof}
Let $\mathscr H$ be a valid exploration history
with counting state $s$ and at least one
reached active cycle.
Every connected completion of $\mathscr H$
uniquely determines an admissible choice of edge
orbits incident with the source cycle and a
connected completion of the resulting history.
Conversely, combining such an admissible choice
with a connected completion of the resulting
history gives a connected completion of
$\mathscr H$.

By Theorem~\ref{thm:sufficient-state}, each
admissible choice yielding the same successor
state $s'$ gives exactly $F(s')$ possible
completions.
Since there are $w(s,s')$ such choices,
\eqref{eq:positive-recurrence} follows.
Together with the terminal conditions,
this establishes the correctness of the
recurrence by induction on the number of
active cycles.

Finally, since all edge orbits are undecided
at the initial counting state $s_{\ctype}$,
its connected completions correspond exactly
to the graphs counted by $F_\sigma(\jdm)$.
Hence
\[
 F(s_{\ctype})=F_\sigma(\jdm)=F_{\ctype}(\jdm),
\]
as required.
\end{proof}

\section{Counting Algorithm and Complexity}
\label{sec:complexity}

In this section, we combine the restrictions on
automorphism cycle types established in
Section~\ref{sec:cycle-types}
with the counting recurrence developed in
Section~\ref{sec:fixed-counting}
to obtain a quasipolynomial-time algorithm
for computing $N(\jdm)$.
We also show that the running-time bound is
asymptotically tight in the exponent for our
approach based on explicit enumeration of cycle
types, even if the enumeration is restricted
to those with positive fixed-point counts.

\subsection{Quasipolynomial-Time Counting}
\label{subsec:quasipolynomial-counting}

We first analyze the complexity of computing
$F_{\ctype}(\jdm)$ for a fixed cycle type $\ctype$.
Let $q$ denote the number of distinct cycle
lengths in $\ctype$.
Since the active cycles are a subset of the
cycles of the initial permutation, the index
$a$ of $H_{a,d,r,t}$ need only range over the
$q$ distinct cycle lengths in $\ctype$.
For each such length, there are
$2\sum_{d=1}^{\Delta}(d+1)$ histogram entries,
each taking an integer value between zero and $n$.
The remaining joint-degree budget $\budget$
has $\Delta(\Delta+1)/2$ entries, each an integer
between zero and $\lfloor\Delta n/2\rfloor$,
and the number of connected components
satisfies $1\leq K\leq n$.
Consequently, the number of distinct counting
states that can arise from $s_{\ctype}$ is at most
\[
 (n+1)^{2q\sum_{d=1}^{\Delta}(d+1)}
 \left(\left\lfloor\frac{\Delta n}{2}\right\rfloor+1\right)^{
 \Delta(\Delta+1)/2}
 n
 = (n+1)^{O_\Delta(q)}.
\]

We next show that the successor states and
their transition weights can be computed in
polynomial time using
Proposition~\ref{prop:transition-weights}.

\begin{lemma}\label{lem:transition-generation}
For fixed $\Delta$, all successor states of a
valid counting state and their transition
weights can be computed in time
$n^{O_\Delta(1)}$ in the standard bit model.
In particular, the number of distinct successor
states is polynomial in $n$.
\end{lemma}

\begin{proof}
If no reached active cycle remains, there are
no successor states.
Otherwise, let $C$ be the source cycle of
category $(a,d,r,1)$.

By the orbit formulas in
Section~\ref{sec:preliminaries}, the number
of internal orbits of $C$ is $\lfloor a/2\rfloor$,
and the number of joining orbits between $C$
and a target cycle $D$ is $\gcd(a,|D|)$.
Thus the total number of edge orbits to be
considered when processing $C$ is at most
\[
 \left\lfloor\frac a2\right\rfloor
 +\sum_D\gcd(a,|D|)
 \leq
 \left\lfloor\frac a2\right\rfloor
 +\sum_D|D|
 \leq n,
\]
where the sums are taken over all target cycles $D$.
Since each selected edge orbit contributes
at least one to the degree of each vertex
of $C$, an admissible choice contains at most
$r\leq\Delta$ edge orbits.
Hence the number of admissible choices is at most
\[
 \sum_{i=0}^{r}\binom ni
 \leq (r+1)n^r
 \leq (\Delta+1)n^\Delta
 = O_\Delta(n^\Delta)
\]
(see also Cheng and Xu~\cite[Lemma~5.2]{ChengXu2026}).

To compute the transition weights using
\eqref{eq:transition-weight}, we first determine
the values of $w_{\mathrm{int}}(m,\varepsilon,\eta_0)$
and $w_{\gamma,\xi}$.
For the internal orbits, we enumerate subsets
of at most $r$ orbits whose total contribution
to the degree of each vertex of $C$ is at most $r$.
For each subset, we determine $m$ and $\varepsilon$,
compute $\eta_0$ using
Lemma~\ref{lem:gcd-update}, and increment the
corresponding value of
$w_{\mathrm{int}}(m,\varepsilon,\eta_0)$.
Similarly, for each target category
$\gamma=(b,e,u,t)$ with $h_\gamma>0$,
we enumerate nonempty subsets $S$ of
$\{0,\ldots,g_\gamma-1\}$ satisfying
$|S|b/g_\gamma\leq r$ and $|S|a/g_\gamma\leq u$.
For each subset, we determine
$\ell=|S|$, compute $\eta$ using
\eqref{eq:gcd-update}, and increment
$w_{\gamma,(\ell,\eta)}$.
Each of these enumerations considers subsets
of size at most $r$ from a set of at most $n$
elements, so the number of subsets examined
is $O_\Delta(n^\Delta)$.
Since there are at most $n$ target cycles,
there are at most $n$ target categories with
$h_\gamma>0$.
Thus all the required values of
$w_{\mathrm{int}}(m,\varepsilon,\eta_0)$
and $w_{\gamma,\xi}$ can be computed in
polynomial time for fixed $\Delta$.

We next enumerate the possible arrays
$\nu=(\nu_{\gamma,\xi})$.
By condition (i) of
Proposition~\ref{prop:transition-weights},
since $\ell b/g_\gamma\geq1$ for every
class $\xi=(\ell,\eta)$, we have
\[
 \sum_\gamma\sum_\xi\nu_{\gamma,\xi}
 \leq r\leq\Delta.
\]
For each target category $\gamma$, there are
at most $\Delta$ possible values of $\ell$
and at most $n$ possible values of $\eta$.
Since there are at most $n$ target categories
with $h_\gamma>0$, the number $p$ of pairs
$(\gamma,\xi)$ with $h_\gamma>0$ and
$w_{\gamma,\xi}>0$ satisfies
$p\leq\Delta n^2$.

Each array $\nu$ satisfying the above bound
on the sum of its entries corresponds to
a multiset of at most $r$ elements drawn
from these $p$ pairs.
Such multisets can be enumerated by generating
nondecreasing sequences of indices of length
at most $r$.
Their number is
\[
 \binom{p+r}{r}
 \leq (p+1)^r
 \leq (\Delta n^2+1)^\Delta
 = O_\Delta(n^{2\Delta}).
\]
Moreover, each triple $(m,\varepsilon,\eta_0)$
with $w_{\mathrm{int}}(m,\varepsilon,\eta_0)>0$
and $2m+\varepsilon\leq r$ arises from at least
one of the subsets of internal orbits enumerated
above.
Hence the total number of tuples
$(m,\varepsilon,\eta_0,\nu)$ to be considered
is polynomial in $n$.

For each tuple $(m,\varepsilon,\eta_0,\nu)$,
we check condition (i) of
Proposition~\ref{prop:transition-weights}
and compute the resulting state according to
conditions (ii)--(iv).
If condition (i) fails or any entry of the
resulting budget is negative, we discard
the tuple.
Otherwise, we add
\[
 w_{\mathrm{int}}(m,\varepsilon,\eta_0)
 \prod_\gamma M_\gamma(\nu)
\]
to the transition weight of the resulting
successor state.
By Proposition~\ref{prop:transition-weights},
this procedure gives the correct transition
weights.

Finally, the factorials in
\eqref{eq:target-multiplicity} have arguments
at most $n$, so their values can be represented
using $O(n\log(n+1))$ bits.
The local counts are bounded by
$O_\Delta(n^\Delta)$, and the exponents
$\nu_{\gamma,\xi}$ are at most $\Delta$.
Consequently, the products and quotients
required to compute the transition weights
involve only integers of polynomial bit length.
Moreover, each counting state can be represented
using polynomially many bits, and the number
of distinct successor states is at most the
number of admissible choices.
Thus computing the successor states and
accumulating their transition weights require
only polynomial time in the standard bit model.
This completes the proof.
\end{proof}

We summarize the procedure described in the
proof of Lemma~\ref{lem:transition-generation}
in Algorithm~\ref{alg:successors}.

\begin{breakablealgorithm}
\algcaption{Computation of transition weights}
           {alg:successors}
\begin{algorithmic}[1]
\Require A valid counting state $s=(\hist,\budget,K)$.
\Ensure A map $W$ with $W[s']=w(s,s')$ for every
        successor state $s'$ of $s$.

\State $W\gets$ an empty map with default value zero
\If{there is no reached active cycle in $\hist$}
  \State \Return $W$
\EndIf

\State Choose the lexicographically smallest category
       $(a,d,r,1)$ with $H_{a,d,r,1}>0$
\State Obtain the numbers $h_\gamma$ of target cycles
       by excluding one cycle of category $(a,d,r,1)$
\State Compute $w_{\mathrm{int}}(m,\varepsilon,\eta_0)$
       for $2m+\varepsilon\leq r$ by enumerating
       subsets of at most $r$ internal orbits

\For{each target category $\gamma=(b,e,u,t)$
     with $h_\gamma>0$}
  \State $g_\gamma\gets\gcd(a,b)$
  \State Compute $w_{\gamma,\xi}$ by enumerating
         nonempty subsets of $\{0,\ldots,g_\gamma-1\}$
         of size at most
         $\min\{rg_\gamma/b,ug_\gamma/a\}$
\EndFor

\State $\mathcal P\gets
       \{(\gamma,\xi):h_\gamma>0,\ w_{\gamma,\xi}>0\}$

\For{each $(m,\varepsilon,\eta_0)$ with
     $w_{\mathrm{int}}(m,\varepsilon,\eta_0)>0$
     and $2m+\varepsilon\leq r$}
  \For{each multiset of at most
       $r-2m-\varepsilon$ elements of $\mathcal P$}
    \State Let $\nu=(\nu_{\gamma,\xi})$ be the
           array of multiplicities in the multiset
    \If{condition (i) of
        Proposition~\ref{prop:transition-weights} fails}
      \State \algcontinue
    \EndIf
    \State Compute $\hist',\budget',K'$ according to
           conditions (ii)--(iv) of
           Proposition~\ref{prop:transition-weights}
    \If{all entries of $\budget'$ are nonnegative}
      \State $s'\gets(\hist',\budget',K')$;
             $W[s']\gets W[s']+
             w_{\mathrm{int}}(m,\varepsilon,\eta_0)
             \prod_\gamma M_\gamma(\nu)$
    \EndIf
  \EndFor
\EndFor
\State \Return $W$
\end{algorithmic}
\end{breakablealgorithm}

To analyze the complexity of evaluating the
counting recurrence in the standard bit model,
we first bound the bit lengths of the
completion counts.
Since a graph on $n$ labeled vertices with
maximum degree at most $\Delta$ has at most
$\lfloor\Delta n/2\rfloor$ edges, the number
of such graphs is at most
\begin{equation}\label{eq:integer-bound}
 \sum_{j=0}^{\lfloor\Delta n/2\rfloor}
 \binom{\binom n2}{j}
 \leq
 \left(\left\lfloor\frac{\Delta n}{2}\right\rfloor+1\right)
 n^{\Delta n}
 =
 \exp\!\left(O_\Delta(n\log(n+1))\right).
\end{equation}
Since distinct connected completions of an
exploration history yield distinct graphs
of this kind, the same upper bound applies
to $F(s)$.
Thus every completion count can be represented
using $O_\Delta(n\log(n+1))$ bits.
Moreover, since all terms in the recurrence
\eqref{eq:positive-recurrence} are nonnegative,
each product $w(s,s')F(s')$ and every partial
sum are bounded above by $F(s)$.

We next consider the storage and retrieval of
the computed completion counts.
As shown above, the histogram $\hist$ has
$O_\Delta(q)$ potentially nonzero entries,
and the budget $\budget$ has $O_\Delta(1)$
entries.
By storing only the nonzero histogram entries
together with their indices, we can represent
each counting state using
$O_\Delta(q\log(n+1))$ bits.
We store the computed values of $F(s)$ in
a dictionary indexed by the counting states.
Using a balanced search tree, the number of
key comparisons required for each lookup or
insertion is logarithmic in the number of
stored states, and hence is
$O_\Delta(q\log(n+1))$.
Since $q\leq n$ and each key has polynomial
bit length, these operations require only
polynomial time in $n$.

Since each transition decreases the number
of active cycles by one, the recursion depth
is at most $n$.
Memoization ensures that each nonterminal
state is evaluated at most once.
By Lemma~\ref{lem:transition-generation}
and the above bit-length bounds, the computation
at each state, excluding recursive calls,
requires only polynomial time and space in $n$.
Combining this with the bound on the number
of counting states, we conclude that
$F(s_{\ctype})$, and hence $F_{\ctype}(\jdm)$,
can be computed in time and space
$(n+1)^{O_\Delta(q)}$.

Combining the above complexity bound for
a fixed cycle type with
Proposition~\ref{prop:type-count}, we obtain
the following theorem.

\begin{theorem}\label{thm:jdm-counting}
Fix $\Delta\geq3$.
Let $\jdm$ be a nonzero joint-degree matrix
indexed by degrees $1,\ldots,\Delta$, with
nonnegative integer entries.
Suppose that the degree-class sizes
$n_1,\ldots,n_\Delta$ determined by
\eqref{eq:jdm-consistency} are nonnegative
integers, and let $n=\sum_{d=1}^{\Delta}n_d$.
Then the number $N(\jdm)$ of connected
unlabeled simple graphs realizing $\jdm$
can be computed exactly in time and space
\begin{equation}\label{eq:main-complexity}
 \exp\!\left(
 O_\Delta((1+\log n)^{\pi(\Delta-1)+1})
 \right)
\end{equation}
in the standard bit model.
\end{theorem}

\begin{proof}
We may assume that $\jdm$ admits a realization,
since the realizability conditions given in
Section~\ref{sec:preliminaries} can be checked
in polynomial time in $n$, and otherwise
$N(\jdm)=0$.

Put $k\coloneqq\pi(\Delta-1)$.
By Proposition~\ref{prop:type-count},
all candidate cycle types in
$\mathcal M_\Delta(\popvec)$ can be generated
in time $\exp(O_\Delta((1+\log n)^{k+1}))$.
Moreover, the number of candidate cycle types
is bounded by the same quantity, and each
contains at most $O_\Delta((1+\log n)^k)$
distinct cycle lengths.

By the preceding analysis, for each candidate
cycle type $\ctype$ with $q$ distinct cycle
lengths, we can compute $F_{\ctype}(\jdm)$
in time and space $(n+1)^{O_\Delta(q)}$.
Since $q=O_\Delta((1+\log n)^k)$,
this bound is at most
\[
 \exp\!\left(O_\Delta((1+\log n)^{k+1})\right).
\]
For each candidate cycle type $\ctype$,
we compute its conjugacy-class size
$c_{\ctype}$ using \eqref{eq:centralizer}.
By Corollary~\ref{cor:support}, we have
$F_{\ctype}(\jdm)=0$ for every cycle type
$\ctype\notin\mathcal M_\Delta(\popvec)$.
Hence, by Burnside's formula \eqref{eq:burnside}
and Theorem~\ref{thm:recurrence-correctness},
\[
 N(\jdm)=
 \frac{1}{|\Gamma_{\jdm}|}
 \sum_{\ctype\in\mathcal M_\Delta(\popvec)}
 c_{\ctype}F(s_{\ctype}).
\]

It remains to account for the arithmetic
operations required to evaluate this sum.
Since $\sum_{\ctype\in\mathcal M_\Delta(\popvec)}
c_{\ctype}\leq|\Gamma_{\jdm}|\leq n!$,
the numerator is bounded above by
\[
 n!\sum_{j=0}^{\lfloor\Delta n/2\rfloor}
 \binom{\binom n2}{j}.
\]
By \eqref{eq:integer-bound}, this bound is
$\exp(O_\Delta(n\log(n+1)))$.
Thus computing the conjugacy-class sizes,
multiplying and summing the contributions,
and performing the final exact division
require only polynomially many bit operations
per candidate cycle type.

Since both the number of candidate cycle types
and the time required to process each of them
are bounded by
$\exp(O_\Delta((1+\log n)^{k+1}))$,
their product has the same asymptotic form.
This gives the time bound in
\eqref{eq:main-complexity}.
By processing the candidate cycle types
successively, we need only retain the
completion table for the current cycle type.
Hence the same bound also holds for space.
\end{proof}

We summarize the counting procedure in
Algorithm~\ref{alg:exact-jdm}.
The auxiliary function \textsc{Complete}
evaluates \eqref{eq:positive-recurrence}
by memoization using Algorithm~\ref{alg:successors}.
By Theorem~\ref{thm:sufficient-state},
a single memoization table can be shared
across all candidate cycle types.
Since the total number of stored states
is bounded by the sum of the state counts
for the individual cycle types, the complexity
bound in \eqref{eq:main-complexity} still holds.

\begin{breakablealgorithm}
\algcaption{Counting connected unlabeled graphs
            with a prescribed JDM}{alg:exact-jdm}
\begin{algorithmic}[1]
\Require Fixed $\Delta\geq3$ and an upper-triangular
         integer matrix $\jdm$ indexed by
         degrees $1,\ldots,\Delta$.
\Ensure The count $N(\jdm)$.

\Function{Complete}{$s=(\hist,\budget,K)$}
  \If{$\hist=\zerovec$}
    \State \Return $\one_{\{\budget=\zerovec,\ K=1\}}$
  \EndIf
  \If{there is no reached active cycle in $\hist$}
    \State \Return $0$
  \EndIf
  \If{$s\in\mathcal F$}
    \State \Return $\mathcal F[s]$
  \EndIf
  \State $W\gets$ the map returned by
         Algorithm~\ref{alg:successors} for $s$
  \State $\mathcal F[s]\gets
         \sum_{s'\in W}W[s']\,\Call{Complete}{s'}$
  \State \Return $\mathcal F[s]$
\EndFunction

\Statex
\Statex \textbf{Main procedure}
\If{some entry of $\jdm$ is negative}
  \State \Return $0$
\EndIf
\If{$\jdm=\zerovec$}
  \State \Return $1$
\EndIf
\State Compute $\popvec=(n_1,\ldots,n_\Delta)$
       using \eqref{eq:jdm-consistency}
\If{some $n_d$ is not a nonnegative integer}
  \State \Return $0$
\EndIf
\State $n\gets\sum_d n_d$
\If{$\sum_{d\leq e}J_{de}<n-1$
     or $J_{dd}>\binom{n_d}{2}$ for some $d$
     or $J_{de}>n_dn_e$ for some $d<e$}
  \State \Return $0$
\EndIf
\State $|\Gamma_{\jdm}|\gets\prod_d n_d!$;
       $M\gets0$;
       $\mathcal F\gets$ an empty memoization map
\For{each $\ctype$ yielded by
     Algorithm~\ref{alg:candidate-types}
     with input $(\Delta,\popvec)$}
  \State Construct $s_{\ctype}$ as in
         Section~\ref{subsec:counting-recurrence}
  \State Compute $c_{\ctype}$ using
         \eqref{eq:centralizer};
         $M\gets M+c_{\ctype}\Call{Complete}{s_{\ctype}}$
\EndFor
\State \Return $M/|\Gamma_{\jdm}|$
\end{algorithmic}
\end{breakablealgorithm}

Notice that the complexity bound in
Theorem~\ref{thm:jdm-counting} is expressed
in terms of the number $n$ of vertices,
whereas the JDM $\jdm$ can be encoded using
$O_\Delta(\log(n+1))$ bits, since it has
$\Delta(\Delta+1)/2$ entries,
each at most $\Delta n/2$.

In Appendix~\ref{app:inversion}, we give
an alternative method for computing
$F_{\ctype}(\jdm)$ based on an inversion formula
involving orbits of connected components.
This method achieves the same complexity bound
as \eqref{eq:main-complexity}.
An advantage of the recurrence developed in
Section~\ref{sec:fixed-counting} is that it
directly gives the number of connected completions
of each counting state.
By retaining these counts, we can reconstruct
fixed graphs through successive random choices.
Combined with sampling cycle types according
to their contributions to the Burnside sum,
this gives a method for uniform sampling of
isomorphism classes, as described in
Appendix~\ref{app:sampling}.

\subsection{Automorphism Cycle Types of Bounded-Degree Trees}
\label{subsec:tree-cycle-types}

In the counting algorithm described in
Section~\ref{subsec:quasipolynomial-counting},
we enumerate all candidate cycle types in
$\mathcal M_\Delta(\popvec)$, including those
with $F_{\ctype}(\jdm)=0$.
We show in this subsection that the number of
cycle types with $F_{\ctype}(\jdm)>0$ can itself
be quasipolynomial in $n$.
To establish this result, we determine the
asymptotic growth of the maximum number of
distinct cycle types realized by the
automorphisms of a single tree of maximum
degree at most $\Delta$.

Here we consider the
\emph{ordinary cycle type} of a permutation,
namely the integer partition formed by its
cycle lengths, without distinguishing the
degree classes.
For a tree $T$, let $\mathcal T(T)$ denote the
set of ordinary cycle types of the elements
of $\Aut(T)$, the automorphism group of $T$.
For $\Delta\geq3$, define
\[
 M_\Delta(n)\coloneqq
 \max_{\substack{T\text{ a tree},\ |V(T)|=n\\
                 \Delta(T)\leq\Delta}}
 |\mathcal T(T)|.
\]
The following theorem shows the asymptotic
behavior of $\log M_\Delta(n)$.

\begin{theorem}\label{thm:tree-asymptotic}
Fix $\Delta\geq3$ and let $k=\pi(\Delta-1)$.
Then, as $n\to\infty$,
\[
 \log M_\Delta(n)=
 \frac{(\log n)^{k+1}}
 {(k+1)!\prod_{p\in P_\Delta}\log p}
 +O_\Delta((\log n)^k\log\log n).
\]
\end{theorem}

The proof is given in Appendix~\ref{app:trees}.
The upper bound is obtained by using the
invariance of the center of a tree and estimates
for partitions into $(\Delta-1)$-smooth parts.
For related work on partition functions,
see~\cite{Mahler1940,DeBruijn1948,Pennington1953,
Parameswaran1961,Geluk1981}.
For the lower bound, we attach rooted trees
to a path and apply root-fixing automorphisms
to these trees independently, thereby realizing many distinct
cycle types in a single tree on exactly $n$
vertices for every sufficiently large $n$.

We now consider the implications of
Theorem~\ref{thm:tree-asymptotic} for our
counting problem.
Let $T$ be a tree attaining $M_\Delta(n)$,
and let $\jdm$ be its JDM.
For an automorphism of $T$ with cycle type
$\ctype=(m_{a,d})$, the number of cycles of
length $a$ in its ordinary cycle type is
$\sum_{d=1}^{\Delta}m_{a,d}$.
Thus, two automorphisms with distinct ordinary
cycle types necessarily have distinct cycle types
in $\Gamma_{\jdm}$.
Since each of these automorphisms fixes
a connected realization of $\jdm$, it follows that there are
at least $M_\Delta(n)$ cycle types $\ctype$
with $F_{\ctype}(\jdm)>0$.
Together with Proposition~\ref{prop:type-count},
Theorem~\ref{thm:tree-asymptotic} shows that
the worst-case number of nonzero terms in
\eqref{eq:burnside} is
$\exp(\Theta_\Delta((\log n)^{k+1}))$.
Consequently, the worst-case running time of
Algorithm~\ref{alg:exact-jdm} is
$\exp(\Theta_\Delta((\log n)^{k+1}))$.
The order of the exponent cannot be improved
merely by restricting the enumeration to cycle
types with positive fixed-point counts.

\section{Extensions of the Counting Method}
\label{sec:incidence}

In this section, we extend the counting method
developed in Sections~\ref{sec:cycle-types}--\ref{sec:complexity}
to other classes of graphs of bounded degree.
We first consider counting graphs subject only
to a bound on the maximum degree.
We then extend the counting method to graphs
with vertex types and edge colors and show
that local incidence constraints can yield
stronger restrictions on automorphism cycle
lengths and hence improved complexity bounds.
In particular, we show that connected properly
edge-colored graphs with a fixed set of colors
can be counted exactly in polynomial time
and space.

\subsection{Counting Graphs of Bounded Degree}
\label{subsec:bounded-degree-counting}

As a first extension, we consider counting connected
graphs of bounded degree without prescribing their
JDMs.
Let $C_\Delta(n)$ denote the number of connected
unlabeled simple graphs on $n$ vertices with
maximum degree at most $\Delta$.
We describe two approaches for computing
$C_\Delta(n)$ exactly.

For every $\Delta\geq0$, we have $C_\Delta(1)=1$.
For $n\geq2$, we have $C_0(n)=0$, while
$C_1(2)=1$ and $C_1(n)=0$ for $n\geq3$.
Since every connected graph with maximum degree
at most two is a path or a cycle, we have
$C_2(2)=1$ and $C_2(n)=2$ for $n\geq3$.
We therefore assume $n\geq2$ and $\Delta\geq3$
for the remainder of this subsection.

The first approach is to sum the counts over
all possible JDMs.
Every connected graph on $n$ vertices with maximum
degree at most $\Delta$ realizes exactly one
nonzero JDM indexed by degrees $1,\ldots,\Delta$.
Let $\mathcal J_\Delta(n)$ denote the set of
upper-triangular matrices $\jdm$ with nonnegative
integer entries for which the degree-class sizes
$n_1,\ldots,n_\Delta$ determined by
\eqref{eq:jdm-consistency} are nonnegative integers
satisfying $\sum_{d=1}^{\Delta}n_d=n$.
Hence
\[
 C_\Delta(n)=
 \sum_{\jdm\in\mathcal J_\Delta(n)}N(\jdm).
\]
By summing \eqref{eq:jdm-consistency} over all
degree classes, we obtain
\[
 2\sum_{1\leq d\leq e\leq\Delta}J_{de}
 =\sum_{d=1}^{\Delta}dn_d
 \leq\Delta n.
\]
Thus each entry of a matrix in
$\mathcal J_\Delta(n)$ is at most
$\lfloor\Delta n/2\rfloor$.
Since the number of entries is $\Delta(\Delta+1)/2$,
all matrices in $\mathcal J_\Delta(n)$ can be
enumerated in polynomial time for fixed $\Delta$.
Consequently, by Theorem~\ref{thm:jdm-counting},
$C_\Delta(n)$ can be computed exactly with the
same time and space bounds as in
\eqref{eq:main-complexity}.

The second approach is to compute $C_\Delta(n)$
directly without enumerating JDMs.
Since the only degree constraint is that the
maximum degree does not exceed $\Delta$,
the counting recurrence developed in
Section~\ref{sec:fixed-counting} can be adapted
with minor modifications.
In this case, we apply Burnside's lemma to the
action of the symmetric group $S_V$ on the set
of connected graphs with vertex set $V$ and
maximum degree at most $\Delta$, where $|V|=n$.

For each active cycle, we record the degree $u$
of each vertex of the cycle with respect to the
edges selected so far, replacing the category
$(a,d,r,t)$ by $(a,u,t)$.
Since no joint-degree budget is needed, the
counting state reduces to $s=(\hist,K)$.
When processing a source cycle, we require that
the resulting degrees of the vertices in the
source and target cycles do not exceed $\Delta$.
The arguments in
Section~\ref{subsec:connected-components}
remain unchanged, and the bijection in the proof
of Theorem~\ref{thm:sufficient-state} applies
by matching active cycles of the same category
$(a,u,t)$.
Hence the recurrence formula \eqref{eq:positive-recurrence}
also applies with these modifications.
The initial state is obtained by setting $u=0$
for every active cycle, with only the root cycle
being reached.
The terminal conditions are the same as those
in Section~\ref{subsec:counting-recurrence},
except that the budget condition is omitted.

For a cycle type with $q$ distinct cycle lengths,
the number of counting states is bounded by
$(n+1)^{O_\Delta(q)}$, and the successor states
and their transition weights can be computed
in polynomial time for fixed $\Delta$, as in
Section~\ref{subsec:quasipolynomial-counting}.
Moreover, the generation procedure in the proof
of Proposition~\ref{prop:type-count} applies
by treating $V$ as a single class and omitting
the additional restriction on degree classes.
Thus the direct approach gives the same time
and space bounds as in \eqref{eq:main-complexity}.

As a consequence, we can also count graphs of
bounded degree without requiring connectedness.
Let $U_\Delta(n)$ denote the number of unlabeled
simple graphs on $n$ vertices with maximum degree
at most $\Delta$, with $U_\Delta(0)=1$.
By the Euler transform~\cite{HararyPalmer1973},
we have
\[
 \sum_{n\geq0}U_\Delta(n)z^n
 =
 \prod_{r\geq1}(1-z^r)^{-C_\Delta(r)}.
\]
Since the Euler transform can be evaluated in
polynomial time in $n$ given the connected counts
$C_\Delta(1),\ldots,C_\Delta(n)$ of polynomial
bit length, $U_\Delta(n)$ can also be computed
exactly with the same time and space bounds
as in \eqref{eq:main-complexity}.

\subsection{Counting Graphs with Local Incidence Constraints}
\label{subsec:local-incidence-constraints}

We next extend our counting method to graphs
with vertex types and edge colors.
In this setting, we impose local constraints
on the number of neighbors of each type joined
to a vertex by edges of each color.
We also allow constraints on additive statistics
of the graph, generalizing the constraints
imposed by a JDM.

Let $\Vtypes$ and $\Ecolors$ be nonempty finite
sets of vertex types and edge colors, respectively.
We consider simple graphs in which each vertex
has a type in $\Vtypes$ and each edge has a color
in $\Ecolors$.
In this setting, graph isomorphisms are required
to preserve both vertex types and edge colors.

For a vertex $v$ of a graph $G$, define its
\emph{incidence vector}
\[
 \profile(v)\coloneqq
 (x_{\eta,c}(v))_{\eta\in\Vtypes,\ c\in\Ecolors},
\]
where $x_{\eta,c}(v)$ is the number of neighbors
of $v$ of type $\eta$ joined to $v$ by an edge
of color $c$.
In particular, we have
\[
 d_G(v)=\sum_{\eta\in\Vtypes}
        \sum_{c\in\Ecolors}x_{\eta,c}(v).
\]
To prescribe local incidence constraints, for each
vertex type $\tau\in\Vtypes$, we fix a finite set
\(
 \profiles_\tau\subseteq
 \Nzero^{\Vtypes\times\Ecolors}
\)
of allowed incidence vectors.
We call each element of $\profiles_\tau$
an allowed incidence profile of type $\tau$.
We refer to the data
\(
 \model\coloneqq
 (\Vtypes,\Ecolors,(\profiles_\tau)_{\tau\in\Vtypes})
\)
as a \emph{finite incidence model}.
A graph $G$ satisfies the local constraints of
$\model$ if $\profile(v)\in\profiles_\tau$
for every vertex $v$ of type $\tau$.

Throughout the following discussion, we assume
that $\model$ is fixed independently of the
number of vertices.
Define
\[
 \Delta\coloneqq
 \max_{\substack{\tau\in\Vtypes\\
                 \profile\in\profiles_\tau}}
 \sum_{\eta\in\Vtypes}\sum_{c\in\Ecolors}x_{\eta,c},
\]
with the convention that the maximum is zero
if all the sets $\profiles_\tau$ are empty.
Then every graph $G$ satisfying the local constraints
of $\model$ has $\Delta(G)\leq\Delta$,
where $\Delta$ depends only on $\model$.

For a fixed finite incidence model $\model$,
we consider the following graph statistics:
\begin{enumerate}[label=(\roman*)]
 \item For each $\tau\in\Vtypes$, the number
 $n_\tau$ of vertices of type $\tau$.
 \item For each $\tau\in\Vtypes$ and
 $\profile\in\profiles_\tau$, the number of vertices
 of type $\tau$ whose incidence vector is $\profile$.
 \item For each unordered pair of vertex types
 $\tau,\eta\in\Vtypes$ and each color $c\in\Ecolors$,
 the number of edges of color $c$ joining vertices
 of these types, including edges within a single type.
\end{enumerate}
Let $\popvec\coloneqq(n_\tau)_{\tau\in\Vtypes}$
be the vector of prescribed numbers of vertices
of each type, and let $\statvec$ be the vector
of prescribed values for a selection of the
statistics in (ii) and (iii).
Since $\model$ is fixed, the number of these
statistics is bounded by a constant depending
only on $\model$, and each statistic is
$O_\model(n)$, where
$n=\sum_{\tau\in\Vtypes}n_\tau$.
Given a fixed finite incidence model $\model$
and prescribed vectors $\popvec$ and $\statvec$,
we consider the problem of counting connected
graphs satisfying all the specified constraints
up to isomorphism.
Let $N_\model(\popvec,\statvec)$ denote the
number of such isomorphism classes.
If any prescribed value in $\statvec$ lies
outside the range $0,\ldots,n$ for vertex counts
or $0,\ldots,\lfloor\Delta n/2\rfloor$ for edge
counts, then $N_\model(\popvec,\statvec)=0$.
We therefore assume that all prescribed values
lie in their respective ranges.

The counting problems considered in
Sections~\ref{sec:fixed-counting}
and~\ref{subsec:bounded-degree-counting}
are special cases of this general counting problem.
To count connected realizations of a prescribed
JDM $\jdm$, we take
$\Vtypes=\{1,\ldots,\Delta\}$ and use a single
edge color.
For each type $d$, we allow all incidence vectors
whose entries sum to $d$.
We prescribe the number $n_d$ of vertices of
type $d$ as determined by \eqref{eq:jdm-consistency}
and the number of edges between types $d$ and $e$
to be $J_{de}$.
Since the type of each vertex is uniquely
determined by its degree, the resulting
isomorphism classes correspond exactly to
the connected realizations of $\jdm$.
Similarly, the bounded-degree counting problem
in Section~\ref{subsec:bounded-degree-counting}
is obtained by using one vertex type, one edge
color, and the allowed incidence vectors
$(0),(1),\ldots,(\Delta)$, without prescribing
any additional statistics.

The constraints considered here are related to
several generalizations of JDMs studied in
the literature.
Erd\H{o}s et al.~\cite{ErdosEtAl2017}
study graph realizations with prescribed vertex
degrees and numbers of edges between classes
of an arbitrary vertex partition, using the
partition adjacency matrix and skeleton graph
models.
The incidence vectors introduced above are
also related to the labeled stub-stars of
\v{C}ibej et al.~\cite{CibejEtAl2023},
which record the degrees of the neighbors of
each vertex.
Both studies primarily address realizability
and construction, whereas our objective is to
count connected realizations up to isomorphism.

As in Section~\ref{sec:preliminaries}, fix pairwise
disjoint labeled vertex sets $V_\tau$ with
$|V_\tau|=n_\tau$ for every $\tau\in\Vtypes$,
and put $V=\bigsqcup_{\tau\in\Vtypes}V_\tau$.
Every vertex of $V_\tau$ has type $\tau$.
We apply Burnside's lemma to the action of
\(
 \Gamma\coloneqq
 \prod_{\tau\in\Vtypes}S_{V_\tau}
\)
on the set of connected graphs on $V$ satisfying
the prescribed constraints.
For $\sigma\in\Gamma$, let
$F_\sigma(\popvec,\statvec)$ denote the number
of such graphs fixed by $\sigma$.
As in Section~\ref{sec:preliminaries}, we define
the cycle type of $\sigma$ by
\[
 \ctype\coloneqq(m_{a,\tau})_{a\geq1,\ \tau\in\Vtypes},
\]
where $m_{a,\tau}$ is the number of cycles of
length $a$ in the restriction of $\sigma$ to
$V_\tau$.
Thus $\sum_{a\geq1}a m_{a,\tau}=n_\tau$ for
every $\tau\in\Vtypes$.
We write $F_{\ctype}(\popvec,\statvec)$ for the
common fixed-point count of permutations of
cycle type $\ctype$.
The centralizer order $z_{\ctype}$ and the
conjugacy-class size $c_{\ctype}$ are given by
\eqref{eq:centralizer}, with degree classes
replaced by vertex types.
Hence, as in \eqref{eq:burnside}, we obtain
\[
 N_\model(\popvec,\statvec)
 =
 \frac{1}{|\Gamma|}
 \sum_{\ctype}c_{\ctype}
 F_{\ctype}(\popvec,\statvec),
\]
where the sum is taken over all cycle types
of $\Gamma$.

We now extend the counting recurrence developed
in Section~\ref{sec:fixed-counting} to compute
these fixed-point counts.
As in Section~\ref{sec:preliminaries}, for a given
permutation $\sigma\in\Gamma$, we construct graphs
fixed by $\sigma$ by selecting edge orbits.
In this setting, we additionally assign a single
color to all edges of each selected orbit.
As in Section~\ref{subsec:bounded-degree-counting},
we record the incidences with respect to the
edges selected so far.
Since $\sigma$ preserves vertex types and
all edges of each selected orbit have the
same color, all vertices of an active cycle
have the same incidence vector with respect
to the edges selected so far.
Denoting this vector by $\supplied$, we replace
the category $(a,d,r,t)$ by
$(a,\tau,\supplied,t)$, where $\tau$ is the
vertex type of the cycle.

The counting state is again given by
\[
 s=(\hist,\budget,K),
\]
where $\hist$ is the histogram of the active
cycles with the new categories, $\budget$ is
the remaining budget for the statistics prescribed
by $\statvec$, and $K$ is the number of connected
components of the explored graph.

The main modifications to the construction
procedure in Section~\ref{subsec:partial-graphs}
concern the admissible choices and the
corresponding updates of the counting state.
The incidence vectors are updated according to
the orbit formulas in Section~\ref{sec:preliminaries}.
For example, selecting a joining orbit of color
$c$ between a source cycle of length $a$ and
type $\tau$ and a target cycle of length $b$
and type $\eta$ increases the $(\eta,c)$ entry
of the source vector by $b/g$ and the $(\tau,c)$
entry of the target vector by $a/g$, where
$g=\gcd(a,b)$.
An admissible choice must yield an allowed
incidence profile for the source cycle and an
incidence vector coordinatewise bounded by
some allowed profile for each target cycle.
The remaining budget is updated by subtracting
the contributions of the newly selected edges
and those of the vertices in the processed source
cycle according to its resulting incidence profile.
All entries of the updated budget must be
nonnegative.

We now establish the correctness of the
modified counting procedure.
The arguments in
Section~\ref{subsec:connected-components}
remain unchanged, since connectedness is
independent of vertex types and edge colors.
The bijection in the proof of
Theorem~\ref{thm:sufficient-state} also extends
by matching active cycles of the same category
$(a,\tau,\supplied,t)$ and preserving the colors
of the additional edges.
This bijection preserves the resulting incidence
vectors of the active vertices and their
contributions to the remaining budget.
The incidence profiles of the processed vertices
have already been checked, and their contributions
to the prescribed statistics have been accounted
for in the remaining budget.
Thus, the counting recurrence developed in
Section~\ref{subsec:counting-recurrence}
applies with the modified admissible choices.
The initial counting state is obtained by setting
$\supplied=\zerovec$ for every active cycle,
marking only the root cycle as reached,
setting $\budget=\statvec$, and setting $K$
equal to the length of the root cycle.
The terminal conditions remain unchanged.

The complexity analysis in
Section~\ref{subsec:quasipolynomial-counting}
also applies to the modified counting recurrence.
For a fixed cycle type $\ctype$ with $q$ distinct
cycle lengths, the number of histogram entries
per cycle length and the number of budget entries
are bounded by constants depending only on $\model$.
Since each histogram entry is at most $n$ and
each budget entry is $O_\model(n)$, the number
of distinct counting states is bounded by
$(n+1)^{O_\model(q)}$.

As in the proof of Lemma~\ref{lem:transition-generation},
at most $\Delta$ edge orbits are selected when
processing a source cycle, and each selected
orbit receives one of a fixed number of colors.
Thus all successor states and their transition
weights can still be computed in polynomial
time in $n$.
The bit-length bound for the completion counts
also remains $O_\model(n\log(n+1))$, since
edge colorings introduce at most an additional
factor of $|\Ecolors|^{\lfloor\Delta n/2\rfloor}$
in the upper bound in \eqref{eq:integer-bound}.
Consequently, $F_{\ctype}(\popvec,\statvec)$
can be computed in time and space
$(n+1)^{O_\model(q)}$.

So far, we have considered counting problems
in which the values of selected statistics are
prescribed exactly.
Since $\model$ is fixed and there are only
polynomially many possible vectors of these
statistics, the counting method also allows
more general constraints on their values.
Specifically, for a fixed polynomial-time
predicate on these statistics, we sum the counts
over all vectors satisfying the predicate.
This introduces only an additional factor
polynomial in $n+\ell_{\mathrm{par}}$, where
$\ell_{\mathrm{par}}$ is the total bit length
of the numerical parameters of the predicate.
Similarly, if the number of vertices of each
type is not prescribed, we sum the counts
over all possible vectors $\popvec$ satisfying
$\sum_{\tau\in\Vtypes}n_\tau=n$.

\subsection{Complexity Bounds for Finite Incidence Models}
\label{subsec:refined-complexity}

In the preceding subsection, we analyzed the
complexity of computing the fixed-point count
for a given cycle type.
To analyze the complexity of computing
$N_\model(\popvec,\statvec)$, we now extend
the arguments in Section~\ref{sec:cycle-types}
to graphs with vertex types and edge colors.
An automorphism fixing a vertex can only
permute its neighbors of the same type joined
to it by edges of the same color.
This observation allows us to strengthen
Lemma~\ref{lem:prime-stabilizers}.

Let $i$ and $j$ denote indices in
$\Vtypes\times\Ecolors$, and write $x_i$
for the corresponding entry of an incidence
vector $\profile$.
Define
\begin{equation}\label{eq:alpha-beta}
 \alpha\coloneqq
 \max_{\substack{\tau\in\Vtypes,\ 
                 \profile\in\profiles_\tau\\
                 i\in\Vtypes\times\Ecolors}}
 x_i,
 \qquad
 \beta\coloneqq
 \max_{\substack{\tau\in\Vtypes,\ 
                 \profile\in\profiles_\tau\\
                 j\in\Vtypes\times\Ecolors,\ x_j>0}}
 \max_{i\in\Vtypes\times\Ecolors}
 \bigl(x_i-\one_{\{i=j\}}\bigr),
\end{equation}
with the convention that the maximum over an
empty set is zero.
Here $\alpha$ bounds the number of neighbors
of a specified type joined to a vertex by
edges of a specified color, whereas $\beta$
bounds this number after one neighbor has
been excluded.
Since excluding one neighbor decreases exactly
one positive entry of the incidence vector
by one, we have
\[
 \beta\leq\alpha\leq\beta+1.
\]
Moreover, by the definition of $\Delta$,
we have
\[
 \alpha\leq\Delta,
 \qquad
 \beta\leq\max\{0,\Delta-1\}.
\]
For the finite incidence model corresponding
to the counting problem with a prescribed JDM,
as described in
Section~\ref{subsec:local-incidence-constraints},
we have $\alpha=\Delta$ and $\beta=\Delta-1$.
Thus the following lemma generalizes
Lemma~\ref{lem:prime-stabilizers} by replacing
$\Delta$ and $\Delta-1$ with $\alpha$ and $\beta$,
respectively.

\begin{lemma}\label{lem:incidence-stabilizers}
Let $G$ be a connected graph satisfying the
local constraints of a finite incidence model
$\model$, and let $\rho$ be an automorphism of
$G$ whose order is a power of a prime $p$.
Then the following hold.
\begin{enumerate}[label=(\roman*)]
 \item If $p>\beta$ and $\rho$ fixes both
 endpoints of an edge, then $\rho$ is the
 identity.
 \item If $p>\alpha$ and $\rho$ fixes a vertex,
 then $\rho$ is the identity.
 \item If $p=\alpha=\beta+1$ and $\rho$ fixes
 a vertex, then $\rho^p$ is the identity.
\end{enumerate}
\end{lemma}

\begin{proof}
If $G$ has only one vertex, then $\rho$ is
the identity. Hence we assume that $G$ has
at least two vertices.

To prove (i), suppose that $\rho$ fixes two
adjacent vertices $v$ and $w$.
Partition the neighbors of $v$ other than $w$
according to their types and the colors of
their edges to $v$.
By the definition of $\beta$, each set in this
partition has size at most $\beta$.
Since $\rho$ preserves vertex types and edge
colors, it permutes the vertices within each
of these sets.
Moreover, the lengths of the cycles of the
induced permutations are powers of $p$.
As $\beta<p$, every such cycle has length one.
Hence every neighbor of $v$ is fixed by $\rho$.
Repeating this argument along paths from the
fixed edge, as in the proof of
Lemma~\ref{lem:prime-stabilizers},
we see that $\rho$ fixes every vertex of $G$.

For (ii), suppose that $\rho$ fixes a vertex $v$.
Partition all neighbors of $v$ according to
their types and the colors of their edges to $v$.
By the definition of $\alpha$, each set in
this partition has size at most $\alpha$.
Since $p>\alpha$, every neighbor of $v$ is
fixed by $\rho$.
Thus (i) implies that $\rho$ is the identity.

Finally, suppose that $p=\alpha=\beta+1$ and
$\rho$ fixes a vertex $v$.
Each set in the above partition has size
at most $p$, so the cycles of the permutation
induced by $\rho$ on the neighbors of $v$
have length either one or $p$.
Consequently, $\rho^p$ fixes $v$ and all its
neighbors.
Applying (i) to $\rho^p$ proves (iii).
\end{proof}

We now use Lemma~\ref{lem:incidence-stabilizers}
to establish the complexity bounds for the
counting problem formulated in
Section~\ref{subsec:local-incidence-constraints}.
If $\beta=0$, every allowed incidence profile
has total degree at most one, so every connected
graph satisfying the local constraints has at
most two vertices.
We therefore consider the case $\beta\geq1$
in the following theorem.

\begin{theorem}\label{thm:refined-incidence}
Fix a finite incidence model $\model$ with
$\beta\geq1$.
Let $\popvec$ and $\statvec$ be prescribed
vectors as defined in
Section~\ref{subsec:local-incidence-constraints},
and let $n=\sum_{\tau\in\Vtypes}n_\tau\geq1$.
Then $N_\model(\popvec,\statvec)$ can be computed
exactly in time and space
\begin{equation}\label{eq:refined-complexity}
 \exp\!\left(
 O_\model\!\left((1+\log n)^{\pi(\beta)+1}\right)
 \right)
\end{equation}
in the standard bit model.
For constraints specified by a fixed polynomial-time
predicate as described in
Section~\ref{subsec:local-incidence-constraints},
the same bounds hold up to an additional factor
polynomial in $n+\ell_{\mathrm{par}}$.
\end{theorem}

\begin{proof}
We follow the proof of
Theorem~\ref{thm:jdm-counting},
with the generation of candidate cycle types
adapted to the local incidence constraints.

Let $\sigma$ be an automorphism of a connected
graph satisfying the prescribed constraints,
and let $L\coloneqq\operatorname{ord}(\sigma)$.
As in the proof of
Proposition~\ref{prop:prime-span},
the stabilizer in $\langle\sigma\rangle$ of
a vertex belonging to a cycle of length $a$
contains an element of order
$p^{v_p(L)-v_p(a)}$ for every prime $p$.
By Lemma~\ref{lem:incidence-stabilizers}(ii),
we have
\(
 v_p(a)=v_p(L)
\)
for every prime $p>\alpha$.
If $p=\alpha=\beta+1$ is prime, then
Lemma~\ref{lem:incidence-stabilizers}(iii) gives
$\max\{0,v_p(L)-1\}\leq v_p(a)\leq v_p(L)$.

Combining these restrictions with the fact that
$\beta\leq\alpha\leq\beta+1$, we can describe
the possible cycle lengths of $\sigma$ as in
Corollary~\ref{cor:support}.
Define
\[
 R\coloneqq
 \operatorname{rough}_\beta
 \bigl(\gcd\{a:a\text{ is a cycle length of }\sigma\}\bigr).
\]
Then every cycle length of $\sigma$ is of the
form $ueR$, where $u$ is a $\beta$-smooth
positive integer and
\[
 e\in
 \begin{cases}
  \{1,\alpha\}, & \text{if $\alpha=\beta+1$ is prime},\\
  \{1\}, & \text{otherwise}.
 \end{cases}
\]
Since every cycle length is divisible by $R$
and $\sigma$ preserves each vertex type,
we have $R\mid n_\tau$ for every
$\tau\in\Vtypes$.

Put $k\coloneqq\pi(\beta)$.
By the same argument as that following
Corollary~\ref{cor:support}, for each $R$,
the number of possible cycle lengths not
exceeding $n$ is $O_\model((1+\log n)^k)$.
We therefore adapt the generation procedure
in the proof of Proposition~\ref{prop:type-count}
by considering $\beta$-rough divisors of
$\gcd\{n_\tau:n_\tau>0\}$, replacing degree
classes with vertex types, and using the
possible cycle lengths described above.
We retain the condition that $R$ is the
$\beta$-rough part of the greatest common
divisor of the cycle lengths, but omit the
additional restriction on degree classes in
Corollary~\ref{cor:support}.
Since the number of vertex types is fixed,
the same complexity analysis shows that both
the number of candidate cycle types and their
generation time are bounded by
\[
 \exp\!\left(O_\model((1+\log n)^{k+1})\right).
\]
Moreover, each candidate cycle type has
$q=O_\model((1+\log n)^k)$ distinct cycle lengths,
and every cycle type with
$F_\ctype(\popvec,\statvec)>0$
is among these candidates.

By the analysis in
Section~\ref{subsec:local-incidence-constraints},
each fixed-point count can be computed in
time and space $(n+1)^{O_\model(q)}$.
Combining this bound with the above bounds
on the number of candidate cycle types and
their distinct cycle lengths, and evaluating
the Burnside sum as in the proof of
Theorem~\ref{thm:jdm-counting},
we obtain the time and space bounds in
\eqref{eq:refined-complexity}.

The assertion for constraints specified by
a fixed polynomial-time predicate follows
from the summation argument at the end of
Section~\ref{subsec:local-incidence-constraints}.
\end{proof}

In particular, Theorem~\ref{thm:refined-incidence}
shows that $N_\model(\popvec,\statvec)$ can be
computed in polynomial time and space when
$\beta=1$, since $\pi(1)=0$.
For $\Delta\geq3$, this bound improves upon
the bound obtained using only the maximum
degree whenever $\pi(\beta)<\pi(\Delta-1)$.
For example, consider a finite incidence model
with one vertex type, two edge colors, and
the sole allowed incidence profile $(2,2)$.
Then $\Delta=4$ and $\beta=2$, so the exponent
of $1+\log n$ in the complexity bound decreases
from three to two.

\subsection{Properly Edge-Colored Graphs}
\label{subsec:proper-edge-colored-graphs}

A particularly interesting case is that of
finite incidence models with $\alpha\leq1$.
This case includes \emph{properly edge-colored graphs},
in which no two edges incident with the same
vertex have the same color.
By Theorem~\ref{thm:refined-incidence} and
the observation for $\beta=0$, the counting
problem in this case can be solved in
polynomial time and space.
Moreover, all cycles of an automorphism
have the same length, as shown below.
Consequently, the candidate cycle types can
be determined directly from the prescribed
numbers of vertices of each type, without
enumerating cycle multiplicities.

\begin{corollary}\label{cor:proper-polynomial}
Fix a finite incidence model $\model$ with
$\alpha\leq1$.
For every connected graph satisfying the local
constraints of $\model$, the automorphism group
acts semiregularly on the vertex set, that is,
no nonidentity automorphism fixes a vertex.
In particular, all cycles of any automorphism
have the same length.
Moreover, $N_\model(\popvec,\statvec)$ can be
computed exactly in polynomial time and space
in $n$ in the standard bit model.
\end{corollary}

\begin{proof}
Suppose that an automorphism $\rho$ of a
connected graph satisfying the local constraints
of $\model$ fixes a vertex $v$.
Since $\alpha\leq1$, each neighbor of $v$
is uniquely determined among its neighbors
by its type and the color of its edge to $v$.
Hence $\rho$ fixes every neighbor of $v$.
Repeating this argument along paths from $v$,
we see that $\rho$ fixes every vertex of the
graph.

Now let $\sigma$ be an automorphism of order
$L$.
If $\sigma$ has a cycle of length $a<L$,
then $\sigma^a$ is a nonidentity automorphism
fixing a vertex, a contradiction.
Thus every cycle of $\sigma$ has length $L$.

For a cycle type consisting only of cycles
of length $a$, we necessarily have
$a\mid n_\tau$ for every $\tau\in\Vtypes$.
Moreover, the cycle type is uniquely determined
by $a$, since $m_{a,\tau}=n_\tau/a$ for every
$\tau\in\Vtypes$ and all other entries are zero.
Hence there are at most $n$ candidate cycle
types.
By the complexity analysis in
Section~\ref{subsec:local-incidence-constraints},
each corresponding fixed-point count can be
computed in polynomial time and space, since
there is only one distinct cycle length.
Evaluating the Burnside sum over these cycle
types gives the required polynomial time and
space bounds.
\end{proof}

As an application of Corollary~\ref{cor:proper-polynomial},
consider properly edge-colored graphs with a fixed
set of $q$ colors.
These graphs are described by a finite incidence
model with one vertex type and the set
$\{0,1\}^q$ of allowed incidence profiles.
In particular, properly edge-colored $q$-regular
graphs are obtained by restricting the allowed
profiles to $\{(1,\ldots,1)\}$.
Since $\alpha\leq1$ in both models, the numbers
of connected graphs on $n$ vertices up to
color-preserving isomorphism can be computed
exactly in polynomial time and space in $n$.

The restriction on automorphism cycle lengths
in Corollary~\ref{cor:proper-polynomial} can also
be understood in terms of the permutation
representation of properly edge-colored graphs.
For each color $c$, the edges of color $c$
form a matching.
Let $\iota_c$ be the permutation that exchanges
the endpoints of each edge of color $c$ and
fixes every vertex not incident with an edge
of that color.
Thus $\iota_c^2=\mathrm{id}$, and the edge-colored
graph is determined by the tuple
$(\iota_1,\ldots,\iota_q)$.
The graph is connected if and only if the group
generated by $\iota_1,\ldots,\iota_q$ acts
transitively on the vertex set.
Two such graphs on the same vertex set are
color-preservingly isomorphic if and only if
their corresponding tuples of permutations
are simultaneously conjugate.
In particular, a permutation is a color-preserving
automorphism if and only if it commutes with
every $\iota_c$.
Hence the semiregularity of the automorphism
group follows also from the fact that the
centralizer of a transitive permutation group
acts semiregularly.

This representation is closely related to
classical enumeration problems.
When every color occurs exactly once at every
vertex, the permutations $\iota_c$ are
fixed-point-free involutions.
Read~\cite[Section~6(a)]{Read1959} counted
superpositions of the corresponding perfect
matchings, allowing multiple edges.
For three colors, Bottinelli et al.~\cite[Theorems~5.1 and~5.3, Example~5.2]
{BottinelliCiobanuKolpakov2022}
obtained generating series for isomorphism
classes of connected loopless trivalent
multigraphs with a proper edge coloring,
using their correspondence with conjugacy
classes of free subgroups of
$\mathbb Z_2*\mathbb Z_2*\mathbb Z_2$.
See also Mednykh~\cite{Mednykh2008}
for the general enumeration of transitive
permutation representations.

For the simple graphs considered here,
however, no two permutations $\iota_c$
may contain the same transposition.
This additional restriction means that the
matchings of different colors cannot be
chosen independently.
While McLeod~\cite{McLeod2010} studied
the asymptotic enumeration of sets of
edge-disjoint perfect matchings in a labeled
complete graph, our counting recurrence
incorporates edge-disjointness together with
connectedness and the prescribed incidence
constraints.
Corollary~\ref{cor:proper-polynomial}
thus provides a polynomial-time algorithm
for exact counting up to color-preserving
isomorphism, including the case in which
some colors are absent at a vertex.

\section{Efficient Evaluation of the Counting Recurrence}
\label{sec:evaluation}

The counting algorithm presented in
Section~\ref{subsec:quasipolynomial-counting}
evaluates the recurrence \eqref{eq:positive-recurrence}
by memoization.
In this section, we describe several ways to reduce
the time and memory requirements of the counting
method, both for prescribed JDMs and for the counting
problems considered in Section~\ref{sec:incidence}.
We first simplify the representation of counting
states and the computation of transition weights.
We then present a forward evaluation procedure
that computes the weighted sum in Burnside's formula
directly by processing the counting states in layers,
without retaining the entire table of completion
counts.

\subsection{Compact Representation of Counting States}
\label{subsec:compact-states}

We first consider how to represent counting states
more compactly by omitting redundant information.

Recall from Proposition~\ref{prop:reached-flag}
that, after the root cycle has been processed,
an active cycle in degree class $V_d$ is reached
if and only if its residual degree $r$ satisfies
$r<d$.
Consequently, the reached indicator $t$ can be
omitted from the histogram, and we use the entries
\[
  H_{a,d,r}\coloneqq H_{a,d,r,0}+H_{a,d,r,1}.
\]
Similarly, after the root cycle has been processed,
an active cycle is reached if and only if $u>0$
in the counting problem considered in
Section~\ref{subsec:bounded-degree-counting},
or $\supplied\ne\zerovec$ in the counting problem
considered in
Section~\ref{subsec:local-incidence-constraints}.
Thus the reached indicator can also be omitted
in these counting problems.
In each case, the initial state is an exception,
since the root cycle is reached even though
no edges have been selected.
However, the category of the root cycle is
determined by the selection rule in
Section~\ref{subsec:partial-graphs}.
Thus a single indicator of whether the root cycle
has been processed suffices to recover the reached
status of every active cycle from the reduced
histogram.

The remaining joint-degree budget also contains
redundant information.
By \eqref{eq:residual-consistency}, we have
\[
  2B_{dd}
  =\sum_{a,r}arH_{a,d,r}
   -\sum_{e\ne d}B_{\min(d,e),\max(d,e)}.
\]
Thus the diagonal entries of $\budget$ are
determined by the histogram and the off-diagonal
entries of $\budget$.
However, it may be preferable to retain the entire
budget, since its nonnegativity can then be checked
directly without reconstructing the diagonal entries
at each transition.

A special case in which the entire budget can be
omitted is that of $d$-regular graphs.
Since the prescribed degree is the same for every
vertex, the histogram can be indexed by $(a,r)$.
Moreover, the above relation reduces to
\[
  2B_{dd}=\sum_{a,r}arH_{a,r}.
\]
Hence the remaining edge budget is completely
determined by the histogram.
Each transition decreases the sum of the residual
degrees over all active vertices by twice the
number of newly selected edges, so the budget
is updated implicitly through the histogram.
The counting state can therefore be represented
by the histogram, the number $K$ of connected
components of the explored graph, and the
indicator distinguishing the initial state.

In all of the above representations, we retain
the number $K$ of connected components of the
explored graph, since this information is
necessary in general, as demonstrated by
Example~\ref{ex:component-information}.
In the counting problem with a prescribed JDM,
we also retain active cycles of residual degree
zero until they are processed.
When such a cycle is selected as the source cycle,
no additional edges are selected, and there is
a unique transition of weight one.

\subsection{Efficient Computation of Transition Weights}
\label{subsec:efficient-transition-weights}

We next consider how to simplify the computation
of the transition weights in
Proposition~\ref{prop:transition-weights}.
In the proof of Lemma~\ref{lem:transition-generation},
the quantities $w_{\mathrm{int}}(m,\varepsilon,\eta_0)$
and $w_{\gamma,\xi}$ are computed by enumerating
sets of distances and offsets, respectively.
In certain cases, these quantities can be computed
directly without such enumeration.

An important simplification arises when $K=1$,
that is, when the explored graph is connected.
By Lemma~\ref{lem:gcd-update}, every successor
state also satisfies $K'=1$.
Thus the selections of internal orbits can be
classified by $(m,\varepsilon)$ alone, and those
of joining orbits by $\ell$ alone, using the
notation in Section~\ref{subsec:counting-recurrence}.
For a source cycle of length $a$ and a target
category $\gamma=(b,e,u,t)$, we obtain
\[
  w_{\mathrm{int}}(m,\varepsilon,1)
  =\binom{\lfloor(a-1)/2\rfloor}{m},
  \qquad
  w_{\gamma,(\ell,1)}
  =\binom{\gcd(a,b)}{\ell},
\]
for the permitted values of $m$, $\varepsilon$,
and $\ell$.
Hence, when $K=1$, these quantities can be
computed directly without enumerating the
sets of distances and offsets.

For the counting problem with local incidence
constraints considered in
Section~\ref{subsec:local-incidence-constraints},
a further simplification is possible regardless
of the value of $K$.
Since the colors assigned to the selected edge
orbits do not affect the connected components
of the explored graph, we can count the assignments
of colors separately from the selections of
edge orbits.
Consider a selection of $\ell$ joining orbits
between a source cycle and a target cycle.
For each $c\in\Ecolors$, let $\ell_c$ be the
number of these orbits assigned color $c$, where
$\sum_{c\in\Ecolors}\ell_c=\ell$.
The number of such color assignments is
\[
  \frac{\ell!}{\prod_{c\in\Ecolors}\ell_c!}.
\]
Since all joining orbits between the two cycles
have the same size, the contributions to the
incidence vectors and the prescribed statistics
are determined by the numbers $\ell_c$.
Thus, for a given class of selections of joining
orbits, we can multiply the number of selections
by the above multinomial coefficient, provided
that the corresponding incidence and budget
constraints are satisfied.
The same argument applies to internal orbits
other than the diameter matching, whose color,
if selected, is assigned separately.


\subsection{Multi-Source Layered Evaluation}
\label{subsec:layered-evaluation}

We now consider an alternative way of evaluating
the counting recurrence \eqref{eq:positive-recurrence}
that reduces the number of counting states that
need to be retained simultaneously.
As described in
Section~\ref{subsec:quasipolynomial-counting},
Algorithm~\ref{alg:exact-jdm} computes the number
of connected realizations of a prescribed JDM
up to isomorphism by evaluating the completion
count $F(s_{\ctype})$ for each candidate cycle
type $\ctype$.
Although the completion counts can be shared
across different candidate cycle types, the
memoization table may contain counting states
with different numbers of active cycles.
Instead of computing the completion count
for each initial state, we show that their
weighted sum can be computed directly.

Throughout this subsection, we fix a counting
problem and denote the corresponding permutation
group by $\Gamma$.
Let $\mathscr M$ be the set of candidate cycle
types, containing all cycle types with positive
fixed-point counts.
For each $\ctype\in\mathscr M$, let $s_{\ctype}$
be its initial counting state and let
$c_{\ctype}=|\Gamma|/z_{\ctype}$ be the size
of the corresponding conjugacy class.
By Burnside's lemma, the desired count is
\[
  \frac{1}{|\Gamma|}
  \sum_{\ctype\in\mathscr M}
  c_{\ctype}F(s_{\ctype}).
\]

To evaluate this sum, we represent the counting
recurrence by a weighted directed graph.
Let $\mathscr S$ be the set of all counting states
reachable from at least one initial state
$s_{\ctype}$ with $\ctype\in\mathscr M$.
We introduce a directed edge from $s$ to $s'$
whenever $s'$ is a successor state of $s$,
and assign it the weight $w(s,s')$.
By Theorem~\ref{thm:sufficient-state} and its
extension in
Section~\ref{subsec:local-incidence-constraints},
the successor states and their transition weights
depend only on the current counting state,
regardless of the initial cycle type.
Thus different initial states may lead to
the same counting state in this directed graph.
A similar sharing of states across cycle types
is used by Cheng and Xu~\cite[Sections~4.3 and~5]
{ChengXu2026}.

For a counting state $s$, let $g(s)$ denote
the number of its active cycles.
In the counting problem with a prescribed JDM,
we have
\[
  g(s)=\sum_{a,d,r,t}H_{a,d,r,t},
\]
and the corresponding expression for the other
representations of counting states is obtained
by summing all entries of the histogram.
Since each transition processes exactly one
active cycle, every directed edge $s\to s'$
satisfies
\[
  g(s')=g(s)-1.
\]
Consequently, the directed graph is acyclic,
and its vertex set can be partitioned into
the layers
\[
  \mathscr S_j
  \coloneqq
  \{s\in\mathscr S:g(s)=j\},
  \qquad j=0,\ldots,n.
\]
Every directed edge from a state in
$\mathscr S_j$ leads to a state in
$\mathscr S_{j-1}$.
Let $\mathscr T\subseteq\mathscr S_0$ denote
the set of states satisfying the terminal
conditions for a connected completion.
In particular, for prescribed JDMs,
these are the states with
$\hist=\zerovec$, $\budget=\zerovec$, and $K=1$.
For counting problems without a remaining budget,
the budget condition is omitted.

We assign an initial weight to each counting
state $s\in\mathscr S$ by setting
\[
  I(s)\coloneqq
  \sum_{\substack{\ctype\in\mathscr M\\
                  s_{\ctype}=s}}
  c_{\ctype},
\]
where the sum is zero if $s$ is not an initial
state.
We then define the forward weight $P(s)$ of
each state $s$ by
\[
  P(s)=I(s)+
  \sum_{p:\,p\to s}P(p)w(p,s).
\]
Since all predecessors of a state in
$\mathscr S_j$ belong to $\mathscr S_{j+1}$,
these weights can be computed by processing
the layers in decreasing order of $j$.
More precisely, when processing a state $s$,
we add $P(s)w(s,s')$ to the accumulated weight
of each successor state $s'$.
As the initial states need not belong to the
same layer, we also add the initial weight
$I(s)$ before processing each state $s$.

We summarize this procedure in
Algorithm~\ref{alg:layered}.
The map $L$ stores the accumulated weights of
the states in the current layer, and the map
$L_{\mathrm{next}}$ stores those of their
successor states in the next layer.
Once the current layer has been processed,
its map can be discarded.
The following proposition establishes the
correctness of this evaluation procedure.

\begin{breakablealgorithm}
\algcaption{Multi-source layered evaluation}
           {alg:layered}
\begin{algorithmic}[1]
\Require Number of vertices $n$, group order
         $|\Gamma|$, initial counting states
         $s_{\ctype}$ and conjugacy-class sizes
         $c_{\ctype}$ for $\ctype\in\mathscr M$,
         a procedure for computing successor states
         and their transition weights, and the
         acceptance condition defining $\mathscr T$.
\Ensure The number of connected realizations
        up to isomorphism.

\State Initialize $I_0,\ldots,I_n$ as empty maps
       with default value zero

\For{each $\ctype\in\mathscr M$}
  \State $j\gets g(s_{\ctype})$
  \State $I_j[s_{\ctype}]\gets
         I_j[s_{\ctype}]+c_{\ctype}$
\EndFor

\State $L\gets$ an empty map with default value zero

\For{$j=n,n-1,\ldots,0$}
  \For{each $s\in I_j$}
    \State $L[s]\gets L[s]+I_j[s]$
  \EndFor
  \State Discard $I_j$

  \If{$j=0$}
    \State $M\gets
           \sum_{\substack{s\in L\\s\in\mathscr T}}
           L[s]$
    \State \Return $M/|\Gamma|$
  \EndIf

  \State $L_{\mathrm{next}}\gets$
         an empty map with default value zero

  \For{each $s\in L$}
\State Compute the map $W$ with $W[s']=w(s,s')$
       for every successor state $s'$ of $s$
    \For{each $s'\in W$}
      \State $L_{\mathrm{next}}[s']\gets
             L_{\mathrm{next}}[s']
             +L[s]W[s']$
    \EndFor
  \EndFor

  \State Discard $L$;
         $L\gets L_{\mathrm{next}}$
\EndFor
\end{algorithmic}
\end{breakablealgorithm}

\begin{proposition}\label{prop:forward-evaluation}
The forward weights computed by
Algorithm~\ref{alg:layered} satisfy
\begin{equation}\label{eq:forward-mass}
  \sum_{s\in\mathscr T}P(s)
  =
  \sum_{\ctype\in\mathscr M}
  c_{\ctype}F(s_{\ctype}).
\end{equation}
In particular, division by $|\Gamma|$ gives
the required number of isomorphism classes.
\end{proposition}

\begin{proof}
For a directed path in the counting state graph,
we define its weight as the product of the
transition weights along the path, with the
convention that a path of length zero has
weight one.
By the counting recurrence
\eqref{eq:positive-recurrence} and its terminal
conditions, $F(s)$ is the sum of the weights
of all directed paths from $s$ to states in
$\mathscr T$.

On the other hand, by induction on the layers
in decreasing order, the forward weight $P(s)$
is the sum, over all $\ctype\in\mathscr M$,
of the weights of all directed paths from
$s_{\ctype}$ to $s$, multiplied by the
corresponding initial weight $c_{\ctype}$.
Indeed, the paths of length zero contribute
$I(s)$, while every path of positive length
is obtained by extending a path to a predecessor
$p$ by the directed edge $p\to s$.
The contribution of such extensions is
$P(p)w(p,s)$.

Summing the forward weights over all states
in $\mathscr T$ and interchanging the finite
sums, we obtain
\[
  \sum_{s\in\mathscr T}P(s)
  =
  \sum_{\ctype\in\mathscr M}
  c_{\ctype}F(s_{\ctype}),
\]
which proves \eqref{eq:forward-mass}.
The last assertion follows from Burnside's lemma.
\end{proof}

An advantage of the forward evaluation procedure
is that the accumulated forward weights need to
be stored only for states in two consecutive
layers.
Let $W_j:=|\mathscr S_j|$ for $j=0,\ldots,n$,
and put $W_{-1}:=0$.
While processing layer $j$, the maps $L$ and
$L_{\mathrm{next}}$ contain at most $W_j$ and
$W_{j-1}$ entries, respectively.
Hence the maximum number of entries retained
simultaneously in these two maps is bounded by
\(
  \max_{0\leq j\leq n}(W_j+W_{j-1})
  \leq
  2\max_{0\leq j\leq n}W_j.
\)
In contrast, the memoization table in
Algorithm~\ref{alg:exact-jdm} may retain
completion counts from all layers, with up to
$\sum_{j=0}^n W_j$ entries.
The above bound concerns the maps of forward
weights; additional storage is required for
the initial states and the computation of
transition weights.

The asymptotic complexity bounds established in
Sections~\ref{sec:complexity} and~\ref{sec:incidence}
also apply to the forward evaluation procedure.
Indeed, the total number of counting states
is bounded by the sum of the numbers of states
reachable from the individual initial states.
Moreover, since each directed path has length
at most $n$, and the number of admissible choices
at each state is polynomial in $n$ for a fixed
degree bound or a fixed finite incidence model,
the forward weights have polynomial bit length.
Here we also use the fact that
$\sum_{\ctype\in\mathscr M}c_{\ctype}
\leq|\Gamma|\leq n!$.
Thus the forward evaluation does not increase
the asymptotic time or space bounds.

For counting problems with a large number of
states in some layers, one way to further reduce
the memory requirements is to partition the set
of candidate cycle types into disjoint subsets
$\mathscr M_1,\ldots,\mathscr M_b$
and apply the forward evaluation procedure
to each subset separately.
Let $M_i$ be the sum of the forward weights
of the terminal states satisfying the acceptance
conditions in the computation for $\mathscr M_i$,
before division by $|\Gamma|$.
By \eqref{eq:forward-mass}, we have
\[
  M_i=
  \sum_{\ctype\in\mathscr M_i}
  c_{\ctype}F(s_{\ctype}),
\]
and hence the desired count is
\[
  \frac{1}{|\Gamma|}
  \sum_{i=1}^b M_i.
\]
This approach can further reduce the number
of counting states retained simultaneously,
at the expense of processing the same counting
state more than once if it is reachable from
initial states belonging to different subsets.


Note that the sampling procedure described in
Appendix~\ref{app:sampling} requires the completion
counts $F(s)$, rather than the forward weights
$P(s)$.
For this purpose, the memoized evaluation in
Algorithm~\ref{alg:exact-jdm} is more appropriate.

\section{Computational Results}
\label{sec:computations}

In this section, we present exact enumeration
results obtained using the counting methods
developed in the preceding sections.
We first describe the computational setup
and examine the effects of the simplifications
introduced in Section~\ref{sec:evaluation}.
We then consider graphs with prescribed JDMs,
regular and bounded-degree graphs, cubic graphs
with vertex types, and properly edge-colored
graphs.
Complete tables of the enumeration values
are given in Appendix~\ref{app:numerical}.

\subsection{Computational Setup and Validation}
\label{subsec:computational-setup}

All experiments were conducted on a Linux server
with an Intel Core i7-14700 processor and
32~GiB of RAM, using one logical CPU core
at a time.
The counting procedures were implemented in Python
using arbitrary-precision integer arithmetic.
Each counting query was run in a separate process.
For the main enumeration runs, we imposed no
fixed time limit per query and used a sampled
memory threshold of 16~GiB for the worker's
control group.

Unless otherwise stated, the reported running
times are wall-clock times for the counting
procedure, excluding process startup and
subsequent validation and output.
Unless otherwise stated, each reported time is
obtained from a single run.
Memory usage is reported as peak resident set
size (RSS) in MiB, based on periodic measurements
and, where available, the process high-water mark.


To verify the correctness of the implementation,
we compared the counts for small instances with
those obtained by direct enumeration of graphs
or edge orbits, and with those obtained by the
alternative counting method described in
Appendix~\ref{app:inversion}.
In particular, for $\Delta=3,4,5,6$ and
$n=1,\ldots,7$, the counts of connected graphs
of maximum degree at most $\Delta$ agree with
those obtained from the graph atlas~\cite{NetworkXAtlas}.
For regular and bounded-degree graphs, we also
compared our counts with previously tabulated
values in the corresponding OEIS sequences~\cite{OEIS}.
The counts agree in all cases covered by these
comparisons.

To examine the effects of the simplifications
introduced in Section~\ref{sec:evaluation},
we consider the problem of counting connected
$4$-regular graphs on $28$ vertices.
We compare the original implementation based on
the counting method described in
Section~\ref{sec:fixed-counting}
with a compact implementation incorporating the
simplifications described in
Sections~\ref{subsec:compact-states}
and~\ref{subsec:efficient-transition-weights}.
The latter uses compact integer encodings of
counting states and computes transition weights
without retaining individual selections of
edge orbits.
For each implementation, we evaluate the
recurrence both by memoization as in
Algorithm~\ref{alg:exact-jdm}
and by forward evaluation as in
Algorithm~\ref{alg:layered}.
All four implementations use the same set
of candidate cycle types.

\begin{table}[!tbp]
  \centering
  \small
  \begin{tabular}{llrrr}
    \toprule
    Implementation & Evaluation
    & Time (s) & RSS (MiB) & Peak entries \\
    \midrule
    Original & Memoization & 82.826 & 651.1 & 952731 \\
    Original & Forward     & 78.484 & 218.2 & 267531 \\
    Compact  & Memoization &  4.499 & 132.6 & 952731 \\
    Compact  & Forward     &  4.238 &  69.2 & 267531 \\
    \bottomrule
  \end{tabular}
  \caption{Comparison of four implementations
  for counting connected $4$-regular graphs on
  $28$ vertices. The reported times include
  process startup and subsequent processing.
  The last column gives the maximum number of
  entries stored simultaneously in the main
  tables of counting states.}
  \label{tab:evaluation-comparison}
\end{table}

The results are shown in
Table~\ref{tab:evaluation-comparison}.
All four implementations give the same count,
$567437240683788292989$, and evaluate the same
number of counting states, namely $952731$.
For both the original and compact implementations,
the forward evaluation procedure reduces the
maximum number of simultaneously stored state
entries from $952731$ to $267531$.
This reduction is also reflected in the measured
memory usage.
The compact implementation, which combines
the simplified state representation with the
computation of transition weights described in
Section~\ref{subsec:efficient-transition-weights},
also considerably reduces the running time
in this example.

Based on these results, we use the compact
implementation together with the forward
evaluation procedure in Algorithm~\ref{alg:layered}
for the subsequent enumeration computations.
Depending on the counting problem, the histograms
are stored using compact integer encodings
or sparse representations.

\subsection{Graphs with Prescribed Joint-Degree Matrices}
\label{subsec:prescribed-jdms}

We first consider the problem of counting connected
realizations of prescribed JDMs.
To examine how the number of realizations depends
on the prescribed JDM, we consider graphs on
$4k$ vertices, with $2k$ vertices of degree two
and $2k$ vertices of degree three, where $k$
is a positive integer.
By \eqref{eq:jdm-consistency}, every JDM of such
a graph has the form
\begin{equation}\label{eq:experimental-jdm}
  J_{22}=2k-t,\qquad
  J_{23}=2t,\qquad
  J_{33}=3k-t,
\end{equation}
where $t$ is an integer satisfying $0\leq t\leq2k$,
and all other entries are zero.
We denote this JDM by $\jdm(k,t)$.
Thus, varying $t$ changes the number of edges
between the two degree classes without changing
the numbers of vertices or edges of the graph.
In particular, $N(\jdm(k,0))=0$, since no edge
joins the two degree classes.

\begin{figure}[tbp]
  \centering
  \includegraphics[width=0.85\textwidth]
    {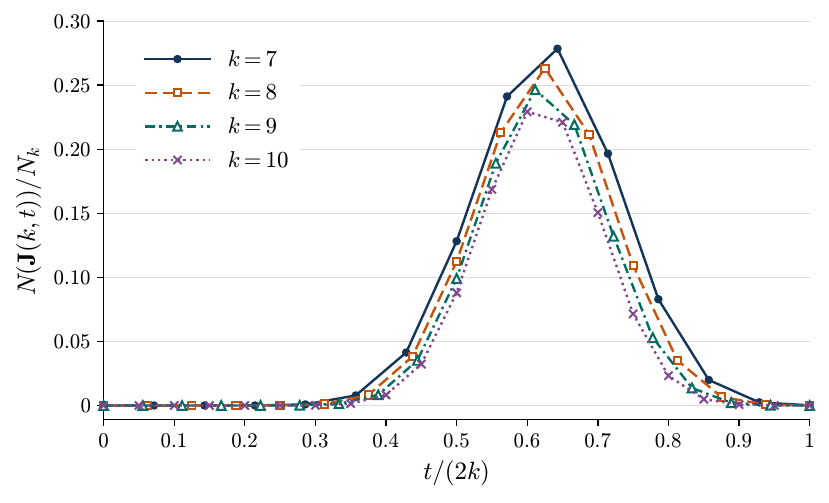}
  \caption{Distribution of the numbers of connected
  realizations of the JDMs $\jdm(k,t)$ for
  $k=7,8,9,10$, normalized by the total count
  $N_k$ for each $k$.}
  \label{fig:jdm-mixing-distribution}
\end{figure}

We determined the values of $N(\jdm(k,t))$
for $k=1,\ldots,10$ and $t=0,\ldots,2k$.
Let
\(
  N_k\coloneqq
  \sum_{t=0}^{2k}N(\jdm(k,t))
\)
denote the total number of connected unlabeled
graphs with $2k$ vertices of degree two and
$2k$ vertices of degree three.
Figure~\ref{fig:jdm-mixing-distribution} shows
the distribution of the counts for
$k=7,8,9,10$.
The horizontal axis represents the normalized
parameter $t/(2k)$, and the vertical axis
represents the proportion of isomorphism classes
realizing $\jdm(k,t)$ among all those with the
prescribed degree-class sizes.

For each of the four values of $k$ shown in
Figure~\ref{fig:jdm-mixing-distribution},
the count increases up to a maximum attained
at an intermediate value of $t$ and then
decreases.
Table~\ref{tab:jdm-distribution} gives the total
count $N_k$ and the largest count among the
individual JDMs for each $k$, together with the
running time and peak RSS required to compute
the latter.

\begin{table}[tbp]
  \centering
  \small
  \setlength{\tabcolsep}{4pt}
  \begin{tabular}{rrrrrr}
    \toprule
    $k$ & $N_k$ & $t^*$
    & $N(\jdm(k,t^*))$ & Time (s) & RSS (MiB) \\
    \midrule
    7  & 1011729992502
       & 9  & 281748828734
       & 5.478 & 76.7 \\
    8  & 288079549695808
       & 10 & 75840470747987
       & 18.814 & 185.6 \\
    9  & 94493489571320520
       & 11 & 23285790581002887
       & 60.314 & 497.6 \\
    10 & 35080613826268925704
       & 12 & 8042243671760761903
       & 172.527 & 1162.4 \\
    \bottomrule
  \end{tabular}
  \caption{Total counts and largest counts for
  the JDMs in \eqref{eq:experimental-jdm}.
  For each $k$, the parameter $t^*$ maximizes
  $N(\jdm(k,t))$.
  The running time and peak RSS correspond to
  the computation of $N(\jdm(k,t^*))$.}
  \label{tab:jdm-distribution}
\end{table}

As $k$ increases from $7$ to $10$,
the distributions in
Figure~\ref{fig:jdm-mixing-distribution}
become more concentrated.
The mean of the normalized parameter $t/(2k)$
decreases from $0.627$ to $0.619$,
while its standard deviation decreases
from $0.100$ to $0.084$.
The location of the maximum can be compared
with a simple counting model based on
edge subdivisions.
Since the graph is connected, the subgraph
induced by the vertices of degree two consists
of $t$ disjoint paths, including isolated
vertices.
By suppressing all vertices of degree two,
we obtain a connected cubic multigraph,
possibly with loops, with $2k$ vertices and
$3k$ edges, of which exactly $t$ edges were
subdivided.
For a fixed such multigraph, if its edges
are regarded as distinguishable and the
restrictions imposed by simplicity are ignored,
the number of ways of distributing $2k$
subdivision vertices among exactly $t$ edges
is
\[
  \binom{3k}{t}\binom{2k-1}{t-1}.
\]
For $k=7,8,9,10$, the values of $t$ maximizing
this expression are $9,10,11,12$, respectively,
which coincide with the maximizers of
$N(\jdm(k,t))$ in
Table~\ref{tab:jdm-distribution}.
Although this simpler counting model does not
account for automorphisms of the multigraph
or the simplicity of its subdivisions,
it provides a useful comparison with
the observed distributions.
The complete counts for $k=1,\ldots,10$ are
given in Appendix~\ref{app:numerical}.

As a second example, we consider graphs on
$4k$ vertices, with $2k$ vertices of degree
two and $2k$ vertices of degree $d$,
where $d\in\{3,4\}$.
We prescribe that no two vertices of degree
two are adjacent.
The corresponding JDM, denoted by $\jdm_d(k)$,
is given by
\begin{equation}\label{eq:experimental-jdm-independent}
  J_{22}=0,\qquad
  J_{2d}=4k,\qquad
  J_{dd}=(d-2)k,
\end{equation}
with all other entries zero.
In particular, when $d=3$, we have
$\jdm_3(k)=\jdm(k,2k)$.
Table~\ref{tab:jdm-independent-class} presents
selected counts for this family.
For $d=3$, we obtained the counts up to $k=17$,
corresponding to graphs on $68$ vertices.
For $d=4$, we obtained the counts up to $k=9$,
corresponding to graphs on $36$ vertices.

\begin{table}[tbp]
  \centering
  \small
  \setlength{\tabcolsep}{5pt}
  \begin{tabular}{rrrrrr}
    \toprule
    $d$ & $k$ & $n$
    & $N(\jdm_d(k))$ & Time (s) & RSS (MiB) \\
    \midrule
    3 & 10 & 40
      & 51669868673622
      & 18.595 & 162.6 \\
    3 & 14 & 56
      & 7875356948265117293636
      & 490.267 & 2406.8 \\
    3 & 17 & 68
      & 24933408219472463192060114851
      & 4020.979 & 14246.5 \\
    \addlinespace
    4 & 7 & 28
      & 37804290477962
      & 37.762 & 363.7 \\
    4 & 8 & 32
      & 53691517535693428
      & 191.664 & 1399.3 \\
    4 & 9 & 36
      & 99202954146259372945
      & 849.833 & 5037.2 \\
    \bottomrule
  \end{tabular}
  \caption{Selected counts of connected
  realizations of the JDMs in
  \eqref{eq:experimental-jdm-independent},
  where the vertices of degree two form an
  independent set.}
  \label{tab:jdm-independent-class}
\end{table}

The computations for the next values of $k$,
namely $k=18$ for $d=3$ and $k=10$ for $d=4$,
were terminated when the memory threshold
described in Section~\ref{subsec:computational-setup}
was reached.
The complete enumeration values obtained for
both families are listed in
Appendix~\ref{app:numerical}.

\subsection{Regular and Bounded-Degree Graphs}
\label{subsec:regular-bounded-degree}

We next consider regular graphs and graphs
of bounded degree.
Let $R_d(n)$ denote the number of connected
unlabeled $d$-regular simple graphs on $n$
vertices.
The counting problem for $d$-regular graphs
is a special case of the counting problem
with a prescribed JDM, in which the only
nonzero entry is $J_{dd}=dn/2$.
We computed $R_d(n)$ for $d=3,4,5,6,7$
and successive orders $n$ satisfying
$n\geq d+1$ and $dn\equiv0\pmod{2}$.
Table~\ref{tab:regular-results} presents
the counts at the largest orders for which
the computations were completed.

\begin{table}[tbp]
  \centering
  \small
  \setlength{\tabcolsep}{4pt}
  \begin{tabular}{rrrrr}
    \toprule
    $d$ & $n$ & $R_d(n)$
    & Time (s) & RSS (MiB) \\
    \midrule
    3 & 82
      & 292299809726264631977587041748166775174684328531475113
      & 3159.405 & 14790.2 \\
    4 & 50
      & 4567863812490955416720841969219753968607349955976192
      & 2119.403 & 11256.7 \\
    4 & 51
      & 152556958807091391617335751728584931970607218791861386
      & 16651.651 & 6170.9 \\
    5 & 40
      & 106405454928050445059011204014841682250367281262789109
      & 2055.519 & 11014.7 \\
    6 & 35
      & 2134652195009699437399984787132426073998168469736978886
      & 2848.264 & 11651.7 \\
    7 & 30
      & 16732166580403230235505768505862748678155881461882
      & 1473.685 & 5441.0 \\
    \bottomrule
  \end{tabular}
\caption{Counts of connected regular graphs
at the largest orders completed by processing
all candidate cycle types together, together
with the additional count for $d=4$ and $n=51$
obtained using batches of at most $256$ types.}
  \label{tab:regular-results}
\end{table}

For $d=3,4,5,6,7$, our counts agree with
the corresponding reference values available
to us from the OEIS sequences A002851,
A006820, A006821, A006822, and
A014377~\cite{OEIS}, respectively.
For $d=4$, our counts also agree with the
connected counts reported by Cheng and
Xu~\cite{ChengXu2026} for $29\leq n\leq50$.
Our counts extend the reference tabulations
from orders $40$, $50$, $28$, $24$, and $24$
to orders $82$, $51$, $40$, $35$, and $30$,
respectively.

For $d=4$ and $n=50$, the Burnside sum in
the method of Cheng and Xu~\cite{ChengXu2026}
ranges over all $204226$ partitions of $50$,
whereas our method considers only $21131$
candidate cycle types.
When all candidate cycle types were processed
together, the computations reached the memory
threshold at orders $84$, $51$, $42$, $36$,
and $32$ for $d=3,4,5,6,7$, respectively.
For $4$-regular graphs on $51$ vertices, we
also applied the batching procedure described
in Section~\ref{subsec:layered-evaluation}.
We partitioned the $23533$ candidate cycle
types into $92$ subsets, each containing at
most $256$ types.
While the computation processing all candidate
cycle types together was terminated with a peak
RSS of $16478.5$~MiB, the computation using
batches was completed with a peak RSS of
$6170.9$~MiB.
The latter took approximately $4.63$ hours,
including the recording of intermediate
batch results.
This example illustrates how partitioning
the candidate cycle types allows us to complete
a computation that would otherwise exceed
the available memory budget.

We now consider the number $C_\Delta(n)$ of
connected unlabeled graphs on $n$ vertices
with maximum degree at most $\Delta$, as
defined in
Section~\ref{subsec:bounded-degree-counting}.
Rather than summing the counts over all
possible JDMs, we use the direct counting
method described in that subsection.
We computed $C_\Delta(n)$ for
$\Delta=3,4,5,6$ and successive positive
integers $n$.

\begin{table}[tbp]
  \centering
  \small
  \setlength{\tabcolsep}{4pt}
  \begin{tabular}{rrrrr}
    \toprule
    $\Delta$ & $n$ & $C_\Delta(n)$
    & Time (s) & RSS (MiB) \\
    \midrule
    3 & 69
      & 2708726491719781737678694028290425599867909771379
      & 5272.554 & 13680.6 \\
    4 & 44
      & 8831518110131003184937805511503734467364266943468
      & 6196.497 & 11490.5 \\
    5 & 35
      & 38269284317987076554513369897071815739487957091054
      & 8743.900 & 11043.3 \\
    6 & 30
      & 14423009130851511338373240581071931713568565167198
      & 12005.440 & 10108.1 \\
    \bottomrule
  \end{tabular}
  \caption{Counts of connected graphs of bounded
  degree at the largest completed orders for
  each degree bound $\Delta$.}
  \label{tab:bounded-degree-results}
\end{table}

The counts at the largest completed orders
are given in
Table~\ref{tab:bounded-degree-results}.
For $\Delta=3,4,5$, our counts agree with
the reference values from the OEIS sequences
A243393, A121941, and A303032~\cite{OEIS},
respectively.
Our counts extend the reference tabulations
from orders $28$, $24$, and $22$
to orders $69$, $44$, and $35$, respectively.
For $\Delta=3,4,5,6$, the computations at the
next orders, namely $70$, $45$, $36$, and $31$,
respectively, were terminated when the
memory threshold was reached.

\begin{figure}[tbp]
  \centering
  \includegraphics[width=0.85\textwidth]
    {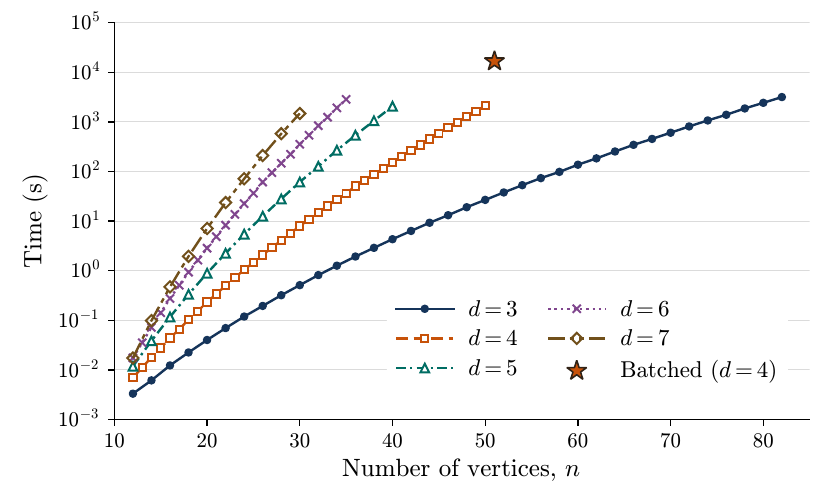}
  \caption{Running times for counting connected
  $d$-regular graphs.
  The separate marker at $n=51$ represents
  the computation of $R_4(51)$ using batches
  of candidate cycle types.}
  \label{fig:regular-times}
\end{figure}

\begin{figure}[tbp]
  \centering
  \includegraphics[width=0.85\textwidth]
    {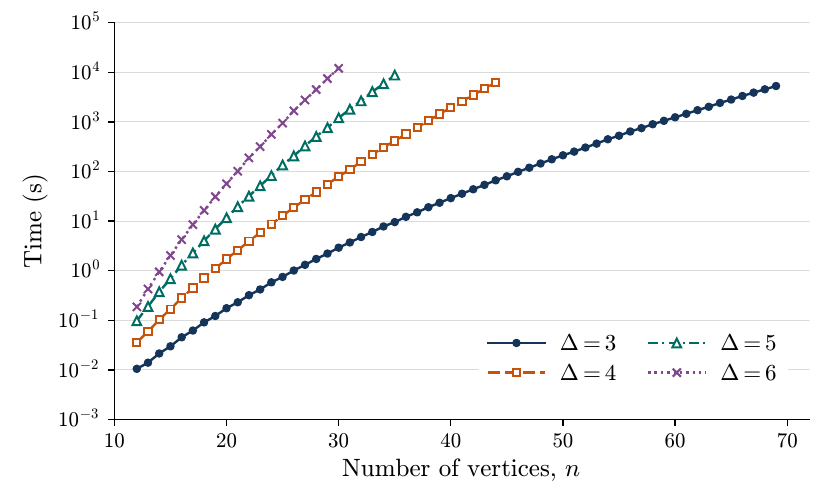}
  \caption{Running times for counting connected
  graphs of maximum degree at most $\Delta$.}
  \label{fig:bounded-degree-times}
\end{figure}

Figures~\ref{fig:regular-times}
and~\ref{fig:bounded-degree-times}
show the running times for completed
computations with $n\geq12$.
For both counting problems, the running times
generally increase with the degree parameter
at a fixed order.
This increase is not solely due to the number
of candidate cycle types.
For example, when $n=30$, the numbers of
candidate cycle types for $5$-regular and
$6$-regular graphs are $3287$ and $3293$,
respectively, whereas the numbers of counting
states visited during the forward evaluation
are $10268776$ and $42922616$.
Thus, despite the nearly equal numbers of
candidate cycle types, the latter computation
visits more than four times as many counting
states.
This difference reflects the importance of
the state space associated with the remaining
degree requirements, in addition to the
restrictions on automorphism cycle lengths.

The computational cost also depends on
whether the degrees of the vertices are
prescribed.
For fixed $d$ and $n$ satisfying
$n\geq d+1$ and $dn\equiv0\pmod{2}$,
the computations of $R_d(n)$ and $C_d(n)$
use the same set of candidate cycle types.
However, when computing $R_d(n)$, the residual
degree of a source cycle must be exhausted
at each transition, whereas when computing
$C_d(n)$, the resulting degree may be any
integer not exceeding $d$.
For example, the computations of $R_4(40)$
and $C_4(40)$ both start from $6267$
candidate cycle types, but visit $30084117$
and $122136147$ counting states,
respectively.
Their running times are $152.257$ and
$1939.412$ seconds, respectively.
The greater flexibility in the admissible
choices for graphs of bounded degree is
therefore accompanied by a substantially
larger counting state space in this example.

The complete enumeration values for regular
graphs and graphs of bounded degree are
given in Appendix~\ref{app:numerical}.

\subsection{Cubic Graphs with Vertex Types}
\label{subsec:typed-cubic-graphs}

As an application of the counting method
developed in
Section~\ref{subsec:local-incidence-constraints},
we consider cubic graphs with $m$ vertices
of type $A$ and $m$ vertices of type $B$,
where the two types are distinguished
under isomorphism.
Let $H_m(j)$ denote the number of connected
graphs of this form with exactly $j$ edges
joining vertices of different types, counted
up to type-preserving isomorphism.
Let $T_m$ denote the corresponding count
without prescribing $j$.
Since every vertex has degree three, the number
of edges within each type is $(3m-j)/2$.
Hence, for even $m$, we have $H_m(j)=0$
whenever $j$ is odd.
Moreover, $H_m(0)=0$ by connectedness.

We computed $H_m(j)$ for $m=4,6,8,10$
and $j=0,\ldots,3m$, as well as the
corresponding unrestricted counts $T_m$.
Table~\ref{tab:typed-cubic-results}
presents the total counts and the largest
counts among the individual values of $j$.
For each $m$, the separately computed value
of $T_m$ agrees with the sum
$\sum_{j=0}^{3m}H_m(j)$ and with the
corresponding values in the OEIS sequences
A321304 and A361406~\cite{OEIS}.

\begin{table}[tbp]
  \centering
  \small
  \setlength{\tabcolsep}{5pt}
  \begin{tabular}{rrrrrr}
    \toprule
    $m$ & $T_m$ & $j^*$ & $H_m(j^*)$
    & Time (s) & RSS (MiB) \\
    \midrule
    4  & 63
       & 6  & 25
       & 0.004 & 28.4 \\
    6  & 27336
       & 10 & 10402
       & 0.121 & 31.1 \\
    8  & 34455134
       & 12 & 10833138
       & 2.490 & 59.3 \\
    10 & 80016369538
       & 16 & 23651185000
       & 34.499 & 346.7 \\
    \bottomrule
  \end{tabular}
  \caption{Counts of connected cubic graphs
  with $m$ vertices of each of two distinguished
  types.
  For each $m$, the parameter $j^*$ maximizes
  $H_m(j)$.
  The running time and peak RSS correspond
  to the computation of $T_m$.}
  \label{tab:typed-cubic-results}
\end{table}

The values of $j$ maximizing $H_m(j)$
are close to $3m/2$, corresponding to
approximately half of the edges joining
vertices of different types.
For comparison, consider any fixed cubic
graph on $2m$ vertices and assign type $A$
to a uniformly chosen set of $m$ vertices
and type $B$ to the remaining vertices.
Since the endpoints of each edge receive
different types with probability $m/(2m-1)$,
this is also the expected proportion of edges
joining vertices of different types.
For $m=4,6,8,10$, the mean values of
$j/(3m)$ under the distributions
$H_m(j)/T_m$ are approximately
$0.569$, $0.543$, $0.532$, and $0.526$,
respectively, which are close to the
corresponding expected proportions.

We also observe that prescribing the number
of edges between the two types can increase
the computational cost, despite reducing
the number of graphs being counted.
For example, the computation of $T_{10}$
visits $4407182$ counting states and takes
$34.499$ seconds, whereas the computation
of $H_{10}(16)$ visits $9605306$ counting
states and takes $97.601$ seconds.
Both computations use the same set of
$904$ candidate cycle types.
When $j$ is prescribed, we also retain
the remaining budget for edges between
the two types in the counting state.
Consequently, states that could be combined
in the computation of $T_m$ may need to be
distinguished in the computation of $H_m(j)$.

The complete enumeration values are given
in Appendix~\ref{app:numerical}.

\subsection{Properly Edge-Colored Graphs}
\label{subsec:colored-enumeration}

Finally, we consider the counting problems for
properly edge-colored graphs described in
Section~\ref{subsec:proper-edge-colored-graphs}.
Let $P_q(n)$ denote the number of connected
simple graphs on $n$ vertices properly
edge-colored from a fixed palette of $q$
distinguished colors, counted up to
color-preserving isomorphism.
Let $P_q^{\mathrm{full}}(n)$ denote the
corresponding count when each color occurs
exactly once at every vertex.
In particular, the latter counts properly
edge-colored $q$-regular graphs.
We computed $P_3(n)$ for $n=1,\ldots,63$
and $P_3^{\mathrm{full}}(n)$ for
$n=2,4,\ldots,86$.
Table~\ref{tab:proper-colored-results}
presents selected enumeration values,
together with the running times and peak RSS.
Even at the largest orders considered,
the peak RSS remains below $60$~MiB
for both counting problems.

\begin{table}[tbp]
  \centering
  \small
  \setlength{\tabcolsep}{3pt}
  \begin{tabular}{lrrrr}
    \toprule
    Model & $n$ & Count & Time (s) & RSS (MiB) \\
    \midrule
    $P_3$ & 40
      & 128794367671448746150281850385
      & 1.397 & 33.3 \\
    $P_3$ & 60
      & 654408002432158551262186227102584360557221943294
      & 9.256 & 50.9 \\
    $P_3$ & 63
      & 543914577941137373318005246777092991367291560219758
      & 9.875 & 53.0 \\
    \addlinespace
    $P_3^{\mathrm{full}}$ & 40
      & 8496823332623668602998
      & 0.215 & 30.2 \\
    $P_3^{\mathrm{full}}$ & 60
      & 646313399838162328107185465324108925148
      & 1.357 & 34.0 \\
    $P_3^{\mathrm{full}}$ & 86
      & 852319791026764967860195185162683040875426896177700957251184011
      & 6.887 & 41.3 \\
    \bottomrule
  \end{tabular}
  \caption{Selected counts of connected simple
  graphs properly edge-colored with three
  distinguished colors.}
  \label{tab:proper-colored-results}
\end{table}

By Corollary~\ref{cor:proper-polynomial},
all cycles of a color-preserving automorphism
of a connected properly edge-colored graph
have the same length.
Consequently, the number of candidate cycle
types for either counting problem is equal
to the number of positive divisors of $n$.
For example, when $n=60$, there are only
$12$ candidate cycle types for properly
edge-colored graphs, compared with $31233$
for ordinary cubic graphs.
The computations of $P_3^{\mathrm{full}}(60)$
and $R_3(60)$ take $1.357$ and $136.933$
seconds, respectively, even though the former
count is considerably larger.

The computations of $P_3(n)$ and
$P_3^{\mathrm{full}}(n)$ use the same set
of candidate cycle types but differ in
their allowed incidence profiles.
For $P_3(n)$, a source cycle may be processed
without using all three colors, whereas for
$P_3^{\mathrm{full}}(n)$, every color must
occur exactly once at each vertex of the
source cycle.
At $n=60$, the respective computations visit
$934574$ and $141983$ counting states.
Thus, in addition to the restrictions on
automorphism cycle lengths, the more
restrictive incidence requirements of the
latter counting problem reduce the number
of states visited in this example.

The complete enumeration values for both
counting problems are given in
Appendix~\ref{app:numerical}.

\section{Conclusion}\label{sec:conclusion}

In this paper, we considered the problem of
counting connected simple graphs with a
prescribed JDM up to isomorphism and developed
an exact algorithm for this problem.
For every fixed bound on the maximum degree,
the algorithm requires quasipolynomial time
and space in the number of vertices.
This complexity bound is obtained by combining
restrictions on automorphism cycle lengths with
a counting recurrence that incorporates
connectedness directly.
We also determined the leading asymptotic
term for the logarithm of the maximum number
of distinct ordinary cycle types realized
by the automorphisms of a single bounded-degree
tree.
This shows that the worst-case running-time
bound for our algorithm based on explicit
enumeration of cycle types is asymptotically
tight in the order of the exponent.

We then extended the counting method to graphs
with vertex types, edge colors, and local incidence
constraints, and obtained polynomial-time counting
algorithms for particular classes, including
connected properly edge-colored simple graphs
with a fixed set of colors.
The counting recurrence also enables exact
uniform sampling of isomorphism classes in
expected polynomial time per sample after
quasipolynomial preprocessing, assuming random
access to the stored data.
By developing a more memory-efficient evaluation
procedure, we obtained exact enumeration
results for various families of graphs with
prescribed structural constraints.

Several directions for future research remain.
One is to investigate whether the complexity
bound can be improved without explicitly
enumerating the contributing cycle types.
Another is to extend the counting method to
additional structural constraints, such as
constraints on girth or the numbers of short
cycles.
It would also be interesting to study the
asymptotic behavior of the number of connected
realizations of prescribed JDMs and to characterize
the JDMs that maximize this number for a given
degree sequence.

\appendix
\section{Proof of Theorem~\ref{thm:tree-asymptotic}}
\label{app:trees}

In this appendix, we give the proof of
Theorem~\ref{thm:tree-asymptotic}.
We first estimate the number of $(\Delta-1)$-smooth
integers not exceeding a given bound and use this
estimate to derive an upper bound on the number
of partitions into such integers.

The problem of counting partitions into smooth
integers is closely related to the classical
problem of counting partitions into powers of
a fixed integer, studied by
Mahler~\cite[Section~5]{Mahler1940}.
We refer to de Bruijn~\cite{DeBruijn1948}
and Pennington~\cite{Pennington1953}
for more precise asymptotic estimates,
and to Parameswaran~\cite{Parameswaran1961}
and Geluk~\cite{Geluk1981} for more general
results on partitions into sparse sets of
allowed parts.

Throughout this appendix, we fix $\Delta\geq3$.
Recall from Section~\ref{sec:cycle-types} that
$P_\Delta$ is the set of primes not exceeding
$\Delta-1$ and $\mathcal S_\Delta$ is the set of
positive integers whose prime divisors all belong
to $P_\Delta$.
For brevity, we write $P\coloneqq P_\Delta$
and put $k\coloneqq |P|=\pi(\Delta-1)$.
Let $A_P(x)$ denote the number of elements of
$\mathcal S_\Delta$ not exceeding $x$, and let
$b_P(m)$ denote the number of integer partitions
of $m$ into parts belonging to $\mathcal S_\Delta$,
with $b_P(0)\coloneqq1$.
We also set
\[
 c_P\coloneqq
 \frac{1}{(k+1)!\prod_{p\in P}\log p}
\]
for convenience.
The following lemma gives the estimates needed
to establish the upper and lower bounds on
$M_\Delta(n)$.

\begin{lemma}\label{lem:smooth-partitions}
For $t\geq0$, we have
\begin{equation}\label{eq:smooth-lattice}
 A_P(e^t)
 =\frac{t^k}{k!\prod_{p\in P}\log p}
  +O_P((1+t)^{k-1}).
\end{equation}
Moreover, for $x\geq1$, we have
\begin{equation}\label{eq:smooth-log-sum}
 \sum_{\substack{a\in\mathcal S_\Delta\\a\leq x}}
 \log\frac{x}{a}
 =c_P(\log x)^{k+1}
  +O_P((1+\log x)^k),
\end{equation}
and for every positive integer $m$,
\begin{equation}\label{eq:smooth-partition-bound}
 \log b_P(m)
 \leq c_P(\log m)^{k+1}
      +O_P((1+\log m)^k).
\end{equation}
\end{lemma}

\begin{proof}
Every integer $a\in\mathcal S_\Delta$ can be
written uniquely as
\[
 a=\prod_{p\in P}p^{e_p},
\]
where each $e_p$ is a nonnegative integer.
Since $a\leq e^t$ if and only if
$\sum_{p\in P}e_p\log p\leq t$,
$A_P(e^t)$ is the number of integer points
in the simplex
\[
 D_t\coloneqq
 \left\{
 (y_p)_{p\in P}\in\mathbb R_{\geq0}^k:
 \sum_{p\in P}y_p\log p\leq t
 \right\}.
\]
For each integer point $\boldsymbol e$ in $D_t$,
consider the unit cube $\boldsymbol e+[0,1)^k$.
These cubes are pairwise disjoint, and their union
contains $D_t$ and is contained in
$D_{t+\sum_{p\in P}\log p}$.
Hence
\[
 \operatorname{vol}(D_t)
 \leq A_P(e^t)
 \leq
 \operatorname{vol}
 \left(D_{t+\sum_{p\in P}\log p}\right).
\]
The volume of $D_t$ is
\[
 \operatorname{vol}(D_t)
 =\frac{t^k}{k!\prod_{p\in P}\log p}.
\]
Putting $c\coloneqq\sum_{p\in P}\log p$,
we obtain
\[
 \operatorname{vol}(D_{t+c})-\operatorname{vol}(D_t)
 =\frac{(t+c)^k-t^k}{k!\prod_{p\in P}\log p}
 \leq\frac{kc(t+c)^{k-1}}{k!\prod_{p\in P}\log p}
 =O_P((1+t)^{k-1}).
\]
This proves \eqref{eq:smooth-lattice}.

Next, by \eqref{eq:smooth-lattice}, we have
\begin{align*}
 \sum_{\substack{a\in\mathcal S_\Delta\\a\leq x}}
 \log\frac{x}{a}
 &=\sum_{\substack{a\in\mathcal S_\Delta\\a\leq x}}
   \int_{\log a}^{\log x}dt
 =\int_0^{\log x}
   \sum_{\substack{a\in\mathcal S_\Delta\\a\leq e^t}}
   1\,dt
 =\int_0^{\log x}A_P(e^t)\,dt\\
 &=c_P(\log x)^{k+1}
   +O_P((1+\log x)^k).
\end{align*}
This proves \eqref{eq:smooth-log-sum}.

Finally, consider a partition of a positive
integer $m$ into parts in $\mathcal S_\Delta$.
For each $a\in\mathcal S_\Delta$ with $a\leq m$,
the multiplicity of the part $a$ is an integer
between zero and $\lfloor m/a\rfloor$.
Since a partition is determined by these
multiplicities, we have
\[
 b_P(m)
 \leq
 \prod_{\substack{a\in\mathcal S_\Delta\\a\leq m}}
 \left(1+\left\lfloor\frac{m}{a}\right\rfloor\right).
\]
Since $1+\lfloor m/a\rfloor\leq 2m/a$ for $a\leq m$,
by \eqref{eq:smooth-log-sum} we obtain
\begin{align*}
 \log b_P(m)
 &\leq
 \sum_{\substack{a\in\mathcal S_\Delta\\a\leq m}}
 \log\left(1+\left\lfloor\frac{m}{a}\right\rfloor\right)\\
 &\leq
 \sum_{\substack{a\in\mathcal S_\Delta\\a\leq m}}
 \log\frac{m}{a}+A_P(m)\log2\\
 &=c_P(\log m)^{k+1}
   +O_P((1+\log m)^k)+A_P(m)\log2.
\end{align*}
By \eqref{eq:smooth-lattice} with $t=\log m$,
we have $A_P(m)=O_P((1+\log m)^k)$.
Hence
\[
 \log b_P(m)
 \leq c_P(\log m)^{k+1}
      +O_P((1+\log m)^k),
\]
which proves \eqref{eq:smooth-partition-bound}.
\end{proof}

We now use these estimates to prove
Theorem~\ref{thm:tree-asymptotic}.

\begin{proof}[Proof of Theorem~\ref{thm:tree-asymptotic}]
We first prove the upper bound.
Let $T$ be a tree on $n$ vertices with
$\Delta(T)\leq\Delta$, and let $\sigma$ be an
automorphism of $T$ of order $L$.
Recall that the center of a tree consists of either
a single vertex or two adjacent vertices~\cite[Theorem~4.2]{Harary1969}.
Since automorphisms preserve distances between
vertices, the center is preserved by every
automorphism of the tree.
Thus $\sigma$ has a cycle of length one or two.
By Proposition~\ref{prop:prime-span}, for every
prime $p>\Delta$, all cycle lengths $a$ of $\sigma$
satisfy $v_p(a)=v_p(L)$.
Since $\Delta\geq3$ and $\sigma$ has a cycle
of length one or two, we have $v_p(L)=0$
for every prime $p>\Delta$.
Consequently, if $\Delta$ is a composite number, every
cycle length of $\sigma$ belongs to
$\mathcal S_\Delta$.
The same holds if $\Delta$ is a prime that
does not divide $L$.
In either case, the ordinary cycle type of
$\sigma$ is a partition of $n$ into parts
in $\mathcal S_\Delta$.

Suppose now that $\Delta=p$ is prime and
$p\mid L$.
Let $\rho\coloneqq\sigma^{L/p}$, which has order $p$.
If the center of $T$ consisted of two adjacent
vertices, then $\rho$ would fix both of them,
since $p$ is odd.
This contradicts Lemma~\ref{lem:prime-stabilizers}(i).
Hence the center consists of a single vertex,
which is fixed by $\sigma$.
Proposition~\ref{prop:prime-span} thus gives
\(
 v_p(L)-1\leq v_p(1)=0.
\)
As $p\mid L$, we have $v_p(L)\geq1$,
and hence $v_p(L)=1$.

Moreover, the center is the only vertex
fixed by $\rho$.
Indeed, if $\rho$ fixed another vertex, it would
fix every vertex on the unique path from
that vertex to the center.
In particular, it would fix both endpoints
of an edge, again contradicting
Lemma~\ref{lem:prime-stabilizers}(i).

Now suppose that a cycle of $\sigma$ of length
$a$ satisfies $p\nmid a$.
Since $a\mid L$ and $v_p(L)=1$, we have
$a\mid L/p$.
Thus every vertex of this cycle is fixed
by $\rho$.
Since the center is the only vertex fixed by
$\rho$, every cycle of $\sigma$ other than
the one containing the center has length
divisible by $p$.
Moreover, since $v_p(L)=1$ and $L$ has no
prime divisor greater than $\Delta=p$,
the length of each such cycle is of the form
$pu$ for some $u\in\mathcal S_\Delta$.
Consequently, the ordinary cycle type of $\sigma$
consists of exactly one part of size one and
parts of the form $pu$ with $u\in\mathcal S_\Delta$.

We now bound $|\mathcal T(T)|$.
There are at most $b_P(n)$ ordinary cycle types
in $\mathcal T(T)$ with all parts in
$\mathcal S_\Delta$.
If $\Delta$ is composite, these are the only
possible types.
If $\Delta=p$ is prime, the remaining types
can occur only when $p\mid n-1$.
In this case, removing the part of size one
and dividing each remaining part by $p$ gives
a partition of $(n-1)/p$ into parts in
$\mathcal S_\Delta$.
Since this partition uniquely determines the
original ordinary cycle type, there are at most
$b_P((n-1)/p)$ such types.
Since $b_P(m)$ is nondecreasing in $m$,
in either case we have
\[
 |\mathcal T(T)|\leq 2b_P(n).
\]
By the definition of $M_\Delta(n)$ and
\eqref{eq:smooth-partition-bound}, we obtain
\[
 \log M_\Delta(n)
 \leq\log(2b_P(n))
 \leq c_P(\log n)^{k+1}
      +O_\Delta((\log n)^k).
\]

We next prove the lower bound by constructing
a tree whose automorphisms realize many distinct
ordinary cycle types.
For each $a\in\mathcal S_\Delta$ with $a\geq2$,
we first construct a rooted tree $U_a$ with
fewer than $2a$ vertices and an automorphism
$\theta_a$ fixing its root, such that $\theta_a$
has exactly one cycle of length $a$ and no
cycle of greater length.

Choose a prime factorization
$a=p_1p_2\cdots p_\ell$, where $p_j\in P$
for $1\leq j\leq\ell$, and put
\[
 a_0\coloneqq1,\qquad
 a_j\coloneqq\prod_{i=1}^j p_i
 \quad (1\leq j\leq\ell).
\]
We construct $U_a$ with $\ell+1$ levels,
where the vertices at level $j$ form a copy of
$\Z/a_j\Z$ for $0\leq j\leq\ell$.
The unique vertex at level zero is the root.
For $1\leq j\leq\ell$, we join each vertex
$x$ at level $j$ to the vertex at level $j-1$
given by the residue of $x$ modulo $a_{j-1}$.
Since every vertex other than the root has
exactly one parent, and following the parents
leads to the root, the resulting graph is a tree.

Let $\theta_a$ be the permutation of $V(U_a)$
that maps each vertex $x$ at level $j$ to
$x+1$ modulo $a_j$.
Since $a_{j-1}$ divides $a_j$, this permutation
preserves the parent relation between consecutive
levels.
It is therefore an automorphism of $U_a$ fixing
the root.
Moreover, its restriction to level $j$ consists
of a single cycle of length $a_j$.
Since $a_0<a_1<\cdots<a_\ell=a$,
$\theta_a$ has exactly one cycle of length $a$
and no cycle of greater length.

As each vertex at level $j<\ell$ has exactly
$p_{j+1}\leq\Delta-1$ children, we have
$\Delta(U_a)\leq\Delta$, and the degree of
the root is at most $\Delta-1$.
Thus we can join the root to a vertex outside
$U_a$ by one edge without increasing the degree
of the root beyond $\Delta$.
Moreover, since $p_j\geq2$ for every $j$,
we have $a_j\leq a/2^{\ell-j}$ and hence
\begin{equation}\label{eq:tree-gadget-size}
 |V(U_a)|=\sum_{j=0}^{\ell}a_j<2a.
\end{equation}
For $\Delta\geq4$,
Figure~\ref{fig:tree-gadget} shows the rooted tree
$U_{12}$ obtained from the factorization
$12=2\cdot2\cdot3$.

\begin{figure}[tbp]
\centering
\begin{tikzpicture}[graph edge,font=\small,
  residue/.style={circle,draw,fill=white,minimum size=5mm,inner sep=0pt}]
\coordinate (root) at (5.5,3.3);
\coordinate (a0) at (2.5,2.2); \coordinate (a1) at (8.5,2.2);
\foreach \j/\x in {0/1,2/4,1/7,3/10}{\coordinate (b\j) at (\x,1.1);}
\draw (root)--(a0) (root)--(a1) (a0)--(b0) (a0)--(b2) (a1)--(b1) (a1)--(b3);
\foreach \j/\x in {0/1,2/4,1/7,3/10}{
 \foreach \r/\dx in {0/-.8,1/0,2/.8}{
  \pgfmathtruncatemacro{\lab}{\j+4*\r}
  \draw (b\j)--({\x+\dx},0);
  \node[residue] at ({\x+\dx},0) {$\lab$};
 }
 \node[residue] at (b\j) {$\j$};
}
\node[residue] at (root) {$0$};
\node[residue] at (a0) {$0$}; \node[residue] at (a1) {$1$};
\node[anchor=east,align=right] at (-.5,3.3)
  {Level $0$, $\Z/1\Z$};
\node[anchor=east,align=right] at (-.5,2.2)
  {Level $1$, $\Z/2\Z$};
\node[anchor=east,align=right] at (-.5,1.1)
  {Level $2$, $\Z/4\Z$};
\node[anchor=east,align=right] at (-.5,0)
  {Level $3$, $\Z/12\Z$};
\end{tikzpicture}
\caption{The rooted tree $U_{12}$ corresponding to
the factorization $12=2\cdot2\cdot3$.}
\label{fig:tree-gadget}
\end{figure}
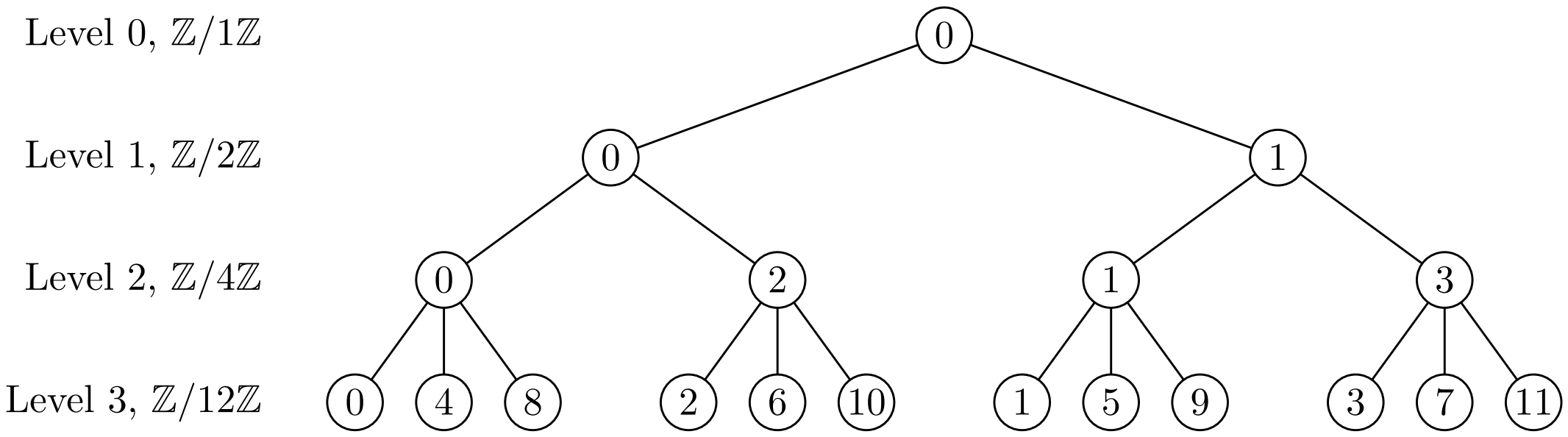

We now construct a tree $T_n$ on exactly $n$
vertices by attaching copies of these rooted
trees to a path.
For sufficiently large $n$, put
\[
 Y\coloneqq\frac{n}{16A_P(n)},\qquad
 S\coloneqq\{a\in\mathcal S_\Delta:2\leq a\leq Y\}.
\]
By \eqref{eq:smooth-lattice}, we have
$Y\to\infty$ as $n\to\infty$.
For each $a\in S$, take
$H_a\coloneqq\lfloor 2Y/a\rfloor$
disjoint copies of $U_a$.
By \eqref{eq:tree-gadget-size}, the total number
of vertices in these copies satisfies
\[
 \sum_{a\in S}H_a|V(U_a)|
 \leq\sum_{a\in S}2aH_a
 \leq 4Y|S|
 \leq 4YA_P(Y)
 \leq 4YA_P(n)
 =\frac{n}{4}.
\]

Since each copy contains at least three vertices,
the total number of copies is at most $n/12$.
Take a path on
$n-\sum_{a\in S}H_a|V(U_a)|$ vertices
and join the root of each copy to a distinct
vertex of the path.
This is possible since the path has at least
$3n/4$ vertices.
The resulting graph $T_n$ is a tree on exactly
$n$ vertices.
Each vertex of the path has degree at most three,
and each attached root has degree at most $\Delta$.
Thus $\Delta(T_n)\leq\max\{3,\Delta\}=\Delta$.

To count the ordinary cycle types realized by
the automorphisms of $T_n$, fix an ordering
of the $H_a$ copies of $U_a$ for each $a\in S$.
For each integer vector
$\boldsymbol h=(h_a)_{a\in S}$ satisfying
$0\leq h_a\leq H_a$, let $\sigma_{\boldsymbol h}$
be the permutation of $V(T_n)$ obtained by
applying $\theta_a$ to the first $h_a$ copies
of $U_a$ for every $a\in S$ and fixing all
remaining vertices.
Since $\theta_a$ fixes the root of $U_a$,
$\sigma_{\boldsymbol h}$ is an automorphism
of $T_n$.

We show that distinct vectors $\boldsymbol h$
give distinct ordinary cycle types.
Let $\boldsymbol h$ and $\boldsymbol h'$ be two
distinct vectors, and let $a$ be the largest
element of $S$ for which $h_a\neq h'_a$.
For every $b\in S$ with $b>a$, we have
$h_b=h'_b$, so the copies of $U_b$ contribute
the same number of cycles of length $a$ to
both permutations.
On the other hand, no copy of $U_b$ with $b<a$
can contribute a cycle of length $a$, since
$\theta_b$ has no cycle of length greater than $b$.
The vertices of the path are fixed by both
permutations.
Thus the numbers of cycles of length $a$
in $\sigma_{\boldsymbol h}$ and
$\sigma_{\boldsymbol h'}$ differ by
$h_a-h'_a\neq0$.
Hence their ordinary cycle types are distinct.

Since there are $H_a+1$ possible values of $h_a$
for each $a\in S$, we obtain
\[
 M_\Delta(n)
 \geq|\mathcal T(T_n)|
 \geq\prod_{a\in S}(H_a+1).
\]
Using $H_a+1\geq 2Y/a\geq Y/a$ and
taking logarithms, we have
\begin{align*}
 \log M_\Delta(n)
 &\geq\sum_{a\in S}\log(H_a+1)
 \geq\sum_{a\in S}\log\frac{Y}{a}\\
 &=\sum_{\substack{a\in\mathcal S_\Delta\\a\leq Y}}
   \log\frac{Y}{a}-\log Y.
\end{align*}
By \eqref{eq:smooth-log-sum}, we obtain
\[
 \log M_\Delta(n)
 \geq c_P(\log Y)^{k+1}
      -O_P((1+\log Y)^k).
\]

Finally, by \eqref{eq:smooth-lattice}, we have
$A_P(n)=O_P((1+\log n)^k)$.
Hence
\[
 \log Y
 =\log n-\log(16A_P(n))
 =\log n-O_P(\log\log n).
\]
Consequently,
\[
 (\log Y)^{k+1}
 =(\log n)^{k+1}
  +O_P((\log n)^k\log\log n),
\]
and we obtain the lower bound
\[
 \log M_\Delta(n)
 \geq c_P(\log n)^{k+1}
      -O_\Delta((\log n)^k\log\log n).
\]
Combining this with the upper bound completes
the proof.
\end{proof}

\section{An Alternative Counting Method}
\label{app:inversion}

In this appendix, we present an alternative method
for computing $F_{\ctype}(\jdm)$ based on orbits
of connected components.
The following counting identity adapts the formulas
of Sun~\cite[Theorem~1 and Proposition~2]{Sun2026}
for chordal graphs to graphs with prescribed JDMs.

For a cycle type $\ctype=(m_{a,d})$, let
$A_{\ctype}(\jdm)$ denote the number of labeled
realizations of $\jdm$ fixed by a representative
permutation of cycle type $\ctype$, with every
vertex of $V_d$ having degree $d$, but without
requiring connectedness.
As before, $F_{\ctype}(\jdm)$ denotes the
corresponding connected count.
We set
\[
 A_{\zerovec}(\zerovec)\coloneqq1,\qquad
 A_{\zerovec}(\jdm)\coloneqq0
 \quad(\jdm\ne\zerovec),\qquad
 F_{\zerovec}(\jdm)\coloneqq0.
\]
Both counts are zero for negative or inconsistent
JDM budgets.

Fix a permutation $\sigma$ of nonempty cycle
type $\ctype$ and a vertex $v_0$ belonging to
a cycle of length $a_0$ in degree class $V_{d_0}$.
For an array $\boldsymbol\kappa=(\kappa_{a,d})$
of nonnegative integers satisfying
$\boldsymbol\kappa\leq\ctype$ and
$\kappa_{a_0,d_0}\geq1$, put
\(
 r(\boldsymbol\kappa)\coloneqq
 \sum_{a,d}\kappa_{a,d},
\)
and
\[
 Q(\ctype,\boldsymbol\kappa)\coloneqq
 \binom{m_{a_0,d_0}-1}{\kappa_{a_0,d_0}-1}
 \prod_{(a,d)\ne(a_0,d_0)}
 \binom{m_{a,d}}{\kappa_{a,d}}.
\]
Thus $Q(\ctype,\boldsymbol\kappa)$ counts the
selections of cycles of $\sigma$ with multiplicities
$\boldsymbol\kappa$ that include the cycle
containing $v_0$.
For a positive integer $h$ dividing every cycle
length in $\boldsymbol\kappa$, let
$\boldsymbol\kappa/h$ denote the cycle type obtained
by replacing each length $a$ by $a/h$, leaving
the degree classes and multiplicities unchanged.
By considering the orbit of the connected
component containing $v_0$, we obtain
the following identity.

\begin{proposition}\label{prop:component-inversion}
For every nonempty cycle type $\ctype$, we have
\begin{equation}\label{eq:component-orbit-identity}
 A_{\ctype}(\jdm)=
 \sum_{\substack{
       \boldsymbol\kappa\leq\ctype\\
       \kappa_{a_0,d_0}\geq1\\
       h\mid\gcd\{a:\kappa_{a,d}>0\}}}
 Q(\ctype,\boldsymbol\kappa)h^{r(\boldsymbol\kappa)-1}
 \sum_{h\jdm'\leq\jdm}
 F_{\boldsymbol\kappa/h}(\jdm')
 A_{\ctype-\boldsymbol\kappa}(\jdm-h\jdm'),
\end{equation}
where the inner sum is over nonnegative integer
JDMs $\jdm'$ and the inequalities between arrays
are interpreted entrywise.
\end{proposition}

\begin{proof}
Let $G$ be a graph counted by $A_{\ctype}(\jdm)$,
and let $C$ be the connected component of $G$
containing $v_0$.
Since $\sigma$ is an automorphism of $G$, it
permutes the connected components of $G$.
Let $h$ be the length of the orbit of $C$ under
$\sigma$.
The union of the vertex sets of these $h$
components consists of whole cycles of $\sigma$.
Let $\boldsymbol\kappa$ be their cycle type.
There are $Q(\ctype,\boldsymbol\kappa)$ ways
to select these cycles.

Consider a selected cycle of length $a$.
Successive applications of $\sigma$ move its
vertices successively through the $h$ components.
Hence $h\mid a$, and the vertices of this cycle
belonging to $C$ form one residue class modulo
$h$ in its cyclic indexing.
For the cycle containing $v_0$, this residue
class is fixed.
For each of the other $r(\boldsymbol\kappa)-1$
cycles, there are $h$ possible residue classes.
Thus there are $h^{r(\boldsymbol\kappa)-1}$ ways
to choose the vertex set of $C$.

The restriction of $\sigma^h$ to $V(C)$ has
cycle type $\boldsymbol\kappa/h$.
If $C$ has JDM $\jdm'$, there are
$F_{\boldsymbol\kappa/h}(\jdm')$ possible choices
for its edge set.
The edge sets of the remaining $h-1$ components
in its orbit are determined by successive
applications of $\sigma$.
Together, these $h$ components have JDM
$h\jdm'$.
The graph on the remaining vertices is fixed
by the restriction of $\sigma$ and is counted
by $A_{\ctype-\boldsymbol\kappa}(\jdm-h\jdm')$.

Conversely, each such selection of cycles,
vertex set and edge set of $C$, and graph on
the remaining vertices uniquely determines a
graph counted by $A_{\ctype}(\jdm)$.
Summing over all choices gives
\eqref{eq:component-orbit-identity}.
\end{proof}

The term corresponding to
$\boldsymbol\kappa=\ctype$ and $h=1$ in
\eqref{eq:component-orbit-identity} is precisely
$F_{\ctype}(\jdm)$.
Every other connected count on the right-hand
side concerns a graph with fewer vertices.
Hence, once the values of $A_{\ctype}(\jdm)$
are available, subtracting the remaining terms
gives a recurrence for computing the connected
counts in increasing order of the number of
vertices.

To compute $A_{\ctype}(\jdm)$, we use the
cycle-by-cycle construction of
Section~\ref{sec:fixed-counting} without imposing
connectedness.
The counting state consists only of the
histogram of active cycles indexed by $(a,d,r)$
and the remaining joint-degree budget $\budget$.
Any active cycle may be chosen as the source
cycle.
The bijection in the proof of
Theorem~\ref{thm:sufficient-state} preserves
the degree and JDM requirements without using
the component information.
The resulting recurrence also extends the
residual-degree aggregation of Cheng and
Xu~\cite[Theorems~3.2 and~4.1]{ChengXu2026}
to prescribed JDMs.

We now analyze the time and space complexity
of this method.
Let $q$ be the number of distinct cycle lengths
in the initial cycle type $\ctype$.
As in Section~\ref{subsec:quasipolynomial-counting},
the number of counting states required to compute
$A_{\ctype}(\jdm)$ is bounded by
$(n+1)^{O_\Delta(q)}$,
and the transitions can be computed in polynomial
time for fixed $\Delta$.
Every nonempty cycle type arising recursively
in \eqref{eq:component-orbit-identity} is obtained
from a submultiset of the original cycles by
dividing their lengths by a common positive
integer.
Hence each such cycle type has at most $q$
distinct cycle lengths.
There are at most $(n+1)^{\Delta q}$ such
submultisets and at most $n$ possible common
divisors.
Since the number of possible JDM budgets is
polynomial in $n$, the number of distinct
subproblems is $(n+1)^{O_\Delta(q)}$.
Moreover, each sum in
\eqref{eq:component-orbit-identity} contains
at most $(n+1)^{O_\Delta(q)}$ terms.

All integer quantities involved have polynomial
bit length, by \eqref{eq:integer-bound} and
the bounds on the binomial coefficients and
powers appearing in
\eqref{eq:component-orbit-identity}.
Consequently, by memoizing the unrestricted
and connected counts, we can evaluate
$F_{\ctype}(\jdm)$ in time and space
$(n+1)^{O_\Delta(q)}$ in the standard bit model.
Combining this with
Proposition~\ref{prop:type-count}, as in the
proof of Theorem~\ref{thm:jdm-counting},
gives the same complexity bound as
\eqref{eq:main-complexity}.

However, despite having the same asymptotic
complexity bound, this method also counts
disconnected graphs whose contributions must
subsequently be subtracted.
As a simple comparison, when counting connected
unlabeled cubic graphs on 26 vertices, our
memoized implementations of
Algorithm~\ref{alg:exact-jdm} and the inversion
method described here took 2.97 and 8.19 seconds,
respectively, using the same candidate cycle types
(medians of three single-core runs).

\section{Uniform Sampling of Isomorphism Classes}
\label{app:sampling}

As an application of the counting recurrence
developed in Section~\ref{sec:fixed-counting},
we consider uniform sampling of the isomorphism
classes of connected realizations of a given JDM.
Our sampling method is based on the Random Orbit
algorithm of Dixon and Wilf~\cite[Section~2]{DixonWilf1983}.
For related work on uniform sampling of unlabeled
graphs and multigraphs, we refer to
Wormald~\cite{Wormald1987} and
Goldberg and Jerrum~\cite{GoldbergJerrum1999}.

Assume that $N(\jdm)>0$.
For each candidate cycle type $\ctype$, we retain
the fixed-point count $F_{\ctype}(\jdm)$ and
the completion counts obtained by memoization
in Algorithm~\ref{alg:exact-jdm}.
By Burnside's formula \eqref{eq:burnside},
\[
 \sum_{\ctype\in\mathcal M_\Delta(\popvec)}
 c_{\ctype}F_{\ctype}(\jdm)
 =|\Gamma_{\jdm}|N(\jdm).
\]
To sample a connected realization of $\jdm$,
we first select a cycle type $\ctype$ with
probability
\[
 \frac{c_{\ctype}F_{\ctype}(\jdm)}
 {|\Gamma_{\jdm}|N(\jdm)}.
\]
We then choose a representative permutation
$\sigma$ of this cycle type and generate a
connected realization of $\jdm$ fixed by $\sigma$
uniformly at random.

For the latter step, we start from the initial
counting state $s_{\ctype}$.
At each counting state $s$ with $F(s)>0$ and
at least one active cycle, we select a successor
state $s'$ with probability
\[
 \frac{w(s,s')F(s')}{F(s)}.
\]
Among the $w(s,s')$ admissible choices yielding
$s'$, we select one uniformly at random and add
the corresponding edge orbits to the graph.
We retain the identities of the active cycles
and maintain their normalized indexings as
described in
Section~\ref{subsec:connected-components},
so that the selected edge orbits can be expressed
in terms of the original vertex labels.
We repeat this procedure until no active cycle
remains.

We now establish the uniformity of the sampling
procedure and analyze its computational complexity.

\begin{proposition}\label{prop:class-uniform-sampling}
Fix $\Delta\geq3$ and let $\jdm$ be a nonzero JDM
with $N(\jdm)>0$.
After preprocessing within the time and space
bound in \eqref{eq:main-complexity}, the above
procedure generates each isomorphism class of
connected realizations of $\jdm$ with probability
$1/N(\jdm)$.
The expected running time per sample is polynomial
in $n$, assuming random access to the stored data,
where the cost of accessing a record is polynomial
in the bit lengths of its address and contents.
\end{proposition}

\begin{proof}
We first show that, for a fixed permutation
$\sigma$ and an exploration history with counting
state $s$ satisfying $F(s)>0$, the above procedure
generates each connected completion of the history
with probability $1/F(s)$.
We proceed by induction on the number of active
cycles.
If no active cycle remains, the assertion follows
from the terminal conditions of the recurrence.
Otherwise, by the proof of
Theorem~\ref{thm:recurrence-correctness},
each connected completion uniquely determines
an admissible choice yielding a successor state
$s'$ and a connected completion of the resulting
exploration history.
By the induction hypothesis, the probability
of generating this completion is
\[
 \frac{w(s,s')F(s')}{F(s)}
 \cdot\frac{1}{w(s,s')}
 \cdot\frac{1}{F(s')}
 =\frac{1}{F(s)}.
\]
In particular, starting from $s_{\ctype}$ gives
a uniform sample from the connected realizations
fixed by $\sigma$.
Since conjugate permutations fix the same number
of graphs in each isomorphism class, choosing a
representative of the selected cycle type gives
the same distribution on isomorphism classes
as choosing a permutation uniformly from the
corresponding conjugacy class.
The latter procedure is the Random Orbit
algorithm of Dixon and Wilf~\cite[Section~2]{DixonWilf1983}.
Hence, forgetting the vertex labels gives each
isomorphism class with probability $1/N(\jdm)$.

The required preprocessing consists of evaluating
Algorithm~\ref{alg:exact-jdm}, retaining the
completion counts, and storing the cumulative
sums of the weights
$c_{\ctype}F_{\ctype}(\jdm)$.
By Theorem~\ref{thm:jdm-counting} and its proof,
these operations satisfy the time and space
bound in \eqref{eq:main-complexity}.
Thus the addresses of the stored records have
polynomial bit length in $n$, as do the records
themselves.
Under the assumed access model, each access to
the stored data therefore requires polynomial
time in $n$.

To select a cycle type, we generate a uniform
integer between zero and $|\Gamma_{\jdm}|N(\jdm)-1$
and locate its interval in the cumulative sums
by binary search.
By the bit-length bound in the proof of
Theorem~\ref{thm:jdm-counting} and the bound on
the number of candidate cycle types in
Proposition~\ref{prop:type-count}, this requires
expected polynomial time in $n$.

The generation of a fixed graph requires at most
$n$ transitions.
By the proof of
Lemma~\ref{lem:transition-generation},
all admissible choices at each step can be
enumerated in polynomial time for fixed $\Delta$.
The required integer weights have polynomial
bit length, and the stored completion counts
can be retrieved in polynomial time.
All uniform integer draws required by the
sampling procedure can be performed by rejection
sampling in expected polynomial time, since
the endpoints of the corresponding intervals
have polynomial bit length.
Thus each transition requires expected polynomial
time, and the same holds for the entire sampling
procedure.
\end{proof}
\section{Supplementary Enumeration Tables}
\label{app:numerical}

In this appendix, we present the complete
enumeration tables for the counting problems
considered in Section~\ref{sec:computations}.

\subsection{Graphs with Prescribed Joint-Degree Matrices}
\label{app:prescribed-jdms}

Tables~\ref{tab:app-jdm-1-6} and~\ref{tab:app-jdm-7-10}
list the values of $N(\jdm(k,t))$ for the JDMs
in \eqref{eq:experimental-jdm}.
A dash indicates that $t>2k$.
The last row of each table gives the total count $N_k$.

\begingroup
\small
\setlength{\tabcolsep}{4pt}
\begin{longtable}{@{}rrrrrrr@{}}
  \caption{Values of $N(\jdm(k,t))$ for $k=1,\ldots,6$.}
  \label{tab:app-jdm-1-6}\\
  \toprule
  $t$ & $k=1$ & $k=2$ & $k=3$ & $k=4$ & $k=5$ & $k=6$ \\
  \midrule
  \endfirsthead
  \multicolumn{7}{c}{\tablename~\thetable\ (continued)}\\
  \toprule
  $t$ & $k=1$ & $k=2$ & $k=3$ & $k=4$ & $k=5$ & $k=6$ \\
  \midrule
  \endhead
  \bottomrule
  \endfoot
  0 & 0 & 0 & 0 & 0 & 0 & 0 \\
  1 & 0 & 1 & 5 & 23 & 133 & 953 \\
  2 & 1 & 8 & 74 & 699 & 7233 & 84789 \\
  3 & --- & 11 & 338 & 6958 & 130049 & 2419326 \\
  4 & --- & 5 & 574 & 28763 & 1003470 & 30077939 \\
  5 & --- & --- & 318 & 50698 & 3660970 & 186181118 \\
  6 & --- & --- & 64 & 39276 & 6693711 & 619385359 \\
  7 & --- & --- & --- & 12398 & 6218539 & 1151844456 \\
  8 & --- & --- & --- & 1405 & 2879147 & 1214917962 \\
  9 & --- & --- & --- & --- & 609590 & 719653266 \\
  10 & --- & --- & --- & --- & 47312 & 230033394 \\
  11 & --- & --- & --- & --- & --- & 35975450 \\
  12 & --- & --- & --- & --- & --- & 2129298 \\
  \midrule
  $N_k$ & 1 & 25 & 1373 & 140220 & 21250154 & 4192703310 \\
\end{longtable}

\begin{longtable}{@{}rrrrr@{}}
  \caption{Values of $N(\jdm(k,t))$ for $k=7,\ldots,10$.}
  \label{tab:app-jdm-7-10}\\
  \toprule
  $t$ & $k=7$ & $k=8$ & $k=9$ & $k=10$ \\
  \midrule
  \endfirsthead
  \multicolumn{5}{c}{\tablename~\thetable\ (continued)}\\
  \toprule
  $t$ & $k=7$ & $k=8$ & $k=9$ & $k=10$ \\
  \midrule
  \endhead
  \bottomrule
  \endfoot
  0 & 0 & 0 & 0 & 0 \\
  1 & 8457 & 90752 & 1142299 & 16397127 \\
  2 & 1124588 & 16711218 & 274865575 & 4950142862 \\
  3 & 46575347 & 942459305 & 20160799786 & 456539017872 \\
  4 & 849518932 & 23655751595 & 665037421257 & 19122064056648 \\
  5 & 7963241902 & 311976660101 & 11720549853816 & 433578730521045 \\
  6 & 41851863828 & 2373158507588 & 121598086954664 & 5877264216731195 \\
  7 & 129737395098 & 11020514143508 & 788822960524068 & 50701742837304064 \\
  8 & 244038270136 & 32366194941463 & 3327966479307333 & 290238694443927630 \\
  9 & 281748828734 & 61374452478964 & 9368093472876245 & 1134410780739197187 \\
  10 & 198853709724 & 75840470747987 & 17873042933427227 & 3086346224864544894 \\
  11 & 83906372575 & 60986507948456 & 23285790581002887 & 5916663491899857297 \\
  12 & 20139584883 & 31497954285171 & 20716645867342319 & 8042243671760761903 \\
  13 & 2474859575 & 10149962511547 & 12484196204117627 & 7756028624649240221 \\
  14 & 118638723 & 1931434946923 & 5003958956975129 & 5279917262154098130 \\
  15 & --- & 194467881303 & 1290936385072908 & 2506767295611367151 \\
  16 & --- & 7839629927 & 202241135358111 & 812592514540558029 \\
  17 & --- & --- & 17192519427662 & 173611491676635193 \\
  18 & --- & --- & 597964851607 & 23020124626185075 \\
  19 & --- & --- & --- & 1689810079708559 \\
  20 & --- & --- & --- & 51669868673622 \\
  \midrule
  $N_k$ & 1011729992502 & 288079549695808 & 94493489571320520 & 35080613826268925704 \\
\end{longtable}
\endgroup

Table~\ref{tab:app-jdm-independent} lists the values
of $N(\jdm_d(k))$ for the JDMs in
\eqref{eq:experimental-jdm-independent}.
Recall that $\jdm_3(k)=\jdm(k,2k)$.
A dash indicates a value of $k$ beyond the
completed range of the corresponding series.

\begingroup
\small
\setlength{\tabcolsep}{4pt}
\begin{longtable}{@{}rrr@{}}
  \caption{Counts of connected realizations of $\jdm_d(k)$ for $d=3,4$.}
  \label{tab:app-jdm-independent}\\
  \toprule
  $k$ & $N(\jdm_3(k))$ & $N(\jdm_4(k))$ \\
  \midrule
  \endfirsthead
  \multicolumn{3}{c}{\tablename~\thetable\ (continued)}\\
  \toprule
  $k$ & $N(\jdm_3(k))$ & $N(\jdm_4(k))$ \\
  \midrule
  \endhead
  \bottomrule
  \endfoot
  1 & 1 & 0 \\
  2 & 5 & 6 \\
  3 & 64 & 439 \\
  4 & 1405 & 105040 \\
  5 & 47312 & 49123542 \\
  6 & 2129298 & 36030019118 \\
  7 & 118638723 & 37804290477962 \\
  8 & 7839629927 & 53691517535693428 \\
  9 & 597964851607 & 99202954146259372945 \\
  10 & 51669868673622 & --- \\
  11 & 4987386674963376 & --- \\
  12 & 531818434696227284 & --- \\
  13 & 62084655074325213753 & --- \\
  14 & 7875356948265117293636 & --- \\
  15 & 1078595464697450351596747 & --- \\
  16 & 158628207608846582939671182 & --- \\
  17 & 24933408219472463192060114851 & --- \\
\end{longtable}
\endgroup

\subsection{Regular Graphs}
\label{app:regular-graphs}

Tables~\ref{tab:app-regular-3}--\ref{tab:app-regular-7}
list the values of $R_d(n)$ for $d=3,4,5,6,7$,
as defined in Section~\ref{subsec:regular-bounded-degree}.
The value of $R_4(51)$ was obtained by processing
candidate cycle types in batches, as described
in that subsection.

\begingroup
\small
\setlength{\tabcolsep}{4pt}
\begin{longtable}{@{}rr@{}}
  \caption{Counts of connected unlabeled $3$-regular graphs.}
  \label{tab:app-regular-3}\\
  \toprule
  $n$ & $R_3(n)$ \\
  \midrule
  \endfirsthead
  \multicolumn{2}{c}{\tablename~\thetable\ (continued)}\\
  \toprule
  $n$ & $R_3(n)$ \\
  \midrule
  \endhead
  \bottomrule
  \endfoot
  4 & 1 \\
  6 & 2 \\
  8 & 5 \\
  10 & 19 \\
  12 & 85 \\
  14 & 509 \\
  16 & 4060 \\
  18 & 41301 \\
  20 & 510489 \\
  22 & 7319447 \\
  24 & 117940535 \\
  26 & 2094480864 \\
  28 & 40497138011 \\
  30 & 845480228069 \\
  32 & 18941522184590 \\
  34 & 453090162062723 \\
  36 & 11523392072541432 \\
  38 & 310467244165539782 \\
  40 & 8832736318937756165 \\
  42 & 264592224929900091377 \\
  44 & 8324294142833165381401 \\
  46 & 274410389734976949128562 \\
  48 & 9458520816138095458620832 \\
  50 & 340237443428702960330782212 \\
  52 & 12750097279831353813327052003 \\
  54 & 496952400922729232768824972211 \\
  56 & 20115800298293654457435410946211 \\
  58 & 844462289769092916209140920345361 \\
  60 & 36718550181779467632433599441717247 \\
  62 & 1651707979628237138220787220863375438 \\
  64 & 76778225364098148285268876780140188081 \\
  66 & 3684220429884824734195045851480915478442 \\
  68 & 182318075264981398434310119769377883528307 \\
  70 & 9295867009429778949461933069255883960567150 \\
  72 & 487920387002466122287237227364426307018576271 \\
  74 & 26342144034103773435206618664274890644065709440 \\
  76 & 1461706463749539725854955639336121663944683880577 \\
  78 & 83302478119431761757765226203941824471439458499807 \\
  80 & 4872398435723817371939198579202996576956282496189343 \\
  82 & 292299809726264631977587041748166775174684328531475113 \\
\end{longtable}

\begin{longtable}{@{}rr@{}}
  \caption{Counts of connected unlabeled $4$-regular graphs.}
  \label{tab:app-regular-4}\\
  \toprule
  $n$ & $R_4(n)$ \\
  \midrule
  \endfirsthead
  \multicolumn{2}{c}{\tablename~\thetable\ (continued)}\\
  \toprule
  $n$ & $R_4(n)$ \\
  \midrule
  \endhead
  \bottomrule
  \endfoot
  5 & 1 \\
  6 & 1 \\
  7 & 2 \\
  8 & 6 \\
  9 & 16 \\
  10 & 59 \\
  11 & 265 \\
  12 & 1544 \\
  13 & 10778 \\
  14 & 88168 \\
  15 & 805491 \\
  16 & 8037418 \\
  17 & 86221634 \\
  18 & 985870522 \\
  19 & 11946487647 \\
  20 & 152808063181 \\
  21 & 2056692014474 \\
  22 & 29051272833609 \\
  23 & 429668180677439 \\
  24 & 6640165204855036 \\
  25 & 107026584471569605 \\
  26 & 1796101588825595008 \\
  27 & 31333997930603283531 \\
  28 & 567437240683788292989 \\
  29 & 10652570446223068758328 \\
  30 & 207054129798202478947780 \\
  31 & 4161991787056364392993657 \\
  32 & 86423972013842831141067779 \\
  33 & 1851997837239534197240070489 \\
  34 & 40917067742027646230636613788 \\
  35 & 931183708364518646087601058142 \\
  36 & 21810445689689214773057789501098 \\
  37 & 525344271868938707705400377687514 \\
  38 & 13003030360567200772187592732217381 \\
  39 & 330487041060514755173477290891267539 \\
  40 & 8619414137666184155650741761970634546 \\
  41 & 230533204411383026272756189104337347077 \\
  42 & 6319087043198021512104740092530777402157 \\
  43 & 177413113609115042486441572202257674562253 \\
  44 & 5098998560699564475515004308783887431914087 \\
  45 & 149940912607692268107701695024603153774329415 \\
  46 & 4508894739468701917064672399081911536531357642 \\
  47 & 138587147597943684444165814756297043282778275999 \\
  48 & 4351870546772975644217239817541796928811187365690 \\
  49 & 139551601068525711134953857116015783170154234904858 \\
  50 & 4567863812490955416720841969219753968607349955976192 \\
  51 & 152556958807091391617335751728584931970607218791861386 \\
\end{longtable}

\begin{longtable}{@{}rr@{}}
  \caption{Counts of connected unlabeled $5$-regular graphs.}
  \label{tab:app-regular-5}\\
  \toprule
  $n$ & $R_5(n)$ \\
  \midrule
  \endfirsthead
  \multicolumn{2}{c}{\tablename~\thetable\ (continued)}\\
  \toprule
  $n$ & $R_5(n)$ \\
  \midrule
  \endhead
  \bottomrule
  \endfoot
  6 & 1 \\
  8 & 3 \\
  10 & 60 \\
  12 & 7848 \\
  14 & 3459383 \\
  16 & 2585136675 \\
  18 & 2807105250897 \\
  20 & 4221456117363365 \\
  22 & 8516994770090547979 \\
  24 & 22470883218081146186209 \\
  26 & 75883288444204588922998674 \\
  28 & 322040154704144697047052726990 \\
  30 & 1690586697346784893842479211750187 \\
  32 & 10827515813716429468223535446129213688 \\
  34 & 83580323019864642795265687838473882880511 \\
  36 & 769275565970056580469453077578691966434105876 \\
  38 & 8361518200617148124411086195032908759143225572878 \\
  40 & 106405454928050445059011204014841682250367281262789109 \\
\end{longtable}

\begin{longtable}{@{}rr@{}}
  \caption{Counts of connected unlabeled $6$-regular graphs.}
  \label{tab:app-regular-6}\\
  \toprule
  $n$ & $R_6(n)$ \\
  \midrule
  \endfirsthead
  \multicolumn{2}{c}{\tablename~\thetable\ (continued)}\\
  \toprule
  $n$ & $R_6(n)$ \\
  \midrule
  \endhead
  \bottomrule
  \endfoot
  7 & 1 \\
  8 & 1 \\
  9 & 4 \\
  10 & 21 \\
  11 & 266 \\
  12 & 7849 \\
  13 & 367860 \\
  14 & 21609300 \\
  15 & 1470293675 \\
  16 & 113314233808 \\
  17 & 9799685588936 \\
  18 & 945095823831036 \\
  19 & 101114579937187980 \\
  20 & 11945375659139626688 \\
  21 & 1551593789610509806552 \\
  22 & 220716215902792573134799 \\
  23 & 34259321384370620122314325 \\
  24 & 5782740798229825207562109439 \\
  25 & 1058090189356372623457538781723 \\
  26 & 209248083327452183976688169126177 \\
  27 & 44601577677419838411408369816620822 \\
  28 & 10220354751452568390474815184934405693 \\
  29 & 2511633548271794347839738370196410780248 \\
  30 & 660439772325084497652346955863686999512383 \\
  31 & 185424915740654293144839458881232640573124140 \\
  32 & 55473626376125412965107773810898466479590203510 \\
  33 & 17650796275647441403306117177874145394469173071087 \\
  34 & 5962427022667933833375228662273824595182160622517192 \\
  35 & 2134652195009699437399984787132426073998168469736978886 \\
\end{longtable}

\begin{longtable}{@{}rr@{}}
  \caption{Counts of connected unlabeled $7$-regular graphs.}
  \label{tab:app-regular-7}\\
  \toprule
  $n$ & $R_7(n)$ \\
  \midrule
  \endfirsthead
  \multicolumn{2}{c}{\tablename~\thetable\ (continued)}\\
  \toprule
  $n$ & $R_7(n)$ \\
  \midrule
  \endhead
  \bottomrule
  \endfoot
  8 & 1 \\
  10 & 5 \\
  12 & 1547 \\
  14 & 21609301 \\
  16 & 733351105934 \\
  18 & 42700033549946250 \\
  20 & 4073194598236125132578 \\
  22 & 613969628444792223002008202 \\
  24 & 141515621596238755266884806115631 \\
  26 & 48422701495843457540080530417143369763 \\
  28 & 23954221286844586812719783301158559774673160 \\
  30 & 16732166580403230235505768505862748678155881461882 \\
\end{longtable}

\endgroup

\subsection{Graphs of Bounded Degree}
\label{app:bounded-degree-graphs}

Tables~\ref{tab:app-bounded-degree-3}--\ref{tab:app-bounded-degree-6}
list the values of $C_\Delta(n)$ for $\Delta=3,4,5,6$,
as defined in Section~\ref{subsec:bounded-degree-counting}.

\begingroup
\small
\setlength{\tabcolsep}{4pt}
\begin{longtable}{@{}rr@{}}
  \caption{Counts of connected unlabeled graphs of maximum degree at most $3$.}
  \label{tab:app-bounded-degree-3}\\
  \toprule
  $n$ & $C_3(n)$ \\
  \midrule
  \endfirsthead
  \multicolumn{2}{c}{\tablename~\thetable\ (continued)}\\
  \toprule
  $n$ & $C_3(n)$ \\
  \midrule
  \endhead
  \bottomrule
  \endfoot
  1 & 1 \\
  2 & 1 \\
  3 & 2 \\
  4 & 6 \\
  5 & 10 \\
  6 & 29 \\
  7 & 64 \\
  8 & 194 \\
  9 & 531 \\
  10 & 1733 \\
  11 & 5524 \\
  12 & 19430 \\
  13 & 69322 \\
  14 & 262044 \\
  15 & 1016740 \\
  16 & 4101318 \\
  17 & 16996157 \\
  18 & 72556640 \\
  19 & 317558689 \\
  20 & 1424644848 \\
  21 & 6536588420 \\
  22 & 30647561117 \\
  23 & 146647344812 \\
  24 & 715511358833 \\
  25 & 3556531372395 \\
  26 & 17996244725780 \\
  27 & 92634418530686 \\
  28 & 484756161038264 \\
  29 & 2577376318715507 \\
  30 & 13915550827351472 \\
  31 & 76255534751749377 \\
  32 & 423922521659798862 \\
  33 & 2389761251831825221 \\
  34 & 13655142474827523951 \\
  35 & 79057507320507837219 \\
  36 & 463592506206798895699 \\
  37 & 2752492974342826355662 \\
  38 & 16541344497703088570683 \\
  39 & 100585615687704524920063 \\
  40 & 618719810763258193372897 \\
  41 & 3848789555543759287493014 \\
  42 & 24205335908780798107377723 \\
  43 & 153866870063018253522078372 \\
  44 & 988374427840692250351372868 \\
  45 & 6414167412974025312326133152 \\
  46 & 42044183987089490957854829752 \\
  47 & 278308813627054307925129000059 \\
  48 & 1860012174497657563181978208698 \\
  49 & 12548401809469570596562805879201 \\
  50 & 85440591469888369312733636250030 \\
  51 & 587037515605893532286276217575315 \\
  52 & 4069291738738334960902068966386527 \\
  53 & 28454539469718267667492165053964058 \\
  54 & 200675858200667903617619044305364505 \\
  55 & 1427194349713717641460009214489617259 \\
  56 & 10234143337598454972225186201582884164 \\
  57 & 73984115104358464110973323464171877705 \\
  58 & 539118754783616612533726171801969057036 \\
  59 & 3959421598149383444702123834716648474532 \\
  60 & 29303851997273499891809236553987246468009 \\
  61 & 218529195440826367726547694124307680615812 \\
  62 & 1641851533004601302829176630694284152241122 \\
  63 & 12426461703202479514681896918791572420102880 \\
  64 & 94733018843832198057226517687722127533743186 \\
  65 & 727357901713052124459100452861486042755911668 \\
  66 & 5623955502149943370487133636795754174708217594 \\
  67 & 43786267692360830135004023945523801166262499748 \\
  68 & 343236158223373230912033460770732951210453600359 \\
  69 & 2708726491719781737678694028290425599867909771379 \\
\end{longtable}

\begin{longtable}{@{}rr@{}}
  \caption{Counts of connected unlabeled graphs of maximum degree at most $4$.}
  \label{tab:app-bounded-degree-4}\\
  \toprule
  $n$ & $C_4(n)$ \\
  \midrule
  \endfirsthead
  \multicolumn{2}{c}{\tablename~\thetable\ (continued)}\\
  \toprule
  $n$ & $C_4(n)$ \\
  \midrule
  \endhead
  \bottomrule
  \endfoot
  1 & 1 \\
  2 & 1 \\
  3 & 2 \\
  4 & 6 \\
  5 & 21 \\
  6 & 78 \\
  7 & 353 \\
  8 & 1929 \\
  9 & 12207 \\
  10 & 89402 \\
  11 & 739335 \\
  12 & 6800637 \\
  13 & 68531618 \\
  14 & 748592936 \\
  15 & 8788983173 \\
  16 & 110201690911 \\
  17 & 1468157196474 \\
  18 & 20695559603921 \\
  19 & 307590282700915 \\
  20 & 4805537369573319 \\
  21 & 78710267083015571 \\
  22 & 1348394635886684901 \\
  23 & 24109112440149231355 \\
  24 & 449050443283294835914 \\
  25 & 8697715392165618550813 \\
  26 & 174913216569867881280171 \\
  27 & 3646824717031599595141077 \\
  28 & 78722469067908842770411583 \\
  29 & 1757252898642259644125117587 \\
  30 & 40515420746657902951505126286 \\
  31 & 963807252996836029311557841348 \\
  32 & 23632404481587629677496066679594 \\
  33 & 596712993996018828222570073845020 \\
  34 & 15501728011084139142640658786738762 \\
  35 & 413991866136807723430227847429368452 \\
  36 & 11356943539210429447202387166795141009 \\
  37 & 319793046251783542237932114522607700678 \\
  38 & 9236593680907070819752709372522171058601 \\
  39 & 273466013697522373807102139310095567549870 \\
  40 & 8294147954130605498128326200197398383594441 \\
  41 & 257548449738086289642137772735463147426525737 \\
  42 & 8183127545357376833929598057200462493302161536 \\
  43 & 265900470176247096774159795107828588326749108796 \\
  44 & 8831518110131003184937805511503734467364266943468 \\
\end{longtable}

\begin{longtable}{@{}rr@{}}
  \caption{Counts of connected unlabeled graphs of maximum degree at most $5$.}
  \label{tab:app-bounded-degree-5}\\
  \toprule
  $n$ & $C_5(n)$ \\
  \midrule
  \endfirsthead
  \multicolumn{2}{c}{\tablename~\thetable\ (continued)}\\
  \toprule
  $n$ & $C_5(n)$ \\
  \midrule
  \endhead
  \bottomrule
  \endfoot
  1 & 1 \\
  2 & 1 \\
  3 & 2 \\
  4 & 6 \\
  5 & 21 \\
  6 & 112 \\
  7 & 697 \\
  8 & 6386 \\
  9 & 75700 \\
  10 & 1156842 \\
  11 & 21503340 \\
  12 & 471142472 \\
  13 & 11851753163 \\
  14 & 336605142326 \\
  15 & 10661879669294 \\
  16 & 373171677147769 \\
  17 & 14326039970010402 \\
  18 & 599529134063451455 \\
  19 & 27206654007549974712 \\
  20 & 1332697569146848014994 \\
  21 & 70181910345392508318643 \\
  22 & 3959059626001669328959513 \\
  23 & 238466100197569130655012129 \\
  24 & 15291744853199235501203994912 \\
  25 & 1041179028619420635222393006168 \\
  26 & 75088346880069982537222610333489 \\
  27 & 5723018461494851750064955011290389 \\
  28 & 460029182404925104131042926606197847 \\
  29 & 38924415486675397639499844678685848890 \\
  30 & 3460695922276325374958059854049895303546 \\
  31 & 322768051128987249198277900810879460071860 \\
  32 & 31530590719879691853452153918927632427932246 \\
  33 & 3221512011224390502843604780069731208086454064 \\
  34 & 343782627716975094370607332433689212315019615135 \\
  35 & 38269284317987076554513369897071815739487957091054 \\
\end{longtable}

\begin{longtable}{@{}rr@{}}
  \caption{Counts of connected unlabeled graphs of maximum degree at most $6$.}
  \label{tab:app-bounded-degree-6}\\
  \toprule
  $n$ & $C_6(n)$ \\
  \midrule
  \endfirsthead
  \multicolumn{2}{c}{\tablename~\thetable\ (continued)}\\
  \toprule
  $n$ & $C_6(n)$ \\
  \midrule
  \endhead
  \bottomrule
  \endfoot
  1 & 1 \\
  2 & 1 \\
  3 & 2 \\
  4 & 6 \\
  5 & 21 \\
  6 & 112 \\
  7 & 853 \\
  8 & 10073 \\
  9 & 185323 \\
  10 & 4992383 \\
  11 & 181678419 \\
  12 & 8380583011 \\
  13 & 470139371249 \\
  14 & 31233800100193 \\
  15 & 2412981456800447 \\
  16 & 213866009411383756 \\
  17 & 21515733722936889146 \\
  18 & 2435486048067444871792 \\
  19 & 307894498833896406822829 \\
  20 & 43193111881078894301848507 \\
  21 & 6686130580059548601139057122 \\
  22 & 1136343997879135298051704188707 \\
  23 & 211092530925873607659044632027949 \\
  24 & 42688154209949373129737332376842803 \\
  25 & 9363067152699074341639854617771374518 \\
  26 & 2219978074865270804760435465997794921149 \\
  27 & 567234951186662261293444695096461080182271 \\
  28 & 155750836607480266034600636909077505883964634 \\
  29 & 45836679204235404027093036944484048048878056452 \\
  30 & 14423009130851511338373240581071931713568565167198 \\
\end{longtable}

\endgroup

\subsection{Cubic Graphs with Vertex Types}
\label{app:typed-cubic-graphs}

Table~\ref{tab:app-typed-cubic} lists the values
of $H_m(j)$ for $m=4,6,8,10$ and even $j$.
For odd $j$, we have $H_m(j)=0$.
A dash indicates that $j>3m$.
The last row gives the total count $T_m$ for each $m$.

\begingroup
\small
\setlength{\tabcolsep}{4pt}
\begin{longtable}{@{}rrrrr@{}}
  \caption{Values of $H_m(j)$ for $m=4,6,8,10$.}
  \label{tab:app-typed-cubic}\\
  \toprule
  $j$ & $m=4$ & $m=6$ & $m=8$ & $m=10$ \\
  \midrule
  \endfirsthead
  \multicolumn{5}{c}{\tablename~\thetable\ (continued)}\\
  \toprule
  $j$ & $m=4$ & $m=6$ & $m=8$ & $m=10$ \\
  \midrule
  \endhead
  \bottomrule
  \endfoot
  0 & 0 & 0 & 0 & 0 \\
  2 & 1 & 24 & 538 & 20576 \\
  4 & 8 & 265 & 14161 & 1076173 \\
  6 & 25 & 2035 & 213806 & 27679246 \\
  8 & 23 & 7149 & 1586814 & 351990700 \\
  10 & 5 & 10402 & 5843187 & 2372404607 \\
  12 & 1 & 6021 & 10833138 & 8892081094 \\
  14 & --- & 1331 & 10126195 & 19058856382 \\
  16 & --- & 103 & 4697526 & 23651185000 \\
  18 & --- & 6 & 1035925 & 16972984464 \\
  20 & --- & --- & 100179 & 6935354165 \\
  22 & --- & --- & 3617 & 1560469847 \\
  24 & --- & --- & 48 & 182125862 \\
  26 & --- & --- & --- & 9932952 \\
  28 & --- & --- & --- & 207330 \\
  30 & --- & --- & --- & 1140 \\
  \midrule
  $T_m$ & 63 & 27336 & 34455134 & 80016369538 \\
\end{longtable}
\endgroup

\subsection{Properly Edge-Colored Graphs}
\label{app:properly-edge-colored-graphs}

Tables~\ref{tab:app-proper-colored} and~\ref{tab:app-proper-colored-full}
list the values of $P_3(n)$ and $P_3^{\mathrm{full}}(n)$,
respectively, as defined in Section~\ref{subsec:colored-enumeration}.
Since every color class is a perfect matching,
we have $P_3^{\mathrm{full}}(n)=0$ whenever $n$
is odd. Thus, only even orders are listed
for this sequence.

\begingroup
\small
\setlength{\tabcolsep}{4pt}
\begin{longtable}{@{}rr@{}}
  \caption{Counts of connected simple graphs properly edge-colored from a fixed palette of three distinguished colors.}
  \label{tab:app-proper-colored}\\
  \toprule
  $n$ & $P_3(n)$ \\
  \midrule
  \endfirsthead
  \multicolumn{2}{c}{\tablename~\thetable\ (continued)}\\
  \toprule
  $n$ & $P_3(n)$ \\
  \midrule
  \endhead
  \bottomrule
  \endfoot
  1 & 1 \\
  2 & 3 \\
  3 & 4 \\
  4 & 23 \\
  5 & 46 \\
  6 & 226 \\
  7 & 722 \\
  8 & 3420 \\
  9 & 13960 \\
  10 & 67429 \\
  11 & 316532 \\
  12 & 1602661 \\
  13 & 8161506 \\
  14 & 43399645 \\
  15 & 234423654 \\
  16 & 1305148302 \\
  17 & 7394949680 \\
  18 & 42927069312 \\
  19 & 253534361888 \\
  20 & 1528800710101 \\
  21 & 9371890214006 \\
  22 & 58518961726778 \\
  23 & 371141201550398 \\
  24 & 2393447686404508 \\
  25 & 15664063828836100 \\
  26 & 104097108771969755 \\
  27 & 701482923965377160 \\
  28 & 4794791409352315276 \\
  29 & 33208054608514979494 \\
  30 & 233071557982660061727 \\
  31 & 1656382095212253878230 \\
  32 & 11919536817460927952855 \\
  33 & 86798711760776964957028 \\
  34 & 639579429094250668859910 \\
  35 & 4766322342704452372407504 \\
  36 & 35919838308994339548245215 \\
  37 & 273631741727580918947066742 \\
  38 & 2106802375911522776203696308 \\
  39 & 16389070933554222717164063590 \\
  40 & 128794367671448746150281850385 \\
  41 & 1022165987765718902520838600920 \\
  42 & 8191523239215517722054696256873 \\
  43 & 66269508890817812471491511346636 \\
  44 & 541134526581489317628103797402301 \\
  45 & 4459024789932147885020594756581226 \\
  46 & 37072801048541835709319290986639471 \\
  47 & 310930617541184405390523906514879978 \\
  48 & 2630290962095772634499238315404220200 \\
  49 & 22438664389084814567374519608769114140 \\
  50 & 193012355161723378167958785657722950692 \\
  51 & 1673771959983746107305399118922820522488 \\
  52 & 14631036539616620907020497157503619838141 \\
  53 & 128900919681125840935394678410207301160402 \\
  54 & 1144422150536983568026073908552409211720846 \\
  55 & 10237777502339102986928623881479996772690314 \\
  56 & 92270770800726758044786890705426335745313986 \\
  57 & 837734049661291980656905709952006413484974220 \\
  58 & 7660976793480638963235688523359213354557331729 \\
  59 & 70558066178840079338863277952400840721134909536 \\
  60 & 654408002432158551262186227102584360557221943294 \\
  61 & 6111419475361704480586999923531698323857777186574 \\
  62 & 57462478663335554626451351994041691958839924760867 \\
  63 & 543914577941137373318005246777092991367291560219758 \\
\end{longtable}

\begin{longtable}{@{}rr@{}}
  \caption{Counts of connected cubic simple graphs properly edge-colored with three distinguished colors.}
  \label{tab:app-proper-colored-full}\\
  \toprule
  $n$ & $P_3^{\mathrm{full}}(n)$ \\
  \midrule
  \endfirsthead
  \multicolumn{2}{c}{\tablename~\thetable\ (continued)}\\
  \toprule
  $n$ & $P_3^{\mathrm{full}}(n)$ \\
  \midrule
  \endhead
  \bottomrule
  \endfoot
  2 & 0 \\
  4 & 1 \\
  6 & 2 \\
  8 & 17 \\
  10 & 61 \\
  12 & 618 \\
  14 & 5914 \\
  16 & 81678 \\
  18 & 1281498 \\
  20 & 23254596 \\
  22 & 469097359 \\
  24 & 10419440042 \\
  26 & 252177794823 \\
  28 & 6605085069990 \\
  30 & 186126345606550 \\
  32 & 5614975324668357 \\
  34 & 180560900134464766 \\
  36 & 6165741571122695653 \\
  38 & 222826394437091208600 \\
  40 & 8496823332623668602998 \\
  42 & 340938288013198380202679 \\
  44 & 14360107118771398943832422 \\
  46 & 633480565517222927990039997 \\
  48 & 29209116270154897698115080990 \\
  50 & 1405086378616248466055962707120 \\
  52 & 70395088647272529023799070061565 \\
  54 & 3667324919703193660326137181788637 \\
  56 & 198375647062083772276482848084882012 \\
  58 & 11126774128511316015278725197539413437 \\
  60 & 646313399838162328107185465324108925148 \\
  62 & 38832731151581257644499778925747515404648 \\
  64 & 2410764677079306125740419498636314053717088 \\
  66 & 154477486995569968241566603402404494714439546 \\
  68 & 10207229020951927870673851537870809244641521224 \\
  70 & 694842830346250625578325765735878878422561963922 \\
  72 & 48688674907846728053365385993497365619807068762532 \\
  74 & 3508968652159231714729989581976950243146768702997077 \\
  76 & 259900964888829752570538177271896827936220565932278179 \\
  78 & 19769585191229404346664206011595658837390802510458065022 \\
  80 & 1543295846923057776701332309662192396420278860517134355097 \\
  82 & 123560190261488750815042738784761717279266415931117306217010 \\
  84 & 10139474696736455787483854353999056716517118940429162572131005 \\
  86 & 852319791026764967860195185162683040875426896177700957251184011 \\
\end{longtable}
\endgroup

\renewcommand{\bibfont}{\small}
\setlength{\bibsep}{5pt plus 1pt minus 1pt}
\bibliographystyle{plainnat}
\bibliography{JDM_enum}
\end{document}